\documentclass[12pt,reqno]{amsart}

\usepackage{xcolor}
\usepackage[normalem]{ulem}
\newif\ifshowchanges
\showchangestrue
\ifshowchanges
  
  \newcommand{\removed}[1]{{\color{red!60!black}\sout{#1}}}
\else
  
  \newcommand{\removed}[1]{\ignorespaces}
\fi
\usepackage{amsmath,amssymb,mathtools}
\usepackage{tikz}
\usetikzlibrary{arrows.meta}
\usepackage{url}
\usepackage[colorlinks=true,linkcolor=red,citecolor=red,urlcolor=black]{hyperref}

\usepackage[lining]{libertine}
\usepackage{courier}
\usepackage[libertine,libaltvw,liby]{newtxmath}

\theoremstyle{plain}

\newtheorem{introtheorem}{Theorem}

\newtheorem{introcorollary}[introtheorem]{Corollary}
\newtheorem*{introconjecture}{Conjecture}

\newtheorem{theorem}{Theorem}[section]
\newtheorem{proposition}[theorem]{Proposition}
\newtheorem{lemma}[theorem]{Lemma}
\newtheorem{corollary}[theorem]{Corollary}
\newtheorem{conjecture}[theorem]{Conjecture}
\theoremstyle{definition}
\newtheorem{definition}{Definition}[section]

\newtheorem{example}[theorem]{Example}

\theoremstyle{remark}
\newtheorem{remark}[theorem]{Remark}
\newtheorem*{Observation}{Observation}

\newcommand{\Mbar}{\overline{\mathcal M}}
\newcommand{\Z}{\mathbb Z}

\newcommand{\submissionauthor}{Baran Hashemi}
\newcommand{\submissionaffiliation}{Max Planck Institute for Mathematics in the Sciences}
\newcommand{\submissionemail}{baran.hashemi@mis.mpg.de}
\makeatletter
\g@addto@macro\@setauthors{%
  \par\begingroup\centering\normalfont\small
  \submissionaffiliation\par
  \texttt{\submissionemail}\par\endgroup\vspace{1em}}
\makeatother

\begin{document}

\title[Lorentzian polynomials from tautological intersections]{Lorentzian polynomials from tautological intersections on moduli spaces of curves}
\author[\submissionauthor]{\submissionauthor}
\date{}

\begin{abstract}
We prove that the exponential generating polynomials for mixed intersections of $\psi$-, $\kappa$- and $\lambda$-classes on $\Mbar_{g,n}$ are Lorentzian. Transferring degree one unit at a time between any two classes gives a log-concave sequence of intersection numbers, which we call a \emph{Tautological seesaw}. We also prove the balancing conjecture of Liu and Xu and determine exactly which mixed intersections vanish. For $\psi$- and $\kappa$-classes, a nonzero generating polynomial is strictly Lorentzian if and only if $g\ne1$ or $n=1$. For the Tautological seesaw on $\Mbar_{g,1}$ starting at $\psi_1^{2g-2}\lambda_g$, we prove a central limit theorem for the distribution obtained by normalizing its terms. We conjecture that the largest term reached after a prime number of steps is asymptotic to the unrestricted maximum as $g\to\infty$. We prove that this conjecture is equivalent to the estimate $q-p=o(\sqrt p)$ for consecutive primes $p<q$ as $p\to\infty$.
\end{abstract}

\maketitle

\section{Introduction}\label{sec:introduction}
We prove the balancing conjecture of Liu and Xu \cite{LiuXu2007} for tautological intersection numbers on the moduli space of stable curves. Let $\Mbar_{g,n}$ be the moduli stack of stable curves of genus $g$ with $n$ marked points over $\mathbb{C}$, assuming $2g-2+n > 0$. Let $\psi_i$ be the first Chern class of the cotangent line bundle at the $i$th marking, $\kappa_a$ the Arbarello--Cornalba class of codimension $a$, and $\lambda_j = c_j(\mathbb{E})$ the $j$th Chern class of the Hodge bundle $\mathbb{E}$. We use the conventions $\lambda_0 = 1$ and $\kappa_0 = 2g-2+n$.

Consider a top intersection of powers of $\psi$-classes with $\kappa$- and $\lambda$-classes. Moving one unit of degree from the larger of two exponents to the smaller one cannot decrease the integral. The same holds for the degrees of two $\kappa$-classes or the indices of two $\lambda$-classes. What happens if we decrease the exponent of $\psi_i$ by one and increase the index of a Hodge class by one, replacing $\psi_i^a \lambda_j$ with $\psi_i^{a-1} \lambda_{j+1}$ for $a \ge 1$? The integral can decrease even when this step makes the two degrees equal. We show that the intersection numbers obtained by repeating this operation nevertheless form a log-concave sequence.

To study both kinds of transfer, we fix the numbers $m$ and $\ell$ of $\kappa$- and $\lambda$-classes, respectively and put $d=3g-3+n$. For nonnegative integer vectors $\mathbf e,\mathbf a,\mathbf j$ of lengths $n,m,\ell$ with $|\mathbf e|+|\mathbf a|+|\mathbf j|=d$, we write
\[
  \langle\tau_{\mathbf e}\kappa_{\mathbf a}\lambda_{\mathbf j}\rangle_g = \int_{\Mbar_{g,n}} \prod_{i=1}^n \psi_i^{e_i} \prod_{r=1}^m \kappa_{a_r} \prod_{w=1}^\ell \lambda_{j_w}.
\]
Intersections are taken in the Chow ring with rational coefficients. Using the standard multi-index notation, we fix all but two entries of $(\mathbf e,\mathbf a,\mathbf j)$ that fixes the sum of the remaining two. We call the sequence of intersection numbers obtained by transferring one unit at a time between them a \emph{Tautological seesaw}. In the balancing conjecture, the two entries belong to the same vector. In the question above, they are $e_i$ and $j_w$.

\begin{introtheorem}[The Tautological seesaw polynomial]\label{thm:joint-tautological-lorentzian}
The exponential generating polynomial
\begin{equation}\label{eq:joint-tautological-polynomial}
 F(\mathbf x,\mathbf y,\mathbf z)
 =\sum_{|\mathbf e|+|\mathbf a|+|\mathbf j|=d}
 \langle\tau_{\mathbf e}\kappa_{\mathbf a}\lambda_{\mathbf j}\rangle_g
 \frac{\mathbf x^{\mathbf e}\mathbf y^{\mathbf a}\mathbf z^{\mathbf j}}
      {\mathbf e!\mathbf a!\mathbf j!}
\end{equation}
is Lorentzian or zero. On every Tautological seesaw the intersection numbers form a log-concave sequence with no internal zeros.
\end{introtheorem}

\begin{example}[A cross-family Tautological seesaw in genus two]\label{ex:genus-two-cross-family-seesaw}
On $\Mbar_{2,1}$, the exponent of $\psi_1$ and the index $j$ of $\lambda_j$ add up to four. The computation in Example~\ref{ex:genus-two-hodge-exchange} gives
\[
 \begin{array}{c|ccccc}
 (4-j,j) & (4,0) & (3,1) & (2,2) & (1,3) & (0,4) \\[3pt]
 5760\displaystyle\int_{\Mbar_{2,1}}\psi_1^{4-j}\lambda_j
         & 5 & 12 & 7 & 0 & 0
 \end{array}
\]

The nonzero terms satisfy $12^2>5\cdot7$. Notice that the maximum occurs at $(3,1)$, one step before we reach the balanced pair $(2,2)$. The last two terms vanish since the Hodge bundle has rank two and hence $\lambda_j=0$ for $j>2$.

\end{example}

Theorem~\ref{thm:joint-tautological-lorentzian} tells us that the positive terms of a Tautological seesaw occur consecutively. A natural question to ask is whether we can decide which terms are positive by looking only at the indices of the $\lambda$-classes.

\begin{introtheorem}[Positive mixed intersections]\label{thm:intro-positivity}
Suppose that $|\mathbf e|+|\mathbf a|+|\mathbf j|=d$. For $g\geq2$, the intersection number $\langle\tau_{\mathbf e}\kappa_{\mathbf a}\lambda_{\mathbf j}\rangle_g$ is positive if and only if $j_w\leq g$ for all $w$, at most one $j_w$ equals $g$, and $|\mathbf j|\leq3g-3$. In genera zero and one, it is positive if and only if $|\mathbf j|\leq g$.
\end{introtheorem}

For $g \ge 2$, the necessity of the three conditions follows from the geometry of the Hodge bundle. Its rank gives $\lambda_j=0$ for $j>g$, and Mumford's relation gives $\lambda_g^2=0$. Since the $\lambda$-classes are pulled back from $\Mbar_g$, their product vanishes in codimension greater than $3g-3$. The point of Theorem~\ref{thm:intro-positivity} is that these conditions suffice and once they are satisfied, every distribution of the remaining degree among the $\psi$- and $\kappa$-classes gives a positive intersection. Specially, when $\ell=0$, every monomial of degree $d$ occurs in the Lorentzian polynomial $F(\mathbf x,\mathbf y)$ with a positive coefficient. An open question then would be to determin when this polynomial \emph{strictly} is Lorentzian.

\begin{introtheorem}[Strict Lorentzianity]\label{thm:intro-strict}\label{thm:strict-psi-kappa-all-genera}
Take $\ell=0$ and $n+m\geq1$. The polynomial $F(\mathbf x,\mathbf y)$ is strictly Lorentzian if and only if $g\ne1$ or $n=1$. In these cases every Tautological seesaw is strictly log-concave at each interior term.
\end{introtheorem}

\textbf{Idea of the proofs of Theorems~\ref{thm:joint-tautological-lorentzian}--\ref{thm:intro-strict}.}
The $\psi$-classes are already nef divisors. We write each $\kappa_a$ as the pushforward of $\psi_{n+1}^{a+1}$ from the universal curve. In positive genus, Mumford's relation allows us to write $\lambda_j$ as the pushforward of $c_1(\mathcal O(1))^{g-1+j}$ from $\mathbb P(\mathbb E)$. We take a separate copy for each factor so that the exponents can vary independently. On a smooth projective alteration of the fibre product, the volume polynomial of the resulting nef divisors is Lorentzian by the theorem of Br\"and\'en and Huh~\cite{BrandenHuh2020}. Differentiating once in each $y_r$ and, in positive genus, $g-1$ times in each $z_w$ gives $F$ up to a positive factor. 

For Theorem~\ref{thm:intro-positivity} we use the $M$-convexity of the support of $F$. When nonempty, this support is determined by the largest total degree attained on each subset of the variables. For instance, in genus $g\geq2$, the indices of two $\lambda$-classes can add up to at most $2g-1$ in a nonzero intersection. The positivity of $\int_{\Mbar_g}\kappa_{g-2}\lambda_g\lambda_{g-1}$ shows that this bound is sharp~\cite{FaberPandharipandeLogarithmic2000}.

For Theorem~\ref{thm:intro-strict}, once we know that all coefficients are positive, it remains to decide whether the Hessians of the quadratic derivatives of $F$ are nonsingular. Each such Hessian represents, up to a positive factor, an intersection pairing of the nef divisors above. For $g\geq2$, we use Hu's theorem~\cite{Hu2026Lefschetz} to show that a vector in its kernel gives a relation among the $\psi$-classes on $\Mbar_{g,n+m}$ modulo the boundary. By Arbarello and Cornalba~\cite{ArbarelloCornalba1998Cohomology}, all coefficients of such a relation vanish. In genus zero, we use the boundary divisors to show that the kernel is trivial. In genus one with at least two marked points, the string and dilaton equations give a Hessian with two equal rows.

Let us return to the balancing conjecture of Liu and Xu. When the two varying entries belong to the same vector, interchanging them leaves the integral unchanged. The corresponding Tautological seesaw is therefore symmetric and, by Theorem~\ref{thm:joint-tautological-lorentzian}, log-concave with no internal zeros.

\begin{introcorollary}[Balancing and extrema]\label{cor:intro-balancing}
In the notation of Theorem~\ref{thm:joint-tautological-lorentzian}, fix two of the vectors $\mathbf e,\mathbf a,\mathbf j$ and let the third be nonempty. For $p<q$, replacing two of its entries $(p,q)$ by $(p+1,q-1)$ cannot decrease the integral. When $\mathbf e$ or $\mathbf a$ varies, a balanced vector, whose entries differ by at most one, gives a maximum. Concentrating the degree in a single entry gives a minimum. Suppose now that $\ell=0$ and either $g\ne1$ or $n=1$. Then the increase is strict for $q\geq p+2$, and the maximizing and minimizing vectors are unique up to permutation.
\end{introcorollary}

How does the gain from balancing the indices of two $\lambda$-classes depend on the remaining insertions? Let $0\leq p\leq q-2$ with $p+q\leq d$ and replace $\lambda_p\lambda_q$ by $\lambda_{p+1}\lambda_{q-1}$. By Theorem~\ref{thm:joint-tautological-lorentzian}, the exponential generating polynomials in the remaining variables are Lorentzian or zero both before and after balancing. By Corollary~\ref{cor:intro-balancing}, subtracting the former from the latter gives a polynomial with nonnegative coefficients. In general, such a difference need not be Lorentzian. What is special here is that $\lambda_{p+1}\lambda_{q-1}-\lambda_p\lambda_q$ is a Schur class of the Hodge bundle. In Section~\ref{sec:schur-extension}, we use this fact to prove that the exponential generating polynomial of these balancing differences is \textbf{Lorentzian}. In particular, balancing the indices of a second, disjoint pair of $\lambda$-classes cannot decrease the gain from balancing the first.

For pure descendants, Schmitt applied the Khovanskii--Teissier inequalities to the nef $\psi$-classes and showed that a balanced exponent vector maximizes $\langle\tau_{\mathbf e}\rangle_g$. The minimum is $1/(24^g g!)$, independently of the number of markings~\cite{Schmitt2025}. Does the maximum also admit a simple description? We answer this question of Schmitt~\cite[Question~1.5]{Schmitt2025} for every stable pair $(g,n)$ with $n\geq1$. In Theorem~\ref{thm:balanced-descendant-recursion} we compute the maximum by induction on the genus. This includes the range $1\leq n<3g-3$, where every entry of a balanced vector is at least two and there is no $\tau_1$ to remove by the dilaton equation. For $g\geq2$, Proposition~\ref{prop:balanced-scalar-generating-function} gives a second recursion, this time in the number of marked points. Here we use the string equation to determine a single power series in two variables recording the multiplicities of the two possible exponents in a balanced vector. Since these multiplicities add up to $n$, it suffices to compute the series up to total degree $n$.

In Example~\ref{ex:genus-two-cross-family-seesaw}, let us start at $\psi_1^2\lambda_2$ and move one step at a time towards $\psi_1^4$. Dividing the three intersection numbers by their sum gives us the probabilities $7/24$, $1/2$ and $5/24$ for $0$, $1$ and $2$ steps, respectively. Inspired by our earlier work with Corominas and Giacchetto on $\psi$-class intersection numbers~{\cite{HashemiCorominasGiacchetto2025}}, we asked how this distribution changes as the genus grows. 
For $g\geq1$, let $k=g-j$ be the number of steps from $\lambda_g$ to $\lambda_j$ on the one-point Tautological seesaw. Having $c_{g,k}=\langle\tau_{2g-2+k}\lambda_{g-k}\rangle_g$ for the corresponding Hodge integral, by the formula of Faber and Pandharipande~\cite[Theorem~2]{FaberPandharipande2000}, we have
\[
 P_g(u)=\sum_{k=0}^g c_{g,k}u^k
 =[t^{2g}]\left(\frac{t/2}{\sin(t/2)}\right)^{u+1},
\]
where $P_0(u)=1$.

\begin{introtheorem}[Log-concavity and CLT for one-point Hodge integrals]
\label{thm:intro-one-point}
For every $g\geq0$, the coefficients of $P_g(u)$ are positive and form a log-concave sequence. For $g\geq1$, let $K_g$ be the number of steps to a term chosen with probability proportional to its value. Thus $\Pr(K_g=k)=c_{g,k}/P_g(1)$ for $0\leq k\leq g$. Write $\mu_g$ and $\sigma_g^2$ for the mean and variance of $K_g$. As $g\to\infty$, $(K_g-\mu_g)/\sigma_g$ converges in distribution to the standard normal law $\mathcal N(0,1)$. Moreover,
\[
\begin{aligned}
 \mu_g &= \log(2g)+\gamma-1-\frac{3}{4g}+O(g^{-2}),\\
 \sigma_g^2 &= \log(2g)+\gamma-\frac{\pi^2}{6}-\frac{5}{4g}+O(g^{-2}),
\end{aligned}
\]
where $\gamma$ is Euler's constant.
\end{introtheorem}

For $g\geq1$, the positivity of the $c_{g,k}$ follows from Theorem~\ref{thm:intro-positivity}. Their log-concavity follows from Theorem~\ref{thm:joint-tautological-lorentzian}, even though $P_g(u)$ has nonreal zeros for every $g\geq3$ (Corollary~\ref{cor:cosecant-coefficients}). In Proposition~\ref{prop:one-point-limit-law} we apply singularity analysis~\cite{FlajoletOdlyzko1990} to the Faber--Pandharipande series at $t=\pm2\pi$ and deduce the central limit theorem from Hwang's quasi-powers theorem~\cite{Hwang1998}.

Combining log-concavity with the central limit theorem, we show in \hyperref[cor:one-point-mode]{Corollary~\ref*{cor:one-point-mode}} that we reach the largest term of the one-point Tautological seesaw after $\log(2g)+o(\sqrt{\log g})$ steps from $\lambda_g$. Looking at the distributions in \hyperref[fig:one-point-distribution]{Figure~\ref*{fig:one-point-distribution}}, we noticed that in genera $16$, $128$ and $1024$ the peaks occur after $3$, $5$ and $7$ steps, respectively. \textbf{In all three cases the number of steps is prime.}

Suppose now that the peak lies strictly between two consecutive primes. What if we compute the one-point Hodge integrals \(c_{g,k}\) only for prime values of \(k\)? How close can we come to the maximum as the genus grows? As we show in the proof of \hyperref[prop:prime-gaps]{Proposition~\ref*{prop:prime-gaps}}, moving $o(\sigma_g)$ steps away from a maximizing index changes the intersection number by a factor of $1+o(1)$. Since $\sigma_g\sim\sqrt{\log(2g)}$, it would therefore suffice to find a prime within $o(\sqrt{\log(2g)})$ of $\log(2g)$.

\begin{introconjecture}[Prime steps]
Starting from $\lambda_g$, we can recover the largest one-point Hodge integral asymptotically by taking a prime number of steps. More precisely,
\[
\max_{\substack{p\leq g\\p\ \mathrm{prime}}}c_{g,p}
\sim
\max_{0\leq k\leq g}c_{g,k}
\qquad (g\to\infty).
\]
\end{introconjecture}

In \hyperref[prop:prime-gaps]{Proposition~\ref*{prop:prime-gaps}}, we prove that this conjecture on one-point Hodge integrals is equivalent to the estimate $q-p=o(\sqrt p)$ for consecutive primes $p<q$ as $p\to\infty$. To see the connection with Legendre's conjecture~\cite[Conjecture~1.1]{ChamberlandStraub2026}, notice that this estimate would give $\sqrt q-\sqrt p=(q-p)/(\sqrt q+\sqrt p)=o(1)$. Thus, for every sufficiently large integer $n$, the interval $(n,n+1)$ would contain the square root of a prime. In other words, there would be a prime strictly between $n^2$ and $(n+1)^2$.

\subsection*{Acknowledgements}
I thank Johannes Schmitt, Gergely Bérczi, Young-Hoon Kiem and Rahul Pandharipande for useful discussions. I also thank the SwissMAP Research Station in Les Diablerets for its hospitality during the conference \href{https://indico.global/event/9671/}{\emph{Moduli of curves and abelian varieties}}.

\subsection*{AI Declaration}
In the first stage of this work, I used FlowBoost~\cite{BercziHashemiKluver2026} to search for extremal tautological intersections. Then, I began discussing the results with ChatGPT as a \textit{silicon colleague} that gave me the opportunity to extend the horizon of my understanding further. I also used ChatGPT to help draft parts of the manuscript and, in the final stages, to proofread and polish the text.
Even though I used AI to brainstorm and to work on proofs, the results and the exposition of this paper are \textbf{not} due to self-generating goals and internally driven actions of an AI sentient. Every single lemma, defenition, conjecture and the path to the theorems were designed, investigated, studied and formulated by me. I went though reading many papers and resources, working out explcite examples and proofs, and have done my own explorations externally with joy as a mathematician.

\subsection*{Bibliographical note}
I began this project at the workshop in Les Diablerets in May~2026. On 29~October~2026, while this work was in progress, Liu and Xu posted their proof of the balancing conjecture~\cite{LiuXu2026}.

\subsection*{Outline}
Section~\ref{sec:lorentzian-slices} gives the properties of Lorentzian polynomials used on slices. Section~\ref{sec:schur-volumes} constructs the nef divisors and proves Theorem~\ref{thm:joint-tautological-lorentzian}. Sections~\ref{sec:mixed-positivity} and~\ref{sec:strictness} determine the positive coefficients and prove Theorem~\ref{thm:intro-strict}. Section~\ref{sec:balancing} deduces the balancing inequalities and their extrema, and Section~\ref{sec:cosecant} proves Theorem~\ref{thm:intro-one-point} on the coefficients of the cosecant series. Section~\ref{sec:schur-extension} allows Schur classes of the Hodge bundle in the background, using the positivity theorems of Ross--Toma and Lu--Zheng. Appendix~\ref{app:balanced-recursion} gives the recursion for the balanced descendant maximum.

\section{Lorentzian polynomials and slices}
\label{sec:lorentzian-slices}

With the factorial convention of Theorem~\ref{thm:joint-tautological-lorentzian}, we show that Lorentzianity gives log-concavity and no internal zeros for the intersection numbers on each two-coordinate slice.

\begin{definition}[Mixed descendant integral]\label{def:mixed-descendant-integral}
In a comparison of intersection numbers, the \emph{background} is the product of the factors held fixed. In the descendant integral we write $\Theta$ for the background, and unless other classes are specified, $\Theta$ is a product of $\kappa$- and $\lambda$-classes. For nonnegative exponents $e_1,\ldots,e_n$ of the $\psi$-classes, the \emph{mixed descendant integral} is
\begin{equation}\label{eq:mixed-descendant-notation}
 \langle\tau_{e_1}\cdots\tau_{e_n}\Theta\rangle_g
 =\int_{\Mbar_{g,n}}\Theta\prod_{i=1}^n\psi_i^{e_i}.
\end{equation}
\end{definition}

When a marked point carries no $\psi$-class ($e_i=0$), we write $\tau_0$ and if no background classes are present, we set $\Theta = 1$. An intersection integral has top degree (yielding a scalar value) when its total codimension matches the dimension of the moduli space, $\sum_{i=1}^n e_i + \operatorname{codim}(\Theta) = 3g - 3 + n.$

To systematically organize these integrals, we assign variables to track each class family:
\begin{itemize}
  \item $x_i$ registers the exponent $e_i$ of $\psi_i$;
  \item $y_r$ records the degree $a_r$ of the $r$th $\kappa$-class;
  \item $z_w$ records the index $j_w$ of the $w$th $\lambda$-class.
\end{itemize}
For brevity, we abbreviate products as $\tau_{\mathbf{e}} = \prod_i \tau_{e_i}$, $\kappa_{\mathbf{a}} = \prod_r \kappa_{a_r}$, and $\lambda_{\mathbf{j}} = \prod_w \lambda_{j_w}$. For example, on $\Mbar_{2,2}$, consider the product $\psi_2 \kappa_2 \kappa_1 \lambda_1$. Since only the second marking carries a $\psi$-class, the exponent vector, degree vector and index vector are $\mathbf{e} = (0,1), \mathbf{a} = (2,1), \mathbf{j} = (1).$  This product corresponds to the polynomial term, 
$$\langle \tau_0 \tau_1 \kappa_2 \kappa_1 \lambda_1 \rangle_2 \, \frac{x_2 y_1^2 y_2 z_1}{2!}.$$

Here, in $y_1^2$, the subscript $1$ labels the first $\kappa$-slot, while the exponent $2$ records its degree $a_1=2$. The factor $2! = \mathbf{a}!$ reflects the factorial normalization.

\begin{definition}[Slices and Tautological seesaws]
\label{def:slice}
Let $N \ge 1$ and $d \ge 0$ be integers. Let $D \colon \{\mathbf{v} \in \Z_{\ge 0}^N \mid |\mathbf{v}| = d\} \longrightarrow \mathbb{R}_{\ge 0}$ be a non-negative function on degree-$d$ multi-indices.
\begin{enumerate}
\item \textbf{Slices:} For $N\geq2$, fix a vector $\mathbf{v}$ in the domain and an ordered pair $(i,k)$ of distinct coordinate indices. Set $q = v_i + v_k$. For each $t \in \{0, \dots, q\}$, let $\mathbf{v}(t)$ be the vector obtained from $\mathbf{v}$ by replacing $(v_i, v_k)$ with $(t, q-t)$. The corresponding \emph{slice} is the sequence $(S_t)_{t=0}^q$ defined by $S_t = D(\mathbf{v}(t))$.
\item \textbf{Tautological seesaws:} On $\Mbar_{g,n}$, take $N = n + m + \ell$ and total codimension $d = 3g - 3 + n$. Let $D(\mathbf{e}, \mathbf{a}, \mathbf{j}) = \langle \tau_{\mathbf{e}} \kappa_{\mathbf{a}} \lambda_{\mathbf{j}} \rangle_g$ evaluate the raw mixed intersection integral (prior to factorial normalization). A slice of this function is called a \emph{Tautological seesaw}.
\item \textbf{Types and Support:} A seesaw is a \emph{cross-family slice} if the active indices $i$ and $k$ belong to different blocks of $(\mathbf{e}, \mathbf{a}, \mathbf{j})$. A non-negative sequence $(S_t)_{t=0}^q$ has \emph{no internal zeros} if its support $\{t \in \{0, \dots, q\} \mid S_t > 0\}$ is empty or forms a single contiguous interval of integers.
\end{enumerate}
\end{definition}

\begin{definition}[Support and $M$-Convexity] 
\label{def:seesaw-support-m-convexity} 
Let $D$ be the mixed intersection function of Definition~\ref{def:slice}. In the Tautological seesaw polynomial $F$, the monomial corresponding to $\mathbf{v} = (\mathbf{e}, \mathbf{a}, \mathbf{j})$ carries coefficient $D(\mathbf{v}) / (\mathbf{e}!\,\mathbf{a}!\,\mathbf{j}!)$. The \emph{support} of $F$ is the set of vectors with strictly positive intersection numbers, 
\[ \operatorname{supp}(F) = \{\mathbf{v} \in \operatorname{dom}(D) \mid D(\mathbf{v}) > 0\}. \] 
Let $\delta_i$ be the $i$th standard basis vector of $\Z^N$. A subset $\mathcal{S} \subseteq \{\mathbf{v} \in \Z_{\ge 0}^N \mid |\mathbf{v}| = d\}$ is \emph{$M$-convex} if it satisfies the symmetric exchange property that says for any $\mathbf{u}, \mathbf{v} \in \mathcal{S}$ and any coordinate $i$ with $u_i > v_i$, there exists a coordinate $k$ with $u_k < v_k$ such that both exchanged vectors remain in $\mathcal{S}$, 
\[ \mathbf{u} - \delta_i + \delta_k \in \mathcal{S} \qquad \text{and} \qquad \mathbf{v} - \delta_k + \delta_i \in \mathcal{S}. \] 
\end{definition}

To study how top-degree intersection numbers change when we redistribute codimension, we first consider one-dimensional paths in the space of exponent vectors $(\mathbf{e}, \mathbf{a}, \mathbf{j})$. Along a \emph{Tautological seesaw}, as in Definition~\ref{def:slice}, we hold all but two coordinates fixed and track the raw intersection numbers as we transfer one unit of degree at a time between the two remaining classes. Such a slice has \emph{no internal zeros} if every term between two positive terms is positive. To study log-concavity and the absence of internal zeros on all slices, we turn to the polynomial $F$ and its support. Definition~\ref{def:seesaw-support-m-convexity} identifies $\operatorname{supp}(F)\subseteq\Z_{\geq0}^N$ with the set of exponent vectors for which the intersection number is positive. It also recalls the exchange property that defines $M$-convexity in Murota's discrete convex analysis. A line segment joining two points of a convex polytope lies entirely in the polytope. If $\operatorname{supp}(F)$ is $M$-convex, the exchange property gives a similar conclusion along a two-coordinate slice. Whenever two exponent vectors on the slice belong to the support, every integer point between them belongs to it as well. Thus the positive indices on every nonzero Tautological seesaw form an interval of integers.

\begin{definition}[Lorentzian polynomials]
\label{def:lorentzian} 
Let $P$ be a homogeneous real polynomial of degree $d$ in $N \ge 1$ variables, expanded with factorial normalization as 
\[ P(\mathbf{x}) = \sum_{|\alpha|=d} b_\alpha \frac{\mathbf{x}^\alpha}{\alpha!}, \] where $b_\alpha = 0$ for any missing monomial. For the Tautological seesaw polynomial $F$, the divided-power coefficient $b_\alpha$ is the raw mixed intersection number $D(\alpha)$ from Definition~\ref{def:slice}. 
\begin{enumerate}
\item \textbf{Hessian Matrices ($d \ge 2$):} For any multi-index $\beta \in \Z_{\ge 0}^N$ of degree $|\beta| = d-2$, let $\partial^\beta = \prod_{i=1}^N (\partial/\partial x_i)^{\beta_i}$. The Hessian of the quadratic derivative $\partial^\beta P$ is the constant $N \times N$ matrix 
\[ \operatorname{Hess}(\partial^\beta P) = \left( \frac{\partial^2(\partial^\beta P)}{\partial x_i \, \partial x_k} \right)_{1 \le i,k \le N} = \bigl( b_{\beta + \delta_i + \delta_k} \bigr)_{1 \le i,k \le N}. \]
 \item \textbf{Lorentzian Property ($d \ge 2$):} 
 \begin{itemize} \item $P$ is \emph{strictly Lorentzian} if every $b_\alpha > 0$ and, for every $\beta$ with $|\beta|=d-2$, $\operatorname{Hess}(\partial^\beta P)$ has signature $(1, N-1)$ (exactly 1 positive and $N-1$ negative eigenvalues, counted with multiplicity). 
 \item $P$ is \emph{Lorentzian} if every $b_\alpha \ge 0$, its support $\operatorname{supp}(P)$ is $M$-convex (Definition~\ref{def:seesaw-support-m-convexity}), and each such Hessian has at most 1 positive eigenvalue. 
 \end{itemize} 
 \item \textbf{Low Degrees and Closure:} For $d \le 1$, $P$ is strictly Lorentzian (resp.\ Lorentzian) if all $b_\alpha > 0$ (resp.\ $b_\alpha \ge 0$). In any degree, $P$ is Lorentzian if and only if it lies in the coefficientwise closure of strictly Lorentzian polynomials of the same degree and variables \cite{BrandenHuh2020}. 
 \end{enumerate} 
 \end{definition}

\begin{remark}\label{rem:lorentzian-properties}
For $N\geq1$, the zero polynomial is Lorentzian in every degree. When there are no variables, we regard a nonnegative constant as Lorentzian in degree zero and allow the zero polynomial in every degree. In Theorem~\ref{thm:joint-tautological-lorentzian}, \emph{Lorentzian or zero} allows for the case in which all the intersection numbers defining $F$ vanish. Partial differentiation and linear substitutions with nonnegative coefficients preserve Lorentzianity \cite[Theorem~2.10 and Corollary~2.11]{BrandenHuh2020}. In particular, we may differentiate, set variables to zero, and apply the exchange property of Definition~\ref{def:seesaw-support-m-convexity} to the resulting support.

\end{remark}

Having established the definitions of Tautological seesaws, $M$-convexity, and Lorentzian polynomials, we now state the main analytic machnary connecting them. The following lemma basically translates the global Lorentzian structure of $P(\mathbf{x})$ into two concrete local features along any two-coordinate slice. 

\begin{lemma}[Log-concavity and no internal zeros on slices]
\label{lem:lorentzian-slices} 
Let $P(\mathbf{x}) = \sum_{|\alpha|=d} b_\alpha \mathbf{x}^\alpha / \alpha!$ be a Lorentzian polynomial. For any fixed coordinate pair $(i,k)$, let $(S_t)_{t=0}^q$ be the slice sequence $S_t = b_{\mathbf{v}(t)}$ for $t \in \{0, \dots, q\}$ defined in Definition~\ref{def:slice}. Then $(S_t)_{t=0}^q$ is log-concave, satisfying \[ S_t^2 \ge S_{t-1} S_{t+1} \qquad \text{for all } 1 \le t \le q-1, \] and has no internal zeros, meaning its support $\{t \in \{0, \dots, q\} \mid S_t > 0\}$ is either empty or forms an interval of integers. 
\end{lemma}

\begin{proof}
For $q\leq1$ both assertions are immediate. Fix $1\leq t<q$. The $i$th and $k$th coordinates of $\mathbf v(t)$ are $t$ and $q-t$, so $\beta=\mathbf v(t)-\delta_i-\delta_k$ is nonnegative and $|\beta|=d-2$. In $\partial^\beta P$, set all variables except $x_i,x_k$ to zero. With the factorial convention of Definition~\ref{def:lorentzian}, the resulting quadratic form and its Hessian in the order $x_i,x_k$ are
\[
 \frac{S_{t+1}}{2}x_i^2+S_t x_i x_k+\frac{S_{t-1}}{2}x_k^2
 \qquad\text{and}\qquad
 \begin{pmatrix} S_{t+1} & S_t \\ S_t & S_{t-1} \end{pmatrix}.
\]
By Remark~\ref{rem:lorentzian-properties}, the quadratic form is Lorentzian, so its Hessian has at most one positive eigenvalue. Its trace $S_{t+1}+S_{t-1}$ is nonnegative. A positive determinant would therefore force both eigenvalues to be positive. Hence $S_{t-1}S_{t+1}-S_t^2\leq0$, which proves log-concavity.

Now suppose $S_r,S_s>0$ with $r<s$. Then $\mathbf v(r),\mathbf v(s)\in\operatorname{supp}(P)$, and this support is $M$-convex by Definition~\ref{def:lorentzian}. The only coordinate in which $\mathbf v(r)$ exceeds $\mathbf v(s)$ is $k$, and the only one in which it falls short is $i$. The exchange property of Definition~\ref{def:seesaw-support-m-convexity} therefore gives $\mathbf v(r+1)=\mathbf v(r)-\delta_k+\delta_i\in\operatorname{supp}(P)$. Repeating this exchange with $\mathbf v(s)$ fixed gives $S_t>0$ for every $r\leq t\leq s$. Thus the slice has no internal zeros.
\end{proof}

\begin{example} 
On $\Mbar_{0,6}$, we fix the background class $\Theta=\kappa_1$, which has codimension one. Since $\dim\Mbar_{0,6}=3$, we have $e_1+a_1=2$. Thus the slice in the ordered pair $(e_1,a_1)$ is given by $S_t=\int_{\Mbar_{0,6}}\kappa_1\psi_1^t\kappa_{2-t}$ for $0\leq t\leq2$. Let us move one unit of degree at a time from $\psi_1$ to the $\kappa$-factor. Starting with $(e_1,a_1)=(2,0)$, we pass through $(1,1)$ and end at $(0,2)$.

\[
\begin{aligned}
S_2&=\int_{\Mbar_{0,6}}\kappa_1\psi_1^2\kappa_0
    =4\int_{\Mbar_{0,6}}\kappa_1\psi_1^2=24,\\
S_1&=\int_{\Mbar_{0,6}}\kappa_1^2\psi_1=26,\\
S_0&=\int_{\Mbar_{0,6}}\kappa_1\kappa_2=9.
\end{aligned}
\]

Thus, moving degree from $\psi_1$ to the $\kappa$-factor gives the sequence of raw intersection numbers $(S_2,S_1,S_0)=(24,26,9)$.
For this example, take $m=2$ and $\ell=0$ in Theorem~\ref{thm:joint-tautological-lorentzian}. The variable $y_1$ records the degree $a_1$ of the varying $\kappa$-class, and $y_2$ records the degree $a_2$ of the second $\kappa$-class. The Tautological seesaw polynomial $F(\mathbf{x},\mathbf{y})$ normalizes each intersection number by dividing it by the product of the coordinate factorials. The term corresponding to $S_t$ is therefore $S_t x_1^t y_1^{2-t}y_2/(t!(2-t)!)$.

To fix the background $\kappa_1$, we differentiate $F$ once in $y_2$ and then set $y_2=0$. This selects $a_2=1$ and reduces the degree from three to two. We also set $x_2=\cdots=x_6=0$ to fix the exponents of all other $\psi$-classes at zero. Restricting this derivative to the two active variables $(x_1, y_1)$ gives the homogeneous quadratic
\[
\begin{aligned}
P(x_1, y_1)
&=\left.\frac{\partial F}{\partial y_2}\right|_{x_2=\cdots=x_6=y_2=0}\\
&=\frac{S_2}{2!}x_1^2+S_1x_1y_1+\frac{S_0}{2!}y_1^2\\
&=12 x_1^2 + 26 x_1 y_1 + \frac{9}{2} y_1^2.
\end{aligned}
\]
The Hessian of $P$ in the order $x_1,y_1$ is
\[
\operatorname{Hess}(P)
=\begin{pmatrix}S_2&S_1\\ S_1&S_0\end{pmatrix}
=\begin{pmatrix}24&26\\26&9\end{pmatrix}.
\]

As in Lemma~\ref{lem:lorentzian-slices}, the middle term $S_1=26$ appears in both off-diagonal entries. Notice how moving one unit of degree from the $\kappa$-factor to the exponent of $\psi_1$ gives the neighbour $S_2=24$ in the upper-left entry. Moving one unit in the other direction from $(1,1)$ gives $S_0=9$ in the lower-right entry.
Since $P$ is Lorentzian, its Hessian has at most one positive eigenvalue. Its trace is $33$, so its determinant must be nonpositive. Here $\det\operatorname{Hess}(P)=24\cdot9-26^2=-460$, giving the log-concavity inequality $26^2\geq24\cdot9$.
\end{example}

\section{Building the Tautological seesaw}\label{sec:building-seesaw}\label{sec:schur-volumes}

By Lemma~\ref{lem:lorentzian-slices}, the slice log-concavity and interval support of Theorem~\ref{thm:joint-tautological-lorentzian} follow once we establish that the generating polynomial $F$ is Lorentzian or zero. Lorentzian polynomials arise naturally as top-degree volume polynomials of nef divisors on smooth projective varieties \cite{BrandenHuh2020}. However, $\kappa$- and $\lambda$-classes are not inherently divisors on $\Mbar_{g,n}$. Thus, we need to construct a smooth projective variety on which we can compute these intersection numbers using nef divisors. We achieve this by lifting $\kappa$-classes to fibre powers of the universal curve and replacing $\lambda$-classes with tautological bundles on projective towers over $\Mbar_{g,n}$. We represent the intersection numbers in $F$, up to a common positive factor, as intersections of nef divisors and apply the volume-polynomial theorem and Lemma~\ref{lem:lorentzian-slices} to prove Theorem~\ref{thm:joint-tautological-lorentzian}.

\subsection*{Products of \texorpdfstring{$\kappa$}{kappa}-classes on fibre powers}

Single Arbarello--Cornalba classes, also known as $\kappa$-classes are defined by pushforward along the forgetful map $\pi \colon \Mbar_{g,n+1} \to \Mbar_{g,n}$ as $\kappa_a = \pi_*(\psi_{n+1}^{a+1})$ \cite{ArbarelloCornalba1996}. Now, if we want to push forward products of $\psi$-classes from $\Mbar_{g,n+2}$, this introduces additional terms (for instance, $\psi_{n+1}^2 \psi_{n+2}^3 \mapsto \kappa_1\kappa_2 + \kappa_3$ \cite{KMZ1996}). To obtain pure products of $\kappa$-classes without these additional terms, we place each extra marked point on an independent fiber copy \cite{Hassett2003}. For instance, for $m=2$ copies, we take the 
$$\mathcal{C}^2 = \Mbar_{g,n+1} \times_{\Mbar_{g,n}} \Mbar_{g,n+1}$$
where pulling back $\psi_{n+1}^2$ and $\psi_{n+1}^3$ from their respective copies and applying flat base change and the projection formula yields the exact product $\kappa_1\kappa_2$ upon pushing forward to $\Mbar_{g,n}$.

In general, a product of $m \ge 1$ $\kappa$-classes is represented on the $m$-fold fiber power of the universal curve:
\begin{equation}\label{eq:fibre-power}
  \mathcal{C}^m = \underbrace{\Mbar_{g,n+1} \times_{\Mbar_{g,n}} \cdots \times_{\Mbar_{g,n}} \Mbar_{g,n+1}}_{m \text{ copies}}, \qquad \pi^m \colon \mathcal{C}^m \longrightarrow \Mbar_{g,n}.
\end{equation}
Hassett identifies this fibre power with the moduli stack of weighted pointed stable curves in which the original $n$ markings have weight one and the $m$ additional markings have weight zero \cite{Hassett2003}. The additional markings may coincide with one another, lie at an original marking, or lie at a node.
The map $\pi^m$ forgets the $m$ additional markings. For $1 \le r \le m$, let $\operatorname{pr}_r \colon \mathcal{C}^m \to \Mbar_{g,n+1}$ denote projection onto the $r$th factor, let $\operatorname{pr}_{\widehat{r}} \colon \mathcal{C}^m \to \mathcal{C}^{m-1}$ omit the $r$th factor, and define $\widetilde{\psi}_r = \operatorname{pr}_r^*(\psi_{n+1})$. These maps fit into the Cartesian diagram:
\[
\begin{tikzpicture}[baseline=(current bounding box.center),>=Latex]
  \node (power) at (0,0) {$\mathcal{C}^m$};
  \node (curve) at (4.8,0) {$\Mbar_{g,n+1}$};
  \node (smaller) at (0,-1.8) {$\mathcal{C}^{m-1}$};
  \node (base) at (4.8,-1.8) {$\Mbar_{g,n}$};
  \draw[->] (power) -- node[above] {$\operatorname{pr}_r$} (curve);
  \draw[->] (power) -- node[left] {$\operatorname{pr}_{\widehat{r}}$} (smaller);
  \draw[->] (curve) -- node[right] {$\pi$} (base);
  \draw[->] (smaller) -- node[below] {$\pi^{m-1}$} (base);
\end{tikzpicture}
\]
We set $\mathcal{C}^0 = \Mbar_{g,n}$ with $\pi^0 = \operatorname{id}$, and $\mathcal{C}^1 = \Mbar_{g,n+1}$ with $\pi^1 = \pi$. Lemma~\ref{lem:fibre-power-lift} carries out these pushforwards in general.

\begin{lemma}[Products of pushforwards]\label{lem:fibre-power-lift}
For every $\mathbf a\in\Z_{\geq0}^m$, pushing forward to $\Mbar_{g,n}$ gives
\[
 (\pi^m)_*\left(\prod_{r=1}^m\widetilde\psi_r^{a_r+1}\cap[\mathcal C^m]\right)
 =\kappa_{\mathbf a}\cap[\Mbar_{g,n}].
\]
In particular, if $\gamma$ is a Chow class on $\Mbar_{g,n}$ of codimension $3g-3+n-|\mathbf a|$, then
\begin{equation}\label{eq:fibre-power-lift}
 \int_{\Mbar_{g,n}}\gamma\kappa_{\mathbf a}
 =\int_{\mathcal C^m}(\pi^m)^*\gamma
       \prod_{r=1}^m\widetilde\psi_r^{a_r+1}.
\end{equation}
\end{lemma}

\begin{proof}
For $m=0$ the pushforward is the identity, and for $m=1$ it is the definition of $\kappa_{a_1}$. To see how the product arises, consider $m=2$. We first project from the fibre square $\mathcal C^2$ to the first copy of the universal curve. This projection is the base change of $\pi$ along $\pi$. For a class pulled back from the second copy, flat base change says that we can push it forward along $\pi$ on that copy and then pull the result back to the first. In particular, the pushforward of $\widetilde\psi_2^{a_2+1}$ to the first copy is $\pi^*\kappa_{a_2}$. The factor $\widetilde\psi_1^{a_1+1}$ is pulled back from the first copy. We can therefore apply the projection formula, which gives the class $\psi_{n+1}^{a_1+1}\pi^*\kappa_{a_2}$ on that copy. Pushing forward once more along $\pi$ gives
\[
 (\pi_*\psi_{n+1}^{a_1+1})(\pi_*\psi_{n+1}^{a_2+1})
 =(\pi^2)_*\bigl(\widetilde\psi_1^{a_1+1}\widetilde\psi_2^{a_2+1}\bigr).
\]
For each additional copy, we repeat the same pushforward using another cartesian square for the flat map $\pi$. This proves the class identity for all $m$ by induction. Since $\Mbar_{g,n}$ is smooth, a Chow class $\gamma$ on the base acts by pullback on the possibly singular fibre power. Applying the projection formula and taking degrees gives \eqref{eq:fibre-power-lift}. For an arbitrary $\gamma$, its component of the indicated codimension determines both degrees. These operations are available in rational Chow theory for Deligne--Mumford stacks \cite{Vistoli1989}.
\end{proof}

\subsection*{A smooth projective alteration}

Br\"and\'en--Huh's volume-polynomial theorem states that volume polynomials of nef divisors on an irreducible projective variety are Lorentzian \cite[Theorem~4.6]{BrandenHuh2020}. The fibre power $\mathcal{C}^m$ is a possibly singular Deligne–Mumford stack. A finite surjective cover by an integral projective scheme suffices for this application. We use a smooth projective alteration so that the same variety also supports the Schur-class argument in Section~\ref{sec:schur-extension}.

\begin{definition}
\label{def:smooth-projective-model} 
A \emph{smooth projective alteration} of an integral Deligne--Mumford stack $\mathcal{X}$ is a smooth projective scheme (or variety) $Y$ together with a proper, surjective, generically finite morphism $f \colon Y \to \mathcal{X}$. This adapts de Jong's notion of alterations \cite{deJong1996} to the setting of Deligne--Mumford stacks. 
\end{definition}

\begin{lemma}[Smooth projective alteration for the fibre power]
\label{prop:projective-model} 
The fiber product stack $\mathcal{C}^m$ is proper, reduced, and irreducible of dimension $3g - 3 + n + m$. There exists a smooth projective alteration $f \colon Y \to \mathcal{C}^m$ of positive degree $\deg f > 0$ such that $f_*[Y] = (\deg f)[\mathcal{C}^m]$. Consequently, pulling back classes scales all top-degree intersections by this positive degree: \[ \int_Y f^*\gamma = (\deg f) \int_{\mathcal{C}^m} \gamma \] for every operational Chow class $\gamma \in A^{3g-3+n+m}(\mathcal{C}^m)$. 
\end{lemma}

\begin{proof}
The map $\pi^m$ is proper and flat with geometrically reduced fibres. Since its base $\Mbar_{g,n}$ is proper, so is $\mathcal C^m$. A flat family with reduced fibres over a reduced base has reduced total space \cite{StacksProject}, so $\mathcal C^m$ is reduced. Every irreducible component dominates the irreducible base by flatness. The geometric generic fibre is a product of $m$ smooth integral curves, or a point for $m=0$. It follows that $\mathcal C^m$ is irreducible of dimension $3g-3+n+m$.

To construct the alteration, we first use the natural morphism from $\Mbar_{g,n+m}$ to $\mathcal C^m$. For $m=0$ it is the identity. For $m\geq1$, its component in the $r$th factor retains the $r$th additional marking, forgets the other $m-1$, and stabilizes the curve. The morphism is proper because its source is proper and its target is separated over $\Mbar_{g,n}$. Over the dense open locus of smooth curves where the additional points are pairwise distinct and avoid the original markings, we recover the inverse by marking those $m$ points on the smooth curve. Indeed, a contracted rational tail would force two additional points to coincide or one to meet an original marking. The morphism is therefore birational.

To obtain a smooth projective variety, we next construct a finite cover of $\Mbar_{g,n+m}$. This smooth proper stack has projective coarse space \cite{Knudsen1983III}. On its universal curve, the relative dualizing bundle twisted by the sum of the marked sections is relatively ample. A sufficiently high power restricts to a very ample line bundle with vanishing first cohomology on each fibre. By cohomology and base change, its direct image is a vector bundle whose fibre is the space of sections giving the embedding. An automorphism acting trivially on these sections fixes the embedded curve pointwise. The stabilizers therefore act faithfully on the fibres of this vector bundle, and the quotient criterion of \cite{EdidinHassettKreschVistoli2001} makes the stack a global quotient.

The covering theorem of Kresch--Vistoli \cite{KreschVistoli2004} now gives a nonempty finite flat cover by a smooth quasi-projective scheme. The covering scheme is proper because it is finite over the proper stack $\Mbar_{g,n+m}$. Since it is also quasi-projective, it is projective. A nonempty connected component $Y$ still covers the stack, since its image is open by flatness and closed by finiteness, and the stack is connected. Composing the cover $Y\to\Mbar_{g,n+m}$ with the birational morphism to $\mathcal C^m$ gives the required generically finite map $f$. Its positive rational degree includes the generic stabilizer contribution. Let $\gamma$ be an operational Chow class of codimension $\dim\mathcal C^m$. The projection formula gives
\[
 f_*\bigl(f^*\gamma\cap[Y]\bigr)
 =\gamma\cap f_*[Y]
 =(\deg f)\,\gamma\cap[\mathcal C^m].
\]
Taking degrees yields $\int_Y f^*\gamma=(\deg f)\int_{\mathcal C^m}\gamma$.
\end{proof}

In Section~\ref{sec:strictness}, we will use that our map $Y\to\Mbar_{g,n+m}$ is finite and flat. We use the same notation on $Y$ for the pullbacks of all classes. In particular, $\widetilde\psi_r$ denotes the pullback of $\psi_{n+1}$ from the $r$th copy of the universal curve. Composing the natural birational morphism $\Mbar_{g,n+m} \to \mathcal{C}^m$ with projection to the $r$th factor forgets all other extra markings and stabilizes the curve. For $m=1$, no points are forgotten and the pullback of $\psi_{n+1}$ is $\psi_{n+1}$.

For $m > 1$, the two classes differ along the boundary. When $m=2$, for example, the additional markings $p_{n+1}$ and $p_{n+2}$ may lie on an isolated rational tail. Forgetting $p_{n+2}$ destabilizes the tail, which contracts upon stabilization. While $\psi_{n+1}$ on $\Mbar_{g,n+2}$ uses the cotangent line at the marked point on the tail, the pullback uses the cotangent line on the stabilized curve at the smooth point to which the tail contracts. For $r=1,2$, let $\pi_r \colon \Mbar_{g,n+2} \to \Mbar_{g,n+1}$ retain $p_{n+r}$ and forget the other extra marked point. On $\Mbar_{g,n+2}$, the classes are related by~\cite[Lemma~3.1(ii)]{ArbarelloCornalba1998Cohomology}
\[
  \pi_r^* \psi_{n+1} = \psi_{n+r} - D_{n+1,n+2},
\]
where $D_{n+1,n+2}$ is the boundary divisor of rational tails carrying both extra markings and no original marking. Taking each $\widetilde\psi_r$ from its respective factor avoids these boundary corrections and produces the pure product of $\kappa$-classes in Lemma~\ref{lem:fibre-power-lift}. 

With the $\psi$- and $\kappa$-classes realized as intersections of nef divisors on $Y$, we now address the Hodge factors $\lambda_{\mathbf{j}}$. In the next part, we pass to a tower of projective bundles over $Y$ to express each Chern class $\lambda_{j_w}$ as the pushforward of a power of a single nef tautological divisor.

\subsection*{\texorpdfstring{$\lambda$}{lambda}-classes as powers of a nef divisor}
\label{subsec:hodge-indices}

A divisor is \emph{nef} if it intersects with every integral algebraic curve in a non-negative manner. A vector bundle is defined to be nef when the tautological quotient line bundle $\mathcal{O}(1)$ on its projectivization is a nef line bundle.
The $\psi$-classes $\psi_i$ and $\widetilde\psi_r$ on $Y$ are nef, because they are pullbacks of nef $\psi$-classes on moduli spaces of stable curves \cite{ArbarelloCornalbaGriffiths2011}.  The Hodge bundle $\mathbb{E}$ on moduli space is known to be semipositive/nef \cite{Fujita1978,Kollar1990}.

On the smooth projective alteration $Y$, consider the pulled-back family of the universal stable curve $p: C \to Y$. Because $p$ is flat and projective with connected nodal fibres (which are Du Bois and Gorenstein), Patakfalvi’s seminegativity theorem \cite[Theorem~1.1]{Patakfalvi2015} establishes that $R^1 p_* \mathcal{O}_C$ (the first higher direct image sheaf of $\mathcal{O}_C$ under $p$) is seminegative. Here, $\mathcal{O}_C$ is the structure sheaf of the total curve family $C$.
By Grothendieck relative duality, the dual $(R^1 p_* \mathcal{O}_C)^\vee$ is naturally isomorphic to the pulled-back Hodge bundle of rank $g$, $\mathbb{E} = p_* \omega_{C/Y}$, confirming that $\mathbb{E}$ is a nef vector bundle.

For $g \ge 1$, $\varpi: \mathbb{P}_Y(\mathbb{E}) \to Y$ is the bundle of 1-dimensional quotients of the Hodge bundle $\mathbb{E}$. The tautological quotient line bundle on $\mathbb{P}_Y(\mathbb{E})$ is $\mathcal{O}(1)$, and its first Chern class is denoted by $\zeta = c_1(\mathcal{O}(1))$, so because $\mathbb{E}$ is a nef vector bundle, its tautological class $\zeta$ is a nef divisor class on $\mathbb{P}_Y(\mathbb{E})$.

The fibres of $\varpi$ have dimension $g-1$, so to obtain a class of codimension $j$ on $Y$ we push forward a power of $\zeta$ of exponent $g-1+j$.

\begin{lemma}[$\lambda$-classes as Segre classes]\label{lem:hodge-segre}
Suppose $g\geq1$. For every integer $j\geq0$, the nef divisor class $\zeta$ on $\mathbb P_Y(\mathbb E)$ satisfies
\begin{equation}\label{eq:hodge-projective-pushforward}
 \varpi_*\bigl(\zeta^{g-1+j}\bigr)
 =\bigl[c(\mathbb E^\vee)^{-1}\bigr]_j
 =c_j(\mathbb E)=\lambda_j.
\end{equation}
Here $[\ ]_j$ denotes the codimension-$j$ component, so the middle term is the $j$th Segre class of $\mathbb E^\vee$. The same formula holds for the quotient bundle over $\Mbar_{g,n}$ before pullback to $Y$.
\end{lemma}

\begin{proof}
In the quotient convention, Fulton's projective-bundle formula computes $\varpi_*(\zeta^{g-1+j})$ as $[c(\mathbb E^\vee)^{-1}]_j$ \cite{Fulton1998}. To identify this Segre class with $\lambda_j$, we use Mumford's relation $c(\mathbb E)c(\mathbb E^\vee)=1$. It holds on $\Mbar_g$ for $g\geq2$ and hence on $\Mbar_{g,n}$ by pullback \cite{Mumford1983}. In genus one, the Hodge bundle pulls back from $\Mbar_{1,1}$, where $\lambda_1^2=0$ by dimension, giving the same relation. Thus $[c(\mathbb E^\vee)^{-1}]_j=c_j(\mathbb E)$ on $\Mbar_{g,n}$, and pulling back gives the identity on $Y$. For $j>g$ the class $\lambda_j$ vanishes by rank.
\end{proof}

Products of $\lambda$-classes are represented on separate projective-bundle copies by flat base change, just as in Lemma~\ref{lem:fibre-power-lift}.

\begin{remark}
The line convention used by Sauvaget for projectivized differentials gives the pushforward $(-1)^j\lambda_j$ \cite{Sauvaget2019}. Our quotient convention gives the $\lambda$-class with positive sign and makes $\zeta$ nef.
\end{remark}

\subsection*{Proof of Theorem~\ref{thm:joint-tautological-lorentzian}}
The nefness of the $\psi$-classes and the tautological quotient divisors allows us to apply the volume-polynomial theorem of Br\"and\'en--Huh \cite{BrandenHuh2020}. On a smooth projective variety the volume polynomial of nef divisors is Lorentzian. We may also keep a product of nef divisors fixed in the integrand. Give each divisor in that product its own variable, differentiate once in each of these variables, and then set them to zero. The resulting polynomial is Lorentzian by Remark~\ref{rem:lorentzian-properties}. Its quadratic inequalities are Khovanskii--Teissier inequalities \cite{Lazarsfeld2004}.

\begin{proof}[Proof of Theorem~\ref{thm:joint-tautological-lorentzian}]
Take the smooth projective alteration $f:Y\to\mathcal C^m$ from Lemma~\ref{prop:projective-model}. We will identify the Tautological seesaw polynomial $F$, up to the positive factor $\deg f$, with a volume polynomial in which we keep the powers accounting for the fibre dimensions fixed. For $g\geq1$, let $Y_\ell$ be the fibre product over $Y$ of $\ell$ copies of $\mathbb P_Y(\mathbb E)$, with $Y_0=Y$. Denote the nef tautological divisor from the $w$th copy by $\zeta_w$. We use the same notation for the divisors and their pullbacks to $Y_\ell$. The variety $Y_\ell$ is smooth and projective of dimension $d+m+\ell(g-1)$. Keeping one $\widetilde\psi_r$ for each curve copy and $g-1$ copies of each $\zeta_w$ in the integrand leaves degree $d$ for the varying divisors. By the volume-polynomial theorem, the polynomial
\begin{equation}\label{eq:joint-volume-upstairs}
 \frac1{d!}\int_{Y_\ell}
 \left(\prod_{r=1}^m\widetilde\psi_r\prod_{w=1}^{\ell}\zeta_w^{g-1}\right)
 \left(\sum_{i=1}^n x_i\psi_i+\sum_{r=1}^m y_r\widetilde\psi_r
       +\sum_{w=1}^{\ell}z_w\zeta_w\right)^d
\end{equation}
is Lorentzian or zero. Its coefficient of $\mathbf x^{\mathbf e}\mathbf y^{\mathbf a}\mathbf z^{\mathbf j}$ is
\begin{equation}\label{eq:joint-coefficient-extraction}
 \frac1{\mathbf e!\mathbf a!\mathbf j!}
 \int_{Y_\ell}\prod_i\psi_i^{e_i}
       \prod_r\widetilde\psi_r^{a_r+1}
       \prod_w\zeta_w^{g-1+j_w}
 =(\deg f)\,
 \frac{\langle\tau_{\mathbf e}\kappa_{\mathbf a}\lambda_{\mathbf j}\rangle_g}
      {\mathbf e!\mathbf a!\mathbf j!}.
\end{equation}
In positive genus we recover the coefficient downstairs by pushing forward along the following maps.
\[
\begin{tikzpicture}[baseline=(current bounding box.center),>=Latex]
 \node (quotients) at (0,0) {$Y_\ell$};
 \node (alteration) at (2.3,0) {$Y$};
 \node (power) at (4.6,0) {$\mathcal C^m$};
 \node (base) at (7.3,0) {$\Mbar_{g,n}$};
 \draw[->] (quotients) -- node[above] {$\operatorname{pr}$} (alteration);
 \draw[->] (alteration) -- node[above] {$f$} (power);
 \draw[->] (power) -- node[above] {$\pi^m$} (base);
\end{tikzpicture}
\]
For the genus-two example $\psi_2\kappa_2\kappa_1\lambda_1$ in Section~\ref{sec:lorentzian-slices},
the integrand on $Y_1$ is $\psi_2\widetilde\psi_1^3\widetilde\psi_2^2\zeta_1^2$.
The projection to $Y$ sends $\zeta_1^2$ to $\lambda_1$. Pushing forward along
$f$ contributes $\deg f$, and pushing forward along $\pi^2$ sends
$\widetilde\psi_1^3\widetilde\psi_2^2$ to $\kappa_2\kappa_1$. The class $\psi_2$
pulls back from $\Mbar_{2,2}$ throughout.

To evaluate the integral, we first push forward from $Y_\ell$ to $Y$, one projective-bundle factor at a time. On the $w$th copy, \eqref{eq:hodge-projective-pushforward} sends $\zeta_w^{g-1+j_w}$ to $\lambda_{j_w}$. The $\psi$-classes are pulled back from $Y$, so the projection formula leaves their powers in place. After this first pushforward, the $\lambda$-factors on $Y$ give the product $\lambda_{\mathbf j}$.

Next we push forward along the alteration $f:Y\to\mathcal C^m$. The entire product left on $Y$ is pulled back from $\mathcal C^m$. Since $f_*[Y]=(\deg f)[\mathcal C^m]$, the projection formula gives the same product on the fibre power, multiplied by $\deg f$ (Lemma~\ref{prop:projective-model}).

Finally, we push forward along $\pi^m:\mathcal C^m\to\Mbar_{g,n}$. The $\lambda$-classes and the $\psi$-classes at the original markings come from $\Mbar_{g,n}$, so we keep them fixed. On the $r$th copy of the universal curve, the power $\widetilde\psi_r^{a_r+1}$ contributes $\kappa_{a_r}$. By Lemma~\ref{lem:fibre-power-lift}, pushing forward the product of these powers gives $\kappa_{\mathbf a}$. Thus every coefficient upstairs is the corresponding coefficient of $F$ multiplied by the same positive number $\deg f$.

For $g=0$, the Hodge bundle has rank zero, so only $\mathbf j=0$ contributes. On $Y$ we keep $\prod_r\widetilde\psi_r$ fixed and vary the divisors $\psi_i,\widetilde\psi_r$. Pushing forward first along $f$ and then along $\pi^m$ gives $(\deg f)F(\mathbf x,\mathbf y,\mathbf 0)$ as a Lorentzian polynomial in $\mathbf x,\mathbf y$. Composing it with the coordinate projection $(\mathbf x,\mathbf y,\mathbf z)\mapsto(\mathbf x,\mathbf y)$ gives $(\deg f)F$ in the full set of variables. The projection has a nonnegative matrix, so this substitution preserves Lorentzianity by Remark~\ref{rem:lorentzian-properties}.

In every genus, the polynomial obtained upstairs is $(\deg f)F$. Dividing a strictly Lorentzian polynomial by $\deg f>0$ divides its coefficients and each Hessian in Definition~\ref{def:lorentzian} by the same positive number. The coefficients stay positive and the eigenvalues of each Hessian keep their signs, so the polynomial remains strictly Lorentzian. Since division by $\deg f$ commutes with coefficientwise limits and sends zero to zero, we obtain the assertion for $F$. The same positive factor multiplies every coefficient, so the support is unchanged, and each log-concavity inequality is multiplied on both sides by $(\deg f)^2$. In degrees $d=0,1$ the defining condition is simply nonnegativity of its coefficients. Lemma~\ref{lem:lorentzian-slices} then gives log-concavity and no internal zeros for the intersection numbers on every slice.
\end{proof}

\begin{remark}[Powers of $\lambda_1$]
Any nef divisor pulled back from $\Mbar_{g,n}$, such as $\lambda_1$ or $\kappa_1$, may be adjoined to the linear combination in \eqref{eq:joint-volume-upstairs} with an additional variable recording its powers. For $\lambda_1$ this variable records the powers $\lambda_1^k$, whereas $z_w$ records the index $j$ of the single class $\lambda_j$.
\end{remark}

\phantomsection\label{par:curve-divisor-volume} A narutal question can arise here that why must every curve copy $r$ carry at least one power of $\widetilde\psi_r$. What happens if an exponent is zero?
On $Y$, consider the ordinary volume polynomial of the divisors $\widetilde\psi_r$ from the curve copies, the original $\psi$-classes $\psi_i$, and any chosen nef divisors pulled back from $\Mbar_{g,n}$. This polynomial is Lorentzian before we fix a factor $\widetilde\psi_r$ on each copy. If $\widetilde\psi_r$ has exponent zero in a top intersection, all the remaining divisors pull back along $Y\to\mathcal C^m\to\mathcal C^{m-1}$, where the second map drops the $r$th copy. Let $\operatorname{pr}_{\widehat r}:\mathcal C^m\to\mathcal C^{m-1}$ denote the projection onto all factors except the $r$th. These maps form the commutative diagram
\[
\begin{tikzpicture}[baseline=(current bounding box.center),>=Latex]
 \node (alteration) at (0,0) {$Y$};
 \node (power) at (4.8,0) {$\mathcal C^m$};
 \node (base) at (0,-1.8) {$\Mbar_{g,n}$};
 \node (smaller) at (4.8,-1.8) {$\mathcal C^{m-1}$};
 \draw[->] (alteration) -- node[above] {$f$} (power);
 \draw[->] (alteration) -- node[left] {$\pi^m\circ f$} (base);
 \draw[->] (power) -- node[right] {$\operatorname{pr}_{\widehat r}$} (smaller);
 \draw[->] (smaller) -- node[below] {$\pi^{m-1}$} (base);
\end{tikzpicture}
\]

Let $\gamma$ be the product of the corresponding divisor classes on $\mathcal C^{m-1}$, viewed as an operational Chow class. Its pullback along $\operatorname{pr}_{\widehat r}\circ f$ is the integrand on $Y$. Since $\dim\mathcal C^{m-1}=\dim Y-1$, the pushforward $(\operatorname{pr}_{\widehat r}\circ f)_*[Y]$ is zero. The projection formula therefore gives
\[
 \int_Y (\operatorname{pr}_{\widehat r}\circ f)^*\gamma
 =\int_{\mathcal C^{m-1}}\gamma\cap(\operatorname{pr}_{\widehat r}\circ f)_*[Y]
 =0.
\]

A positive exponent $a_r+1$ on that copy contributes $\kappa_{a_r}$ on pushforward by Lemma~\ref{lem:fibre-power-lift}.

\subsection*{When the Tautological seesaw tilts}
We now examine what happens when the index $j$ of $\lambda_j$ increases while the total codimension remains fixed. We consider cross-family slices in which each increase in $j$ is accompanied by a decrease in the exponent of a $\psi$-class or in the degree of a $\kappa$-class. Interestingly, on the auxiliary space constructed above, both exchanges have a geometric meaning that one factor of a $\psi$-divisor is replaced by one factor of the tautological divisor $\zeta$. Theorem~\ref{thm:joint-tautological-lorentzian} gives log-concavity and no internal zeros along these exchanges. There is, however, no general symmetry between the two distinct families, so the maximum need not occur at equal degrees.

Let's choose a background $\Theta$ of $\kappa$- and $\lambda$-classes, and consider a cross-family slice in which the index $j$ of one further class $\lambda_j$ varies. A power of a $\psi$-class absorbs the remaining degree at a chosen marked point. A $\kappa$-class can absorb it even on an unmarked curve.

\begin{corollary}[Exchanges with a $\lambda$-factor]\label{cor:hodge-index-exchanges}
With $d = \dim \Mbar_{g,n} = 3g - 3 + n$, fix a background $\Theta$, and an exponent vector $\mathbf e\in\Z_{\geq0}^n$. Write $s=d-\operatorname{codim}\Theta-|\mathbf e|$ for the total degree still available for the exchange, and suppose $s\geq0$. For $0\leq j\leq\min(g,s)$, the following two sequences are nonnegative and log-concave. Both sequences have no internal zeros.
\begin{subequations}\label{eq:hodge-index-sequences}
\begin{enumerate}
\item \textup{A $\psi$--$\lambda$ exchange.} For $n\geq1$, choose a marked point $i$ and consider
\begin{equation}
 j\longmapsto
 \langle\tau_{e_1}\cdots\tau_{e_i+s-j}\cdots\tau_{e_n}\Theta\lambda_j\rangle_g.
\end{equation}
Each step increases the index $j$ of $\lambda_j$ by one and decreases the exponent of $\psi_i$ by one.

\item \textup{A $\kappa$--$\lambda$ exchange.} Consider
\begin{equation}
 j\longmapsto
 \langle\tau_{\mathbf e}\Theta\kappa_{s-j}\lambda_j\rangle_g.
\end{equation}
Each step increases the index $j$ of $\lambda_j$ by one and decreases the degree of the varying $\kappa$-class by one. This exchange requires no chosen marked point and also applies on the unpointed space $\Mbar_g$ when $g\geq2$.
\end{enumerate}
\end{subequations}
\end{corollary}

\begin{proof}
In positive genus, let $\pi:\Mbar_{g,n+1}\to\Mbar_{g,n}$ forget the additional marking and stabilize the curve. Pulling back the Hodge bundle along $\pi$ gives the diagram
\[
\begin{tikzpicture}[baseline=(current bounding box.center),>=Latex]
 \node (upstairs) at (0,0) {$\mathbb P_{\Mbar_{g,n+1}}(\pi^*\mathbb E)$};
 \node (hodge) at (6.2,0) {$\mathbb P_{\Mbar_{g,n}}(\mathbb E)$};
 \node (curve) at (0,-2) {$\Mbar_{g,n+1}$};
 \node (base) at (6.2,-2) {$\Mbar_{g,n}$};
 \draw[->] (upstairs) -- node[above] {$\widetilde\pi$} (hodge);
 \draw[->] (upstairs) -- node[left] {$\varpi'$} (curve);
 \draw[->] (hodge) -- node[right] {$\varpi$} (base);
 \draw[->] (curve) -- node[below] {$\pi$} (base);
\end{tikzpicture}
\]
The vertical maps $\varpi$ and $\varpi'$ are the projective-bundle projections. The map $\widetilde\pi$ forgets the additional marking and retains the one-dimensional quotient of the Hodge fibre. On $\mathbb P_{\Mbar_{g,n}}(\mathbb E)$, write $\zeta=c_1(\mathcal O(1))$. In the first identity below, $\psi_i$ is pulled back from $\Mbar_{g,n}$ along $\varpi$; in the second, $\psi_{n+1}$ is pulled back from $\Mbar_{g,n+1}$ along $\varpi'$. For nonnegative integers $p,a,j$, with a chosen marking $i$ in the first line, Lemma~\ref{lem:hodge-segre}, the definition of the $\kappa$-classes, and the projection formula give
\[
\begin{aligned}
 \varpi_*\bigl(\psi_i^p\zeta^{g-1+j}\bigr)
 &=\psi_i^p\lambda_j,\\
 (\pi\circ\varpi')_*\bigl(\psi_{n+1}^{a+1}(\widetilde\pi^*\zeta)^{g-1+j}\bigr)
 &=\kappa_a\lambda_j.
\end{aligned}
\]
The projection formula also allows us to keep the background $\Theta$ and the remaining $\psi$-classes fixed by pulling them back from $\Mbar_{g,n}$.

In Theorem~\ref{thm:joint-tautological-lorentzian}, each $\kappa$- or $\lambda$-factor of $\Theta$ has its own variable. To fix the degree of the $\kappa$-class or the index of the $\lambda$-class at $a\geq0$, differentiate $a$ times and set that variable to zero. Only the terms in which the chosen degree or index is $a$ survive. At a marking we may instead prescribe a power of the $\psi$-class and still allow additional powers. For example, differentiating twice sends $x_i^{b+2}/(b+2)!$ to $x_i^b/b!$. Keeping $x_i$ then records the $b$ powers beyond the prescribed factor $\psi_i^2$.

For \hyperref[cor:hodge-index-exchanges]{part~\textup{(1)}}, fix the exponents away from marking $i$ and differentiate $e_i$ times in $x_i$, keeping that variable. The remaining exponent of $\psi_i$ is $s-j$, so the full exponent at the marking is $e_i+s-j$. For \hyperref[cor:hodge-index-exchanges]{part~\textup{(2)}}, fix the exponents of the $\psi$-classes at all the original markings and allow the degree of one $\kappa$-class to vary. Its curve copy carries $\widetilde\psi^{s-j+1}$, which pushes forward to $\kappa_{s-j}$. Both sequences are two-coordinate slices of the resulting Lorentzian polynomials, with $j$ restricted to $0\leq j\leq\min(g,s)$. This restriction preserves log-concavity and no internal zeros. When $s\leq g$, the sequence in \hyperref[cor:hodge-index-exchanges]{part~\textup{(2)}} ends with $\kappa_0\lambda_s$, since one factor of the $\psi$-class remains on the curve copy. When $s>g$, it ends with $\kappa_{s-g}\lambda_g$.
\end{proof}

\begin{example}
\label{ex:genus-two-unpointed-descent}
Let $\pi\colon\Mbar_{2,1}\to\Mbar_2$ forget the marked point and stabilize the curve. The Hodge bundle on $\Mbar_{2,1}$ is pulled back from $\Mbar_2$. Thus, for $j=0,1,2$, the projection formula and the identity $\pi_*(\psi_1^{a+1})=\kappa_a$ give $\pi_*(\psi_1^{4-j}\lambda_j)=\kappa_{3-j}\lambda_j$.

Taking degrees, we can read the three unpointed intersections from the genus-two slice in Example~\ref{ex:genus-two-cross-family-seesaw}. In order of increasing index $j$ of $\lambda_j$, the one-point formula of Faber and Pandharipande \cite{FaberPandharipande2000} gives
\[
  \left(
    \int_{\Mbar_2}\kappa_3,\quad
    \int_{\Mbar_2}\kappa_2\lambda_1,\quad
    \int_{\Mbar_2}\kappa_1\lambda_2
  \right)
  = \frac{1}{5760}(5,12,7).
\]
The last two entries of the pointed slice, at $j=3,4$, vanish because the Hodge bundle has rank two and hence $\lambda_j=0$ for $j>2$.
\end{example}

This $g=2$ example raises a broader classification question that along any mixed slice or across the entire generating polynomial $F$, which multi-indices yield strictly positive integrals, and what geometric relations account for every vanishing? In the next Section~\ref{sec:mixed-positivity}, we compute the submodular rank function of $\operatorname{supp}(F)$ to prove Theorem~\ref{thm:intro-positivity}, completely characterizing the positive mixed intersections.

\section{The positive mixed intersections}\label{sec:mixed-positivity}

We use the $M$-convex support of $F$ from Theorem~\ref{thm:joint-tautological-lorentzian} to determine exactly which mixed top intersections are positive.

\begin{theorem}[Strict positivity of mixed intersections]
\label{thm:mixed-intersection-positivity}
Fix a stable pair $(g,n)$ and nonnegative integers $m,\ell$. Let
$\mathbf e\in\Z_{\geq0}^n$, $\mathbf a\in\Z_{\geq0}^m$, and
$\mathbf j\in\Z_{\geq0}^{\ell}$ satisfy
$|\mathbf e|+|\mathbf a|+|\mathbf j|=3g-3+n$.
For $g\geq2$, the integral
$\langle\tau_{\mathbf e}\kappa_{\mathbf a}\lambda_{\mathbf j}\rangle_g$
is strictly positive if and only if every $j_w\leq g$, at most one
$j_w$ equals $g$, and $|\mathbf j|\leq3g-3$.
In $g=1$ it is strictly positive if and only if
$|\mathbf j|\leq1$. In $g=0$ it is strictly positive if and only if $\mathbf j=\mathbf0$. In all remaining cases it is zero.
\end{theorem}

\begin{proof}
Suppose first that $g\geq2$. The three conditions are necessary.
The rank of the Hodge bundle gives $\lambda_j=0$ for $j>g$.
The degree-$2g$ part of Mumford's relation
$c(\mathbb E)c(\mathbb E^\vee)=1$ gives $\lambda_g^2=0$.
Finally, every $\lambda$-class pulls back under the forgetful map
$\Mbar_{g,n}\to\Mbar_g$, which forgets all markings and stabilizes
the curve. A product of $\lambda$-classes of degree greater than $3g-3$ therefore
vanishes.

For sufficiency we compute the subset ranks of the support. We may
adjoin one additional factor $\kappa_0$, since this multiplies every
intersection number by $2g-2+n>0$. Thus it is enough to prove the
assertion with $m\geq1$. Write $d=3g-3+n$ and let $F$ be the
Tautological seesaw polynomial for these numbers of factors. Its
support is nonempty, because the definition of $\kappa_d$, followed
by the string equation and the one-point descendant formula~\cite{Schmitt2025}, gives
\[
 \langle\tau_0^n\kappa_d\kappa_0^{m-1}\rangle_g
 =\frac{(2g-2+n)^{m-1}}{24^g g!}>0.
\]
Theorem~\ref{thm:joint-tautological-lorentzian} makes this support
$M$-convex. For a subset $S$ of the coordinate indices, put
$f(S)=\max_{\mathbf v\in\operatorname{supp}(F)}\sum_{i\in S}v_i$.
The base-polytope characterization of a finite nonempty $M$-convex
set \cite[Chapter~4]{Murota2003} shows that $f$ is integral and
submodular, and identifies the support with
\begin{equation}\label{eq:tautological-support-polytope}
 \operatorname{supp}(F)
 =\left\{\mathbf v\in\Z_{\geq0}^{n+m+\ell}:
 |\mathbf v|=d,\quad
 \sum_{i\in S}v_i\leq f(S)\text{ for every }S\right\}.
\end{equation}
Thus the subset ranks determine all positive coefficients.

If $S$ contains a $\kappa$-coordinate, the positive intersection just
computed places all degree in that coordinate, giving $f(S)=d$.
If $S$ contains a $\psi$-coordinate, we instead use
$\langle\tau_d\tau_0^{n-1}\kappa_0^m\rangle_g
=(2g-2+n)^m/(24^g g!)>0$.
It remains to compute the ranks of subsets containing only $\lambda$-coordinates. Such a rank depends only on their number $k$, because
the $\lambda$-factors are interchangeable. We claim that it is
\begin{equation}\label{eq:hodge-subset-rank}
 h_g(k)=
 \begin{cases}
 0,&k=0,\\
 g,&k=1,\\
 2g-1,&k=2,\\
 3g-3,&k\geq3.
 \end{cases}
\end{equation}
The vanishing statements at the start of the proof give these upper
bounds. For two $\lambda$-coordinates, a sum of $2g$ would require two
copies of $\lambda_g$, so their sum is at most $2g-1$. To get the bounds, we use the positive evaluations that are given by Faber–Pandharipande's positive Hodge integrals \cite[(7)--(9)]{FaberPandharipandeLogarithmic2000}
\begin{equation}\label{eq:hodge-positive-witnesses}
 \begin{aligned}
 \int_{\Mbar_g}\kappa_{2g-3}\lambda_g&>0,\\
 \int_{\Mbar_g}\kappa_{g-2}\lambda_g\lambda_{g-1}&>0,\\
 \int_{\Mbar_g}\lambda_g\lambda_{g-1}\lambda_{g-2}&>0.
 \end{aligned}
\end{equation}
Place the indices of the corresponding product of $\lambda$-classes in the chosen
subset $S$, and put the indices of all other $\lambda$-classes at zero. Write $\Theta$ for
this product and $\operatorname{codim}\Theta$ for its degree. Put the
remaining degree $d-\operatorname{codim}\Theta$ in one $\kappa$-coordinate,
and put the exponents of all $\psi$-classes and the degrees of the other $\kappa$-classes at zero.
The Hodge bundle pulls back when markings are forgotten, so the
projection formula and $n$ applications of string give
\[
 \langle\tau_0^n\kappa_{d-\operatorname{codim}\Theta}\Theta\rangle_g
 =\langle\tau_{3g-2-\operatorname{codim}\Theta}\Theta\rangle_g.
\]
For $\Theta=\lambda_g$ and $\Theta=\lambda_g\lambda_{g-1}$, the expression
on the right is respectively the first and second integral in
\eqref{eq:hodge-positive-witnesses}, by the definition of a
$\kappa$-class. For
$\Theta=\lambda_g\lambda_{g-1}\lambda_{g-2}$, it is
$\langle\tau_1\Theta\rangle_g=(2g-2)\int_{\Mbar_g}\Theta>0$ by dilaton.
The remaining $\kappa_0$-factors multiply these values by
$(2g-2+n)^{m-1}>0$. This proves \eqref{eq:hodge-subset-rank},
including $g=2$, where $\lambda_{g-2}=\lambda_0=1$.

The inequalities in \eqref{eq:tautological-support-polytope} for
subsets containing a $\psi$- or $\kappa$-coordinate follow from
nonnegativity and the total degree $d$. The singleton subsets of the $\lambda$-coordinates
give $j_w\leq g$. For integral indices with these bounds, the pair
inequalities $j_u+j_v\leq2g-1$ say exactly that two indices cannot
both equal $g$. All larger subsets of the $\lambda$-coordinates are controlled by
$|\mathbf j|\leq3g-3$. Conversely, the bounds for the full set of
$\lambda$-coordinates give this last inequality; for fewer than three
coordinates it already follows from the singleton and pair bounds.
Hence the stated conditions put the target vector in the support.
Removing the additional $\kappa_0$-factor proves sufficiency for the
original number of factors.

In genus one, stability gives $n\geq1$, and the Hodge bundle pulls
back from $\Mbar_{1,1}$. Thus a $\lambda$-product of degree greater than
one vanishes. The same support argument has rank $d=n$ for every
subset containing a $\psi$- or $\kappa$-coordinate and rank one for
every nonempty subset of the $\lambda$-coordinates. The latter rank is attained using
$\langle\tau_0^n\kappa_{n-1}\lambda_1\rangle_1
=\langle\tau_0\lambda_1\rangle_1=1/24$, with the remaining
$\kappa$-factors equal to $\kappa_0=n>0$. Consequently the support
condition is precisely $|\mathbf j|\leq1$.

In genus zero, stability gives $n\geq3$, and rank forces every
index of a $\lambda$-class to be zero. Every subset containing a $\psi$- or
$\kappa$-coordinate still has rank $d=n-3$. For a $\psi$-coordinate
the concentrated genus-zero descendant integral equals one. For a
$\kappa$-coordinate, its defining pushforward gives
$\langle\tau_0^n\kappa_{n-3}\rangle_0
=\langle\tau_0^n\tau_{n-2}\rangle_0=1$ on $\Mbar_{0,n+1}$.
The remaining factors contribute positive powers of
$\kappa_0=n-2$. Formula~\eqref{eq:tautological-support-polytope}
therefore contains every top-degree vector with $\mathbf j=\mathbf0$.
\end{proof}

\begin{corollary}\label{cor:positive-hodge-background} 
If a $\lambda$-monomial satisfies the conditions of Theorem~\ref{thm:mixed-intersection-positivity}, every mixed intersection of top degree with this Hodge background is strictly positive. Hence, for $n\geq1$, Schmitt's positivity condition \textup{(P)} holds for the exponents of the $\psi$-classes with any fixed $\kappa$-insertions of compatible total degree~\cite[Theorem~3.1]{Schmitt2025}. 
\end{corollary} 

\begin{proof} The positivity criterion in Theorem~\ref{thm:mixed-intersection-positivity} depends only on the indices of the $\lambda$-classes, so it holds for all choices of exponents of the $\psi$-classes and degrees of the $\kappa$-classes compatible with the total degree. 
\end{proof}

For a single class \(\lambda_j\), the mixed intersection number is positive for every \(0\leq j\leq g\) compatible with the total degree. The corollary also applies to a fixed product of several \(\lambda\)-classes. When we vary the index of one of these classes (cross-Family Exchanges e.g., in a $\psi \leftrightarrow \lambda_j$ or $\kappa \leftrightarrow \lambda_j$ exchange), some intersection numbers on the resulting slice may vanish. By Lemma~\ref{lem:lorentzian-slices}, the slice has no internal zeros.

For each of the two open loci below, we integrate an extension of the given class to $\Mbar_g$ against the indicated Hodge product. The vanishing of this product on the complement makes the evaluation independent of the extension. For $g \ge 2$, Theorem~\ref{thm:mixed-intersection-positivity} determines the exact positivity of $\lambda$-monomials under the canonical top-degree evaluations on different loci of $\Mbar_g$: 
\begin{enumerate}
\item \textbf{Smooth curves $\mathcal{M}_g$:} The top-degree evaluation on $R^*(\mathcal{M}_g)$ is given by pairing with $\lambda_g\lambda_{g-1}$, which is well-defined on the open locus because $\lambda_g\lambda_{g-1}$ vanishes on the boundary $\partial\mathcal{M}_g$ \cite{FaberPandharipandeLogarithmic2000}. Every $\lambda$-monomial of degree $g-2$ has individual indices at most $g-2$. Pairing it with $\lambda_g\lambda_{g-1}$ yields a degree $3g-3$ monomial with indices at most $g$ and a single $\lambda_g$, so its integral on $\Mbar_g$ is \emph{strictly positive}. \item \textbf{Compact-type curves $\mathcal{M}_g^{\mathrm{c}}$:} The top-degree evaluation on $R^*(\mathcal{M}_g^{\mathrm{c}})$ is given by pairing with $\lambda_g$, which is well-defined because $\lambda_g$ vanishes outside the compact-type locus. A $\lambda$-monomial of degree $2g-3$ pairs positively with $\lambda_g$ \emph{if and only if} all its indices are at most $g-1$ (preventing a vanishing $\lambda_g^2$ factor). 
\item \textbf{Full moduli space $\Mbar_g$:} A top-degree $\lambda$-monomial of degree $3g-3$ has a positive integral on $\Mbar_g$ \emph{if and only if} every index is at most $g$ and at most one index equals $g$. \end{enumerate}

\begin{proposition}
\label{prop:hodge-independence-polytope} 
Fix $g \ge 2$ and assume $n + m \ge 1$. The projection of the convex hull of $\operatorname{supp}(F)$ onto the $\ell$ coordinates corresponding to the $\lambda$-classes is the integral polymatroid 
\begin{equation}
\label{eq:hodge-independence-polytope} 
\mathcal{P}_{g,\ell} = \left\{ \mathbf{j} \in \mathbb{R}_{\ge 0}^\ell : \sum_{w \in S} j_w \le h_g(|S|) \quad \text{for every } S \subseteq \{1, \dots, \ell\} \right\}, \end{equation} 
with submodular rank function $S\mapsto h_g(|S|)$, where $h_g$ is given by~\eqref{eq:hodge-subset-rank}.
The vertices of $\mathcal{P}_{g,\ell}$ are the origin $\mathbf{0}$ and all coordinate permutations of the following vectors, padded with zeros to length $\ell$.
\begin{enumerate}
\item $(g)$ for $\ell\geq1$, corresponding to a single insertion $\lambda_g$;
\item $(g,g-1)$ for $\ell\geq2$, corresponding to the product $\lambda_g\lambda_{g-1}$;
\item $(g,g-1,g-2)$ for $g\geq3$ and $\ell\geq3$, corresponding to $\lambda_g\lambda_{g-1}\lambda_{g-2}$.
\end{enumerate}
\end{proposition}

\begin{proof}
We first determine which integer vectors $\mathbf{j}$ occur as the indices of the $\lambda$-classes at a point of $\operatorname{supp}(F)$. By Theorem~\ref{thm:mixed-intersection-positivity}, each $j_w$ is at most $g$, at most one $j_w$ equals $g$, and $|\mathbf{j}|\leq3g-3$. For nonnegative integer indices, these are precisely the subset inequalities defining $\mathcal{P}_{g,\ell}$ in \eqref{eq:hodge-independence-polytope}. In particular, the bound $h_g(2)=2g-1$ excludes two indices both equal to $g$.

Conversely, let $\mathbf{j}$ be an integer point of $\mathcal{P}_{g,\ell}$. Since $n+m\geq1$, we can place the remaining degree $3g-3+n-|\mathbf{j}|$ in one $\psi$- or $\kappa$-coordinate and set all other such coordinates to zero. The same theorem gives a positive intersection for this choice. Thus the projection of $\operatorname{supp}(F)$ consists of all the integer points of $\mathcal{P}_{g,\ell}$.

To determine the vertices, maximize $\sum_{w=1}^{\ell}c_wj_w$ on $\mathcal{P}_{g,\ell}$. If all coefficients are nonpositive, the origin is a maximizer. Otherwise, relabel the coordinates so that the positive coefficients are $c_1\geq\cdots\geq c_r>0$. We may set the remaining coordinates to zero, since decreasing a coordinate preserves every subset inequality. Applying the bounds for $S=\{1,\ldots,k\}$ gives
\[
 \sum_{w=1}^r c_wj_w
 = c_r\sum_{w=1}^r j_w
   +\sum_{k=1}^{r-1}(c_k-c_{k+1})\sum_{w=1}^k j_w
 \leq c_r h_g(r)+\sum_{k=1}^{r-1}(c_k-c_{k+1})h_g(k).
\]
Take $j_w=h_g(w)-h_g(w-1)$ for $1\leq w\leq r$ and $j_w=0$ for $w>r$. The successive increments are $g,g-1,g-2,0,\ldots$. Since they are nonincreasing, the sum over any $k$ coordinates is at most the sum of the first $k$, which is at most $h_g(k)$. This vector therefore belongs to $\mathcal{P}_{g,\ell}$ and attains equality in each of the first $r$ subset bounds. In genus two the third increment is zero, so it gives no further vertex.

Every linear functional thus attains its maximum at one of the listed vectors. Each nonzero vector on the list is the unique maximizer when the coefficients on its nonzero coordinates are positive and strictly decreasing in the order of its entries, and all other coefficients are negative. Indeed, equality then forces each of the first $r$ subset bounds to be tight, which determines the entries successively. Taking all coefficients negative gives the origin as the unique maximizer. These are therefore exactly the vertices of $\mathcal{P}_{g,\ell}$. Since they are integral, $\mathcal{P}_{g,\ell}$ is the convex hull of its integer points and hence the projection of the convex hull of $\operatorname{supp}(F)$.
\end{proof}

Consequently, the possible vertex types of the $\lambda$-independence polytope correspond directly to classical Hodge products. The origin represents the empty product (degree $0$), while the non-zero vertex types, subject to the restrictions on $g$ and $\ell$ above, are represented by the index vectors of $\lambda_g$, $\lambda_g\lambda_{g-1}$, and $\lambda_g\lambda_{g-1}\lambda_{g-2}$ (having degrees $g$, $2g-1$, and $3g-3$, respectively). The face on which $|\mathbf j|$ is maximal is given by $|\mathbf j|=h_g(\ell)$. This maximum equals $3g-3$ precisely when $\ell\geq2$ in genus two or $\ell\geq3$ in genus at least three.

Beyond bounding the polymatroid support, the subset ranks $h_g(k)$ also capture the geometric positivity of the nef divisors used to construct the $\lambda$-classes. Recall that the \emph{numerical dimension} $\nu(A)$ of a nef divisor $A$ is the maximal integer $r \ge 0$ such that $A^r \not\equiv 0$. By evaluating these numerical dimensions on fiber products of projective bundles over $\Mbar_g$, we can determine exactly when these divisors have maximal numerical dimension and become big.

\begin{proposition}[Numerical dimensions of the tautological divisors] \label{prop:hodge-numerical-dimensions} 
Let $g\geq2$ and $k\geq1$. Let $X_k$ be the fibre product of $k$ copies of $\mathbb{P}(\mathbb{E})$ over $\Mbar_g$, and let $\varpi_k\colon X_k\to\Mbar_g$ forget the $k$ ordered one-dimensional quotients. For $1\leq w\leq k$, write $\zeta_w$ for the pullback of $c_1(\mathcal{O}(1))$ from the $w$th factor.
\begin{enumerate} 
\item \textbf{Numerical Dimension:} The nef divisor $A_k=\zeta_1+\cdots+\zeta_k$ has numerical dimension 
\begin{equation}
\label{eq:hodge-nef-numerical-dimension} 
\nu(A_k) = k(g - 1) + h_g(k) = \begin{cases} 2g - 1, & k = 1, \\ 4g - 3, & k = 2, \\ k(g - 1) + 3g - 3, & k \ge 3, \end{cases} 
\end{equation} 
where $h_g$ is the submodular rank function in \eqref{eq:hodge-subset-rank}. 
\item \textbf{Bigness:} Because $\dim X_k = k(g - 1) + 3g - 3$, the divisor $A_k$ is big \textup{(}$\nu(A_k) = \dim X_k$\textup{)} if and only if 
\[ k \ge 2 \quad \text{for } g = 2, \qquad \text{and} \qquad k \ge 3 \quad \text{for } g \ge 3. \] 
\end{enumerate} \end{proposition}

\begin{proof}
We first work on $X_1$, where $A_1=\zeta_1$ is the tautological class. Pullbacks of $\lambda$-classes are denoted by
the same symbols. Define
$p(z)=\sum_{j=0}^g(-1)^j\lambda_jz^{g-j}$ and
$p_+(z)=\sum_{j=0}^g\lambda_jz^{g-j}$, with $\lambda_0=1$.
The projective-bundle relation is $p(\zeta_1)=0$. Mumford's relation
gives $p(z)p_+(z)=z^{2g}$, so $\zeta_1^{2g}=0$ in rational Chow.
To identify the preceding power, use $\lambda_g^2=0$ to write the
polynomial identity
\[
 z^{2g-1}
 =p(z)\frac{p_+(z)-\lambda_g}{z}
  +\lambda_g\frac{p(z)-(-1)^g\lambda_g}{z}.
\]
Both quotients on the right are polynomials in $z$. Evaluating at
$z=\zeta_1$ therefore gives
\begin{equation}\label{eq:hodge-characteristic-bound}
 \zeta_1^{2g-1}
 =\lambda_g\sum_{j=0}^{g-1}(-1)^j\lambda_j\zeta_1^{g-1-j}.
\end{equation}
The pushforward of this power along $\varpi_1$ is $\lambda_g$ by
Lemma~\ref{lem:hodge-segre}. The first positive integral in
\eqref{eq:hodge-positive-witnesses} gives
$\int_{X_1}\zeta_1^{2g-1}\varpi_1^*\kappa_{2g-3}>0$.
Thus $\zeta_1^{2g-1}$ is numerically nonzero, proving the case $k=1$.

For $k=2$, every term of $A_2^{4g-2}$ vanishes by
$\zeta_w^{2g}=0$, except possibly the term
$\zeta_1^{2g-1}\zeta_2^{2g-1}$. Equation~\eqref{eq:hodge-characteristic-bound}
expresses this product as a multiple of $\lambda_g^2$, so it also
vanishes. The preceding power has only two potentially nonzero
terms, with exponents $(2g-1,2g-2)$ and $(2g-2,2g-1)$.
Pushing forward each factor gives
\[
 \int_{X_2}A_2^{4g-3}\varpi_2^*\kappa_{g-2}
 =2\binom{4g-3}{2g-1}
   \int_{\Mbar_g}\kappa_{g-2}\lambda_g\lambda_{g-1}>0,
\]
by the second positive integral in
\eqref{eq:hodge-positive-witnesses}. This proves $\nu(A_2)=4g-3$.

For $k\geq3$, the dimension of $X_k$ is $k(g-1)+3g-3$.
The top power of $A_k$ contains, with a positive multinomial
coefficient, the monomial
\[
 \zeta_1^{2g-1}\zeta_2^{2g-2}\zeta_3^{2g-3}
       \prod_{w=4}^k\zeta_w^{g-1}.
\]
Its integral is
$\int_{\Mbar_g}\lambda_g\lambda_{g-1}\lambda_{g-2}>0$ by
\eqref{eq:hodge-positive-witnesses}. All other terms in the expansion
of the top power have nonnegative integrals, since the $\zeta_w$ are
nef. These intersections may be computed on a smooth projective
alteration, as in the construction of Theorem~\ref{thm:joint-tautological-lorentzian}.
It follows that the top self-intersection of $A_k$ is positive.
Thus $A_k$ is big, and its numerical dimension is the dimension of $X_k$.
The criterion for bigness follows by comparing the three cases with
$\dim X_k=k(g-1)+3g-3$.
\end{proof}

For example, in genus two, $\dim X_1 = 4$ but $\nu(A_1) = 3$ because $\zeta_1^4 = 0$. On the five-dimensional fiber square $X_2$, the tautological divisors satisfy $\zeta_w^4 = 0$ and $\zeta_w^3 = \lambda_2(\zeta_w - \lambda_1)$, whence $\zeta_1^3 \zeta_2^3 = 0$ (see \eqref{eq:hodge-characteristic-bound}). In the expansion of $A_2^5 = (\zeta_1 + \zeta_2)^5$, the only non-vanishing terms are $\binom{5}{3}\zeta_1^3\zeta_2^2$ and $\binom{5}{2}\zeta_1^2\zeta_2^3$. Pushing forward along the bundle projection $\varpi_2 \colon X_2 \to \Mbar_2$ (Lemma~\ref{lem:hodge-segre} and \cite{FaberPandharipande2000}) gives \[ \int_{X_2} A_2^5 = 2\binom{5}{3} \int_{\Mbar_2} \lambda_2\lambda_1 = \frac{20}{5760} = \frac{1}{288} > 0. \] Hence, $A_2$ is big on $X_2$ ($\nu(A_2) = 5$), even though each individual summand has numerical dimension three. 

In this setting, $\nu(A_2) = 5$ and since choosing two one-dimensional quotients in the fiber over a fixed curve accounts for $2(g-1) = 2$ dimensions, the remaining $5 - 2 = 3$ dimensions match $\dim \Mbar_2 = 3$. A question then that one can ask is that why do two quotients already suffice to make $A_2$ big in genus two? For any smooth curve $C$ of genus $g$, the cup product endows $H^1(C, \mathbb{C})$ with a non-degenerate symplectic form. The subspace $H^0(C, \omega_C)$ is $g$-dimensional and isotropic with respect to this pairing, hence, the Hodge space is a Lagrangian subspace of $H^1(C, \mathbb{C})$ \cite[Chapter~II]{MumfordTheta1983}. 

To see the linear algebra underlying these dimension counts, we pass to the compact dual of the Siegel modular variety. The Lagrangian Grassmannian $\operatorname{LG}(V)$ parameterizing all Lagrangian subspaces of a fixed symplectic vector space $(V, \omega)$ of dimension $2g$ \cite[\S2]{vanDerGeer2013}. Let $U \subset V \otimes \mathcal{O}_{\operatorname{LG}(V)}$ denote the tautological subbundle whose fiber at $W$ is $W$. Dualizing, a 1-dimensional quotient of $W^\vee$ is equivalent to a line $\ell \subset W$. On $X_k$ we took quotients of $H^0(C,\omega_C)$. Here we take quotients of $W^\vee$ to compare the two dimension counts. Consequently, a point in the $k$-fold fiber product $\mathbb{P}(U^\vee) \times_{\operatorname{LG}(V)} \cdots \times_{\operatorname{LG}(V)} \mathbb{P}(U^\vee)$ corresponds to a Lagrangian subspace $W$ equipped with $k$ ordered lines $\ell_1, \dots, \ell_k \subset W$. This fits into the natural incidence diagram: 
\[ \begin{tikzpicture}[baseline=(current bounding box.center),>=Latex] \node (grassmannian) at (0,0) {$\operatorname{LG}(V)$}; \node (incidence) at (4.8,0) {$\mathbb{P}(U^\vee)\times_{\operatorname{LG}(V)} \cdots \times_{\operatorname{LG}(V)}\mathbb{P}(U^\vee)$}; \node (product) at (10,0) {$(\mathbb{P}(V^\vee))^k$}; \draw[->] (incidence) -- node[above]{\scriptsize $p_1$} (grassmannian); \draw[->] (incidence) -- node[above]{\scriptsize $p_2$} (product); \node (plane) at (0,-.85) {$W$}; \node (flag) at (4.8,-.85) {$(W; \ell_1, \dots, \ell_k)$}; \node (lines) at (10,-.85) {$(\ell_1, \dots, \ell_k)$}; \draw[|->] (flag) -- (plane); \draw[|->] (flag) -- (lines); \end{tikzpicture} \]

Every tuple of mutually isotropic lines occurs in the image of $p_2$, since any isotropic subspace extends to a Lagrangian subspace of $V$ \cite{BuchKreschTamvakis2003}. When $g = 2$, a single line $\ell_1$ belongs to a 1-parameter pencil of Lagrangian planes, but two distinct lines $\ell_1, \ell_2$ in $W$ uniquely determine the plane $W=\operatorname{span}(\ell_1,\ell_2)$. Thus, the second line pins down the plane completely, giving a contribution of $\dim\operatorname{LG}(V)=3$ from the base, in agreement with $h_2(2)=3$. For general $g$ and $k$, let $\zeta_w$ denote the tautological quotient class on the $w$th factor of the incidence space. The sum $\zeta_1 + \dots + \zeta_k$ is the pullback under $p_2$ of the ample divisor class $c_1(\mathcal{O}(1, \dots, 1))$. Therefore, its numerical dimension equals the dimension of $\operatorname{im}(p_2)$ \cite{LopezMunozSierra2024}. The contribution from the base is obtained by subtracting the relative fiber dimension $k(g-1)$ (the degrees of freedom in choosing $k$ lines inside a fixed $W$). 
For $k \le g$, a general point of $\operatorname{im}(p_2)$ is a sequence of $k$ independent, mutually isotropic lines. The first line varies in $\mathbb{P}^{2g-1}$ (dimension $2g-1$). After selecting $i$ independent isotropic lines, the $(i+1)$st line must lie in their symplectic complement and varies in dimension $2g - 1 - i$. Summing these dimensions gives \[ \dim \operatorname{im}(p_2) = \sum_{i=0}^{k-1} (2g - 1 - i) = k(2g - 1) - \binom{k}{2}. \] Subtracting the fiber dimension $k(g-1)$ yields the net base capacity $kg - \binom{k}{2}$. 
For $k \ge g$, a general $k$-tuple of isotropic lines spans the full Lagrangian subspace $W$, so $\dim \operatorname{im}(p_2) = \dim \operatorname{LG}(V) + k(g-1) = \frac{g(g+1)}{2} + k(g-1)$, leaving the base dimension $\frac{g(g+1)}{2}$ after subtracting $k(g-1)$. 

Capping this linear-algebraic capacity by the ambient base dimension $\dim \Mbar_g = 3g - 3$ precisely recovers the submodular rank function $h_g(k) = \min\{rg - \binom{r}{2}, \, 3g - 3\}$, where $r = \min\{k,g\}$. In particular, the moduli dimension bound $3g - 3$ is first achieved at $k = 2$ for $g = 2$, and at $k = 3$ for all $g \ge 3$ (Proposition~\ref{prop:hodge-numerical-dimensions}), with non-vanishing witnessed on curves by the positive Hodge integrals in \eqref{eq:hodge-positive-witnesses}.

\section{Strictness and equality}
\label{sec:strictness}
We now prove Theorem~\ref{thm:intro-strict} and for that let $\ell=0$ and $n+m\geq1$, so that $F(\mathbf x,\mathbf y)$ records the mixed $\psi$- and $\kappa$-intersections. By the positivity theorem of \S\ref{sec:mixed-positivity}, every monomial of degree $d=3g-3+n$ occurs in $F$ with a positive coefficient. In degrees zero and one, this already gives strict Lorentzianity.

Suppose $d\geq2$, and fix a quadratic derivative $\partial^\beta F$, with $|\beta|=d-2$. By Theorem~\ref{thm:joint-tautological-lorentzian}, its Hessian has at most one positive eigenvalue. With the factorial normalization of $F$, each diagonal entry is a mixed intersection number and is therefore positive. The Hessian has positive trace, so it has exactly one positive eigenvalue. By Definition~\ref{def:lorentzian}, $F$ is therefore strictly Lorentzian if and only if every such Hessian is nonsingular.

\begin{theorem}[Strict Lorentzianity for $\psi$- and $\kappa$-classes]
\label{thm:strict-psi-kappa}
Let $(g,n)$ be a stable pair, and take $\ell=0$ and $n+m\geq1$. Then $F(\mathbf x,\mathbf y)$ is strictly Lorentzian if and only if $g\neq1$ or $n=1$.
\end{theorem}

\begin{proof}
\emph{Genus at least two.} We work on the smooth
projective variety $Y$ of Lemma~\ref{prop:projective-model}. Write
$h:Y\to\Mbar_{g,n+m}$ for the finite flat cover in its proof. Composing $h$
with the birational map $\Mbar_{g,n+m}\to\mathcal C^m$ gives the alteration
$f$, so $\deg h=\deg f$ and $\dim Y=d+m$.

{\emergencystretch=4em Denote the divisors $\psi_1,\ldots,\psi_n,\widetilde\psi_1,\ldots,
\widetilde\psi_m$ on $Y$, in this order, by $L_1,\ldots,L_{n+m}$. The
first $n$ are pulled back by forgetting all the additional markings. To
obtain $L_{n+r}$, the map from $\Mbar_{g,n+m}$ to $\Mbar_{g,n+1}$ retains
the $r$th additional marking, forgets the others, and stabilizes the curve.
We then pull back the cotangent class at the retained marking. All these
divisors are nef. Lemma~\ref{lem:fibre-power-lift} gives one fixed copy of
each $\widetilde\psi_r$ in the integrand on $Y$, since the power
$\widetilde\psi_r^{a_r+1}$ represents $\kappa_{a_r}$ on the base.\par}

Fix a multi-index $\beta$ with $|\beta|=d-2$. Each differentiation in the $i$th variable fixes one copy of $L_i$ in the intersection on $Y$. Together with the copy of $\widetilde\psi_r$ already present for each additional marking, this fixes $m+d-2=\dim Y-2$ divisor factors. Denote their product by $P_\beta$. Two factors remain to be chosen. To obtain the $(i,j)$ entry of the Hessian of $\partial^\beta F$, we differentiate in the $i$th and $j$th variables, so these last two factors are $L_i$ and $L_j$. The factorials in \eqref{eq:joint-tautological-polynomial} cancel under differentiation, and the projection formula for the cover gives
\begin{equation}\label{eq:strict-psi-kappa-hessian}
 P_\beta=
 \left(\prod_{r=1}^m\widetilde\psi_r\right)
 \prod_{s=1}^{n+m}L_s^{\beta_s},
 \qquad
 (\deg h)\,\operatorname{Hess}(\partial^\beta F)_{ij}
 =\int_Y L_iL_jP_\beta.
\end{equation}

Thus, up to the positive factor $\deg h$, the Hessian is the matrix of the intersection pairing $(B,C)\mapsto\int_Y BCP_\beta$ evaluated on $L_1,\ldots,L_{n+m}$. By Poincar\'e duality, the radical of this pairing on $H^{1,1}(Y,\mathbb R)$ consists of the classes $B$ for which $BP_\beta=0$. We add $\varepsilon$ times an ample class to each nef factor of $P_\beta$ and let $\varepsilon$ tend to zero. The mixed Hodge--Riemann relations give at most one positive direction in the limit \cite{DinhNguyen2006Mixed}, and $\int_Y L_1^2P_\beta>0$ by \S\ref{sec:mixed-positivity}. After passing to the quotient by the radical, the orthogonal complement of $L_1$ is therefore negative definite. It follows that the Hessian is nonsingular precisely when the images of $L_1,\ldots,L_{n+m}$ are linearly independent in this quotient. For two classes of positive square, equality in the mixed Hodge index inequality holds precisely when their images in the quotient by the radical are proportional.

We use Hu's theorem to describe the radical. Once the nef divisors in $P_\beta$ satisfy his numerical dimension hypothesis, the radical is spanned by the classes of prime divisors $E\subset Y$ for which $P_\beta[E]=0$ \cite[Theorem~1.10]{Hu2026Lefschetz}. We will show that every such $E$ maps into the boundary of $\Mbar_{g,n+m}$. This will allow us to use the independence of the marked cotangent classes modulo the boundary. Let $J$ be a nonempty sublist of the divisors in $P_\beta$, and let $A$ be their sum. Write $k$ for the number of distinct additional markings represented in $J$. A second copy of $\widetilde\psi_r$ increases the length $|J|$ by one, but the corresponding forgetful map still remembers the same marking. We claim that for every prime divisor $E\subset Y$ whose image under $h$ meets $\mathcal M_{g,n+m}$,
\begin{equation}\label{eq:strict-psi-kappa-dimensions}
 \nu(A)=d+k,\qquad
 \nu(A|_E)\geq d+k-1.
\end{equation}

Consider the map from $Y$ to the product of the coarse moduli spaces given by the forgetful maps occurring in $J$. Each of these maps remembers the curve and all $n$ original markings. For each $\widetilde\psi_r$ occurring in $J$, it also records the position of the $r$th additional marking. On the smooth locus, the tuple of images therefore determines the $n$-pointed curve together with the $k$ selected points, up to finitely many choices: there are only finitely many ways to identify the underlying pointed curves. This remains true for $n=0$, since a smooth curve of genus $g\geq2$ has finite automorphism group.

Once these data are fixed, the remaining $m-k$ marked points vary freely on the curve, subject only to being distinct from one another and from the points already marked. Thus the fibre on the smooth locus has dimension $m-k$, also after passing to the finite cover $Y$. Since $\dim Y=d+m$, the joint image has dimension $d+k$. Now restrict the same map to $E$. Its general point still lies over a smooth curve, and each fibre there has dimension at most $m-k$. Since $\dim E=d+m-1$, its image has dimension at least $(d+m-1)-(m-k)=d+k-1$. We obtain a lower bound here because imposing the condition defining $E$ can also decrease the dimension of the fibre.

To pass from image dimension to numerical dimension, consider either $Y$ or
such a divisor $E$. Its image under each individual map meets the smooth-curve
locus. On the level of stacks, forgetting the chosen marking presents the target as a universal
curve. The cotangent line at that marking is the relative dualizing line
bundle twisted by the remaining marked sections. A positive tensor power of the cotangent line descends to the coarse space. We use the corresponding rational divisor class there, as in~\cite[\S4]{Keel1999Nef}. Keel places
the exceptional locus of this line bundle in the boundary
\cite[Theorem~0.4]{Keel1999Nef}. The cotangent class is therefore big
on each individual image. The sum is big on the joint image as well. Indeed, write
each big class on its image as the sum of an ample rational divisor and an
effective rational divisor up to numerical equivalence. The joint image
dominates each individual image, so the effective divisors pull back to
effective divisors. The sum of the ample divisors pulled back to the product
of the individual images is ample and remains ample on the joint image.
The numerical dimension of the pullback of a big and nef class from this
image equals the dimension of the image. Indeed, intersecting the source with
general ample divisors of total codimension equal to the relative dimension
gives a cycle mapping generically finitely onto the image. The corresponding
top power on this cycle has positive degree, and higher powers of a class
from the image vanish. This proves
\eqref{eq:strict-psi-kappa-dimensions}.

We now use the two bounds. The full product $P_\beta$ contains $d+m-2$ divisors, including one copy of $\widetilde\psi_r$ for every additional marking. For each of the $m-k$ markings absent from $J$, at least this copy has been omitted. Hence $|J|\leq(d+m-2)-(m-k)=d+k-2$.

On $Y$, the equality $\nu(A)=d+k$ gives $\nu(A)\geq|J|+2$ for every nonempty $J$. This is the supercriticality condition in Hu's Theorem~1.10 \cite{Hu2026Lefschetz}. It follows that the kernel of multiplication by $P_\beta$ on $H^{1,1}(Y,\mathbb R)$ is spanned by the classes of prime divisors $E$ for which $P_\beta[E]=0$.

The bound on $E$ tells us where these divisors can lie. If $h(E)$ meets $\mathcal M_{g,n+m}$, then $\nu(A|_E)\geq d+k-1\geq|J|+1$ for every nonempty $J$. Hu's Proposition~3.2 \cite{Hu2026Lefschetz} requires only $\nu(A|_E)\geq|J|$ to conclude that $P_\beta[E]\neq0$. Thus every prime divisor whose class generates the kernel maps into the boundary of $\Mbar_{g,n+m}$.

Suppose now that a real linear combination $\sum_i c_i L_i$ lies in the
kernel. Express it as a combination of the divisor classes just described
and push the equality forward along $h$. On the left the projection formula
gives $\deg h$ times the same combination of the cotangent classes pulled
back along the forgetful maps on $\Mbar_{g,n+m}$. On the right we obtain
a combination of boundary divisors. Iterating the cotangent pullback formula of
Section~\ref{sec:schur-volumes} shows that each forgetful pullback differs from
the ordinary cotangent class at the same marking by a sum of boundary
divisors~\cite[Lemma~3.1]{ArbarelloCornalba1998Cohomology}.
Dividing the pushforward by $\deg h$ gives the following commutative triangle,
where $\delta_i$ is the $i$th standard basis vector.
\[
\begin{tikzpicture}[baseline=(current bounding box.center),>=Latex]
 \node (coefficients) at (0,0) {$\mathbb R^{n+m}$};
 \node (upstairs) at (6.3,0) {$H^{1,1}(Y,\mathbb R)/\ker(\,\cdot P_\beta)$};
 \node (downstairs) at (6.3,-2) {$H^2(\Mbar_{g,n+m},\mathbb R)/\langle\text{boundary divisors}\rangle$};
 \draw[->] (coefficients) -- node[above] {$\delta_i\mapsto[L_i]$} (upstairs);
 \draw[->] (upstairs) -- node[right] {$(\deg h)^{-1}h_*$} (downstairs);
 \draw[->] (coefficients.south east) -- node[below left] {$\delta_i\mapsto[\psi_i]$} (downstairs.west);
\end{tikzpicture}
\]
By assumption $(c_i)$ maps to zero along the horizontal arrow, so it
also maps to zero along the diagonal. Thus
$\sum_i c_i\psi_i$ is a boundary class on $\Mbar_{g,n+m}$. For $g\geq2$,
the marked cotangent classes are independent modulo the boundary in
$H^2(\Mbar_{g,n+m},\mathbb R)$ by the presentation of Arbarello and
Cornalba \cite[Theorem~2.2]{ArbarelloCornalba1998Cohomology}. In genus two the additional relation in their presentation has a nonzero coefficient of $\kappa_1$,
so it gives no relation among the cotangent and boundary classes alone.
It follows that all $c_i$ vanish. In particular, the $L_i$ are independent
and their span meets the kernel trivially.

The Hessian is therefore nonsingular and has signature $(1,n+m-1)$. For any two distinct coordinates, their span also contains a vector of
positive square, since every diagonal entry is positive. The restricted
form has signature $(1,1)$, so its determinant is negative. As in
Lemma~\ref{lem:lorentzian-slices}, the off-diagonal entry is the middle
intersection number and the diagonal entries are its two neighbours. This
gives strict log-concavity. Within either family the slice is symmetric.
The ratios of successive terms strictly decrease, and reflected ratios
are reciprocals. For a move from $(p,q)$ to $(p+1,q-1)$ with $q\geq p+2$,
the ratio of the new term to the old one precedes its reflected reciprocal.
It is therefore greater than one.

\emph{Genus zero.} When $n=3$ or $n=4$, the degree of $F$ is zero or one.
In these cases strict Lorentzianity follows from positivity of the
coefficients by Theorem~\ref{thm:mixed-intersection-positivity} and
Definition~\ref{def:lorentzian}.

Suppose $n\geq5$. On $Y=\Mbar_{0,n+m}$, take the divisors $L_i$ and the product $P_\beta$ as in \eqref{eq:strict-psi-kappa-hessian}, with $|\beta|=n-5$. If $(c_i)$ lies in the kernel of the Hessian, the intersection-pairing argument in the case $g\geq2$ shows that $\sum_i c_iL_i$ lies in the radical. In particular, $\int_Y (\sum_i c_iL_i)[E]P_\beta=0$ for every boundary divisor $E$. We will choose $E$ so that these identities determine the coefficients $c_i$.

Choose a boundary divisor $E$ corresponding to a split of the markings
into two sets, each containing at least two of the original markings.
The gluing map identifies $E$ with the product of the moduli spaces of
the two pointed curves, with the attaching point marked on each. On
forgetting additional markings, both sides remain stable after
stabilizing each side with its attaching point. Thus forgetting commutes
with gluing on this product, and $L_i|_E$ comes from the factor carrying
$i$. On that factor the attaching point counts as an original marking
for the forgetful maps.

Let $S$ be the set of markings on the first side. If it contains $t$
original and $s$ additional markings, its factor $\Mbar_{0,t+s+1}$ has
dimension $t+s-2$. The part of $P_\beta$ on this factor has codimension
$s+\sum_{i\in S}\beta_i$, including the fixed copy for each additional
marking. Choose $S$ so that $t=3+\sum_{i\in S}\beta_i$. The first
factor then has room for one more divisor, and the part of $P_\beta$ on
the second factor already has top degree. Its integral there is positive.
Indeed, forgetting the additional markings on the second factor gives,
by Lemma~\ref{lem:fibre-power-lift} and the birational map to the fibre
power, a top $\psi$- and $\kappa$-intersection on the base with the
attaching point still marked. Theorem~\ref{thm:mixed-intersection-positivity}
applies since this base has at least three markings. Integrating on the
product and dividing by this positive number therefore gives
\[
 \int_{\Mbar_{0,t+s+1}}
 \left(\sum_{i\in S}c_iL_i\right)
 \left(\prod_{n+r\in S}L_{n+r}\right)
 \prod_{i\in S}L_i^{\beta_i}=0,
\]
where the $L_i$ in this integral denote the corresponding classes on the
first factor.

Since $|\beta|=n-5$, at least five original markings have $\beta_i=0$.
Take any three of these markings for $S$, with no additional marking.
The first factor is $\Mbar_{0,4}$, where each cotangent class has degree
one. The sum of the three corresponding $c_i$ is therefore zero.
Comparing triples with two common markings shows that all $c_i$ at
original markings with $\beta_i=0$ are equal. Their triple sum then
shows that they vanish.

For an original marking $i$ with $\beta_i=b>0$, take $S$ to consist
of $i$ and $b+2$ original markings with zero exponent. There are at least
$b+4$ such markings, since the total exponent away from $i$ is $n-5-b$.
The only surviving term in the integral on the first factor is
$c_i\int_{\Mbar_{0,b+4}}\psi_i^{b+1}=c_i$, by the genus-zero descendant
formula. Thus all coefficients at original markings vanish.

Finally, fix an additional marking $n+r$ with $\beta_{n+r}=b\geq0$.
Take it together with $b+3$ original markings with zero exponent, which
leaves at least two original markings on the other side since at least
$b+5$ originals have zero exponent. On the first factor there is just
one additional marking, so $L_{n+r}$ is its ordinary cotangent class.
Its fixed copy in $P_\beta$ gives
$c_{n+r}\int_{\Mbar_{0,b+5}}\psi_{n+r}^{b+2}=c_{n+r}=0$.
This proves that the Hessian has trivial kernel. Its positive diagonal
and the mixed Hodge--Riemann inequality give signature $(1,n+m-1)$.
All coefficients are positive by Theorem~\ref{thm:mixed-intersection-positivity},
so $F$ is strictly Lorentzian. The strict inequalities on slices follow
by restricting each Hessian to the two coordinate directions, as in the case $g\geq2$. On a symmetric slice the same comparison of successive ratios gives strict balancing whenever the two degrees differ by at least two.

\emph{Genus one.} When $n=1$, the degree of $F$ is one, so positivity of its coefficients gives strict Lorentzianity. For $n\geq2$, the string and dilaton equations give
\[
 \langle\tau_1^n\rangle_1
 =\langle\tau_2\tau_0\tau_1^{n-2}\rangle_1
 =\frac{(n-1)!}{24}.
\]
For any $m\geq0$, differentiate $F$ once in each of $x_3,\ldots,x_n$, taking the empty
derivative for $n=2$. Write $H$ for the Hessian of the resulting quadratic.
Since $\kappa_0=n$ in genus one, the two descendant integrals above give
$H_{11}=H_{12}=H_{22}=n^m(n-1)!/24$. For every $3\leq j\leq n+m$,
interchanging the original markings $1,2$ gives $H_{1j}=H_{2j}$,
also when $j$ is a $\kappa$-coordinate. Thus the first two rows of $H$
agree, and this quadratic derivative has a singular Hessian.
\end{proof}

\begin{remark}[The genus-one plateau]
\label{rem:genus-one-hessian} 
Equality in the balancing comparisons occurs in genus one even when all intersection numbers are strictly positive. For $n \ge 2$, if we set the exponents at the other $n - 2$ markings to one, shifting degree from $(0,2)$ to $(1,1)$ across the first two coordinates changes the exponent vector (modulo permutations), preserves the intersection number: \[ \langle \tau_2 \tau_0 \tau_1^{n-2} \rangle_1 = \langle \tau_1^n \rangle_1 = \frac{(n-1)!}{24}. \] 
Hence, the balanced vector and an unbalanced vector simultaneously gives us the maximum in Corollary~\ref{cor:intro-balancing}, forming a flat plateau. On $\Mbar_{1,2}$, this degeneracy stems from the Arbarello--Cornalba relation $\psi_1 = \psi_2 \in H^2(\Mbar_{1,2}, \mathbb{Q})$ \cite{ArbarelloCornalba1998Cohomology}. On $\Mbar_{1,2}$ with $m = 0$, the generating polynomial simplifies to $F(x_1, x_2) = (x_1 + x_2)^2 / 48$. Its Hessian $(1/24) \left(\begin{smallmatrix} 1 & 1 \\ 1 & 1 \end{smallmatrix}\right)$ has eigenvalues $(1/12, 0)$ and annihilates $(1, -1)^T$. For every $n\geq2$, the two equal rows in the proof of Theorem~\ref{thm:strict-psi-kappa} give the corresponding kernel vector $(1,-1,0,\ldots,0)^T$. 
\end{remark}

\section{Balancing and extrema}\label{sec:balancing}
Applying Theorem~\ref{thm:joint-tautological-lorentzian} to coordinate slices within a single family proves the balancing conjecture of Liu and Xu \cite[Conjecture~5.2]{LiuXu2007}. The genus-one plateau of Remark~\ref{rem:genus-one-hessian} shows that transferring a unit of degree between two coordinates can leave the intersection number invariant. Why, then, can moving one unit of degree from the larger to the smaller of two entries in the same family never decrease the intersection number?

To see this, fix all but two coordinates in the same tautological family and let $q$ be the sum of the two remaining degrees. Interchanging them reverses the slice without changing its values. For $\psi$-classes this follows by relabelling the markings, and for $\kappa$- or $\lambda$-classes by commutativity. Thus the slice is invariant under the involution $t\mapsto q-t$. By Theorem~\ref{thm:joint-tautological-lorentzian}, the slice is log-concave and has interval support. On an interval of positive numbers, log-concavity implies unimodality. Hence, an early decrease prior to the midpoint would, by symmetry, force an increase past the midpoint, violating log-concavity. Thus, shifting one unit from the larger degree toward the smaller can never decrease the integral. When restricted to $\psi$- and $\kappa$-classes with $g \ne 1$ or $n = 1$, Theorem~\ref{thm:intro-strict} ensures that this increase is strictly positive whenever the two degrees differ by at least two. Iterating these pairwise transfers toward the center drives any exponent configuration to a balanced vector, achieving the global maximum. Reversing the transfers outward until the degree concentrates in a single variable yields the global minimum.

\begin{definition}
\label{def:balanced} 
Let $\mathbf v=(v_1,\ldots,v_N)\in\Z_{\geq0}^N$ be a nonempty integer vector.
\begin{itemize} 
\item We call $\mathbf v$ \emph{balanced} if $|v_i-v_k|\leq1$ for every $i,k$.
\item We call $\mathbf v$ \emph{concentrated} if at most one coordinate is nonzero, i.e., $\mathbf v=(|\mathbf v|,0,\ldots,0)$ up to permutation.
\end{itemize} 
\end{definition}

If $b=0$ on a symmetric slice with values $(a,b,b,a)$, a positive value of $a$ would place two zeros between positive endpoints. Having no internal zeros therefore forces $a=0$ in this case. Schmitt's balancing argument for pure descendants uses positivity at every exponent vector \cite{Schmitt2025}. The following lemma retains symmetry and log-concavity and allows the positive terms on each slice to form any interval, including the empty interval.

\begin{lemma}[Mixed Balancing Principle]\label{lem:balancing}
Fix integers $N\geq1$ and $s\geq0$. Let $D\colon\{\mathbf v\in\Z_{\geq0}^N\mid|\mathbf v|=s\}\longrightarrow\mathbb R_{\geq0}$ be a symmetric function. Suppose that every two-coordinate slice of $D$ is log-concave and has no internal zeros.
Then for every $\mathbf v$ in the domain of $D$ and distinct coordinates $i,k$ with $v_i>v_k$, moving one unit from the larger coordinate to the smaller gives $D(\mathbf v-\delta_i+\delta_k)\geq D(\mathbf v)$. For every balanced vector $\mathbf b$ in the domain of $D$, every $\mathbf v$ in that domain, and every $1\leq i\leq N$, we have $D(s\delta_i)\leq D(\mathbf v)\leq D(\mathbf b)$. Thus every balanced vector attains the maximum of $D$, and every concentrated vector $s\delta_i$ attains its minimum.
\end{lemma}

\begin{proof}
Let two coordinates $i<k$ be fixed and keep the others constant. Put $q=v_i+v_k$ and let $(S_t)_{t=0}^q$ be the corresponding slice as in Definition~\ref{def:slice}. By symmetry, interchanging these coordinates reverses the sequence and preserves its values, so $S_t=S_{q-t}$. Since the slice has no internal zeros, the positive terms form an interval symmetric about the centre. If it is empty or consists of a single index, the values cannot decrease towards the centre.

Otherwise, divide each positive term after the first by its predecessor in the interval. Read from left to right, these ratios are nonincreasing by log-concavity. Each ratio to the left of the centre is therefore at least the reflected ratio to the right. More precisely, if $S_{t-1},S_t>0$ and $t\leq(q+1)/2$, symmetry makes the reflected terms positive as well, and
\[
 \frac{S_t}{S_{t-1}}
 \geq \frac{S_{q-t+1}}{S_{q-t}}
 =\frac{S_{t-1}}{S_t}.
\]
The two ratios are positive reciprocals, so the ratio on the left is at least one. Thus $S_t\geq S_{t-1}$. A ratio across the centre equals its own reciprocal and hence equals one. Outside the positive interval the values are zero. It follows that a step towards the centre from either end cannot decrease the value. When the two coordinates differ by one, the transfer simply interchanges them. Thus $D(\mathbf v-\delta_i+\delta_k)\geq D(\mathbf v)$ for every $\mathbf v$ in the domain of $D$ and distinct coordinates $i,k$ with $v_i>v_k$.

If two coordinates differ by at least two, choose them so that $v_i\geq v_k+2$. Moving one unit from the larger to the smaller replaces $\mathbf v$ by $\mathbf v-\delta_i+\delta_k$ and cannot decrease $D$. It strictly decreases the nonnegative integer $\sum_{r=1}^N v_r^2$, since
\[
 (v_i-1)^2+(v_k+1)^2-v_i^2-v_k^2
 =-2(v_i-v_k-1)\leq-2.
\]
Repeating this step must therefore lead to a balanced vector $\mathbf b$, with $D(\mathbf v)\leq D(\mathbf b)$.

To reach a concentrated vector, choose a largest coordinate $v_i$ and transfer all the degree in the other coordinates to it, one unit at a time. At each step, choose $k\ne i$ with $v_k>0$ and replace $\mathbf v$ by $\mathbf v+\delta_i-\delta_k$. Reversing this transfer is a balancing step, because $v_i+1>v_k-1$. The inequality just proved therefore gives $D(\mathbf v+\delta_i-\delta_k)\leq D(\mathbf v)$. The chosen coordinate remains largest, and the sum of the other coordinates decreases by one at each step. The process ends at $s\delta_i$, with $D(s\delta_i)\leq D(\mathbf v)$. At fixed length and sum, all balanced vectors are permutations of one another, as are all concentrated vectors. Symmetry therefore gives the asserted extrema.
\end{proof}

\begin{corollary}[Mixed balancing]
\label{thm:mixed-liu-xu}
Let $0\leq p<q$ be integers. In each line choose a background $\Theta$ of $\kappa$- and $\lambda$-classes and nonnegative exponents of the $\psi$-classes so that each complete displayed integrand, including the two varying factors, has total codimension $3g-3+n$. Then
\begin{align}
 \langle\tau_{p+1}\tau_{q-1}\tau_{e_3}\cdots\tau_{e_n}\Theta\rangle_g
 &\geq\langle\tau_p\tau_q\tau_{e_3}\cdots\tau_{e_n}\Theta\rangle_g,
 \label{eq:mixed-liu-xu-psi}\\
 \langle\tau_{e_1}\cdots\tau_{e_n}\Theta\kappa_{p+1}\kappa_{q-1}\rangle_g
 &\geq\langle\tau_{e_1}\cdots\tau_{e_n}\Theta\kappa_p\kappa_q\rangle_g,
 \label{eq:mixed-liu-xu-kappa}\\
 \langle\tau_{e_1}\cdots\tau_{e_n}\Theta\lambda_{p+1}\lambda_{q-1}\rangle_g
 &\geq\langle\tau_{e_1}\cdots\tau_{e_n}\Theta\lambda_p\lambda_q\rangle_g.
 \label{eq:mixed-liu-xu-lambda}
\end{align}
Each line compares adjacent terms of a slice in a single family. The first line applies to any two distinct markings and requires $n\geq2$. The other two also allow $n=0$. If $\Theta$ is a product of $\kappa$-classes, possibly empty, and either $g\ne1$ or $n=1$, the first two inequalities are strict for $q\geq p+2$ by Theorem~\ref{thm:strict-psi-kappa-all-genera}. When $q=p+1$, the transfer interchanges the two degrees and gives equality.
\end{corollary}

\begin{proof}[Proof of Corollary~\ref{thm:mixed-liu-xu}]
In each of the three comparisons, fix all the remaining factors and write $S_t$ for the intersection number obtained by replacing $(p,q)$ with $(t,p+q-t)$, where $0\leq t\leq p+q$. By Theorem~\ref{thm:joint-tautological-lorentzian}, the terms are nonnegative and the slice is log-concave with no internal zeros.
For powers of two $\psi$-classes, interchanging their markings preserves the background. For two $\kappa$-factors or two $\lambda$-factors, symmetry in their degrees or indices, respectively, follows from commutativity. Thus $S_t=S_{p+q-t}$. Taking $N=2$ and $s=p+q$ in Lemma~\ref{lem:balancing} gives $S_{p+1}\geq S_p$, proving all three comparisons. If $q=p+1$, the two sides agree by symmetry. In the $\lambda$-comparison, at the rank boundary $q=g+1$, the original term vanishes and the term after the transfer is nonnegative. For $q\geq g+2$, both $\lambda$-monomials vanish.
\end{proof}

\subsubsection*{Relation to Schur positivity and bounds for squares of $\lambda$-classes}
The same-family $\lambda$-comparison in Corollary~\ref{thm:mixed-liu-xu} has an interesting a geometric interpretation through positivity theory. 
As observed by Liu and Xu \cite{LiuXu2007}, for $q \ge p+2$ and $q-1 \le g$, the degree-exchange difference $\lambda_{p+1}\lambda_{q-1} - \lambda_p\lambda_q$ is the Schur class $s_{(q-1,p+1)}(\mathbb{E})$ of the Hodge bundle $\mathbb{E}$. 
Representing background $\kappa$-factors on the smooth projective alteration $Y$ of the curve fibre power $\mathcal C^m$ gives an alternative, proof of same-family $\lambda$-balancing via nonnegative top intersections of products of Schur classes of nef bundles and nef divisor classes, including the remaining $\lambda$-factors and $\psi$-classes \cite{FultonLazarsfeld1983, DemaillyPeternellSchneider1994}. However, our Lorentzian framework, Theorem~\ref{thm:joint-tautological-lorentzian} establishes log-concavity \emph{unconditionally} when the two varying positions belong to \emph{different} tautological families ($\psi \leftrightarrow \lambda$ or $\kappa \leftrightarrow \lambda$), and the $M$-convex support of $F$ guarantees that all slices have no internal zeros.

\begin{remark}[Pairwise log-concavity]
Symmetry is needed only to pass from log-concavity to balancing. For a mixed $\psi$--$\kappa$ exchange, we obtain log-concavity directly from Theorem~\ref{thm:joint-tautological-lorentzian}. Take the two divisors to be the $\psi$-class at an original marking and the $\psi$-class at the additional marking on one curve copy. Keep one copy of the latter class fixed, so that varying the remaining exponent $a$ gives $\kappa_a$ on pushforward.

Beyond pairwise comparisons, these same-family $\lambda$-balancing inequalities combine with Mumford's relation $c(\mathbb{E})c(\mathbb{E}^\vee) = 1$ to yield a bound for mixed intersections containing the square of a $\lambda$-class. By expanding Mumford's relation in codimension $2p$, the difference $\lambda_p^2 - 2\lambda_{2p}$ decomposes into twice the sum of the elementary one-step balancing differences $\lambda_{2k}\lambda_{2p-2k} - \lambda_{2k-1}\lambda_{2p-2k+1}$ for $1\leq k\leq\lfloor p/2\rfloor$. After multiplication by the prescribed background and $\psi$-classes and integration, each summand is nonnegative. The Lorentzian framework therefore proves this intersection-number inequality unconditionally for $\lambda$-classes of every positive degree $p \ge 1$.
\footnote{Liu and Xu stated this quadratic bound for odd-degree $\lambda$-classes as a conditional consequence of their conjecture \cite[Corollary~4.5]{LiuXu2006v3}.} For $p=1$, the sum is empty and the inequality is an equality. The following corollary establishes a universal quadratic lower bound for the square of any $\lambda_p$ in terms of the class $\lambda_{2p}$.
\end{remark}

\begin{corollary}[Inequality for the square of a $\lambda$-class]\label{cor:hodge-square}
Let $p\geq1$ be an integer. Fix a background $\Theta$ and an exponent vector $\mathbf e\in\Z_{\geq0}^n$ such that $|\mathbf e|+\operatorname{codim}\Theta+2p=3g-3+n$. Then $\langle\tau_{\mathbf e}\Theta\lambda_p^2\rangle_g\geq2\langle\tau_{\mathbf e}\Theta\lambda_{2p}\rangle_g$.
\end{corollary}

\begin{proof}
For $p=2$, Mumford's relation gives $\lambda_2^2-2\lambda_4=2(\lambda_2^2-\lambda_1\lambda_3)$. The expression on the right compares $(1,3)$ with its balanced pair $(2,2)$. In general, Mumford's relation in codimension $2p$ reads $\sum_{j=0}^{2p}(-1)^j\lambda_j\lambda_{2p-j}=0$. Pairing the terms indexed by $j$ and $2p-j$ gives
\[
 2\lambda_{2p}+2\sum_{j=1}^{p-1}(-1)^j\lambda_j\lambda_{2p-j}
       +(-1)^p\lambda_p^2=0.
\]
For odd $p$, the central term is $-\lambda_p^2$, so rearranging gives
\[
 \lambda_p^2-2\lambda_{2p}
 =2\sum_{j=1}^{p-1}(-1)^j\lambda_j\lambda_{2p-j}.
\]
The upper limit $p-1$ is even, so each odd-indexed term with coefficient $-2$ can be paired with the following even-indexed term with coefficient $2$.

For even $p$, the central term is $+\lambda_p^2$, so the doubled sum over $1\leq j\leq p-1$ equals $-\lambda_p^2-2\lambda_{2p}$. Extending it through $j=p$ adds $2\lambda_p^2$, because $(-1)^p=1$, and gives the same difference as in the odd case:
\[
 \lambda_p^2-2\lambda_{2p}
 =2\sum_{j=1}^{p}(-1)^j\lambda_j\lambda_{2p-j}.
\]
The upper limit $p$ is now even, so the terms can again be paired in the same way. In both cases, grouping consecutive indices $2k-1$ and $2k$ gives
\[
 \lambda_p^2-2\lambda_{2p}
 =2\sum_{k=1}^{\lfloor p/2\rfloor}
 \bigl(\lambda_{2k}\lambda_{2p-2k}
       -\lambda_{2k-1}\lambda_{2p-2k+1}\bigr).
\]
In each summand, $2p-2k+1>2k-1$ because $1\leq k\leq\lfloor p/2\rfloor$. Moving one unit from $2p-2k+1$ to $2k-1$ gives the pair $(2k,2p-2k)$. Corollary~\ref{thm:mixed-liu-xu} therefore makes each difference nonnegative after multiplication by $\Theta\prod_i\psi_i^{e_i}$ and integration. Summing these inequalities gives the asserted bound. For $p=1$ the sum is empty and the inequality is an equality.
\end{proof}

\subsection*{Extrema in \texorpdfstring{powers of $\psi$-classes}{powers of psi-classes} and degrees of \texorpdfstring{$\kappa$}{kappa}-classes}

We apply the optimization framework of Lemma~\ref{lem:balancing} to determine the maximizing and minimizing exponent vectors for the $\psi$-classes and degree vectors for the $\kappa$-classes separately. Unlike the Hodge bundle $\mathbb{E}$, whose $\lambda$-classes vanish beyond the rank boundary $j>g$, the $\psi$- and $\kappa$-families have no similar rank cutoff. The only geometric boundary is the ambient dimension of the moduli space minus whatever codimension is occupied by the fixed background $\Theta$. For the $\kappa$-classes, the exponent vector $\mathbf e$ is fixed, so a single $\kappa$-class can carry the remaining codimension $d-|\mathbf e|-\operatorname{codim}\Theta$. The lemma also applies to concentrating the indices of the $\lambda$-classes. When the total degree of the varying $\lambda$-classes exceeds $g$, concentrating it in one factor makes that class vanish and gives minimum zero. We prove that balanced configurations maximize these intersection integrals, whereas concentrated configurations minimize them, yielding lower bounds for products of $\kappa$-classes.

\begin{corollary}\label{thm:hodge-kappa-visible-extrema}\label{cor:hidden-index-extrema}
Let $d=3g-3+n$ and choose a background $\Theta$ consisting of $\kappa$- and $\lambda$-classes.
\begin{enumerate}
\item Suppose $n\geq1$ and $\operatorname{codim}\Theta\leq d$. Let $\mathbf e\in\Z_{\geq0}^n$ range over the exponent vectors with sum $|\mathbf e|=d-\operatorname{codim}\Theta$. The intersections $\langle\tau_{\mathbf e}\Theta\rangle_g$ are symmetric in these exponents, and their exponential generating polynomial
\begin{equation}\label{eq:fixed-hodge-kappa-intersection}
 \sum_{|\mathbf e|=d-\operatorname{codim}\Theta}\langle\tau_{\mathbf e}\Theta\rangle_g\,\frac{\mathbf x^{\mathbf e}}{\mathbf e!}
\end{equation}
is Lorentzian or zero. On each two-coordinate slice the intersection numbers are log-concave and have no internal zeros. A balanced exponent vector gives a maximum and a concentrated vector gives a minimum.

\item For $m\geq1$ and $n\geq0$, fix $\Theta$ and an exponent vector $\mathbf e\in\Z_{\geq0}^n$ with $|\mathbf e|+\operatorname{codim}\Theta\leq d$. When $n=0$, stability requires $g\geq2$. Let $\mathbf a\in\Z_{\geq0}^m$ range over the degree vectors of the $m$ $\kappa$-classes with sum $|\mathbf a|=d-|\mathbf e|-\operatorname{codim}\Theta$. The intersections $\langle\tau_{\mathbf e}\Theta\kappa_{\mathbf a}\rangle_g$ are symmetric in these coordinates. Their exponential generating polynomial
\[
 \sum_{|\mathbf a|=d-|\mathbf e|-\operatorname{codim}\Theta}
 \langle\tau_{\mathbf e}\Theta\kappa_{\mathbf a}\rangle_g\,
 \frac{\mathbf y^{\mathbf a}}{\mathbf a!}
\]
is Lorentzian or zero, and their two-coordinate slices have the same log-concavity and no internal zeros. A balanced vector gives a maximum. A concentrated vector gives a minimum, so
\begin{equation}\label{eq:kappa-concentrated-bound}
 \langle\tau_{\mathbf e}\Theta\kappa_{\mathbf a}\rangle_g
 \geq(2g-2+n)^{m-1}\langle\tau_{\mathbf e}\Theta\kappa_{|\mathbf a|}\rangle_g.
\end{equation}
\end{enumerate}
\end{corollary}

\begin{proof}
For the $\psi$-extrema, take $N=n$ and $s=d-\operatorname{codim}\Theta$ in Lemma~\ref{lem:balancing}. For the $\kappa$-extrema, take $N=m$ and $s=d-|\mathbf e|-\operatorname{codim}\Theta$, with $\mathbf e$ fixed. The hypotheses ensure $N\geq1$ and $s\geq0$ in each case.

In the Tautological seesaw polynomial of Theorem~\ref{thm:joint-tautological-lorentzian}, we can differentiate each fixed variable to its prescribed order and set it to zero. This selects the prescribed powers and cancels their factorials. When the powers of the $\psi$-classes vary, the result is \eqref{eq:fixed-hodge-kappa-intersection}. When the degrees of the $\kappa$-classes vary, the same operation leaves the polynomial in the $\kappa$-variables. Both polynomials are Lorentzian, so the intersection numbers are nonnegative in each case. Lemma~\ref{lem:lorentzian-slices} gives log-concavity and no internal zeros on each slice, with empty support allowed. Relabelling markings preserves the intersections in \hyperref[thm:hodge-kappa-visible-extrema]{part~\textup{(1)}}, and permuting $\kappa$-factors preserves them in \hyperref[thm:hodge-kappa-visible-extrema]{part~\textup{(2)}}. This gives symmetry in both cases. Lemma~\ref{lem:balancing} therefore gives the balanced maximum and concentrated minimum in each case. For a concentrated vector the product of the $m$ classes is $\kappa_{|\mathbf a|}\kappa_0^{m-1}$, and $\kappa_0=2g-2+n$ gives \eqref{eq:kappa-concentrated-bound}.
\end{proof}

\begin{remark}[Pure descendants]
For $\Theta=1$, part~\textup{(1)} of Corollary~\ref{thm:hodge-kappa-visible-extrema} gives the extremal results for pure descendant integrals \cite{Schmitt2025}.
\end{remark}

While Theorem~\ref{thm:intro-strict} establishes strict balancing only in the absence of Hodge classes ($\ell = 0$), a separate and remarkably explicit strictness law emerges when the background contains the top Chern class $\lambda_g$ alongside any fixed product of $\kappa$-classes. In this setting, the normalized quantity $\mathbf{e}!\langle\tau_{\mathbf{e}}\lambda_g\kappa_{\mathbf{a}}\rangle_g$ is strictly positive and completely independent of the exponent vector $\mathbf{e}$. Thus, balancing the exponents strictly decreases the coordinate factorials $\mathbf{e}!$, ensuring that transferring a unit of degree from a larger exponent to a smaller one strictly increases the intersection number whenever they differ by at least two.

\begin{proposition}[Strict balancing with $\lambda_g$]\label{prop:strict-top-hodge}\label{subsec:strict-top-hodge}
Fix a stable pair $(g,n)$ with $n\geq1$. Take $m\geq0$ and the background $\lambda_g\kappa_{\mathbf a}$, where $\mathbf a\in\Z_{\geq0}^m$ is the possibly empty vector of degrees of the $\kappa$-classes with $|\mathbf a|\leq2g-3+n$. As the exponent vector $\mathbf e\in\Z_{\geq0}^n$ varies with $|\mathbf e|=2g-3+n-|\mathbf a|$, the product $\mathbf e!\langle\tau_{\mathbf e}\lambda_g\kappa_{\mathbf a}\rangle_g$ is positive and independent of $\mathbf e$. If $e_i\geq e_k+2$ for distinct coordinates $i,k$, transferring one unit from the larger to the smaller strictly increases the intersection number, so
\[
 \langle\tau_{\mathbf e-\delta_i+\delta_k}
 \lambda_g\kappa_{\mathbf a}\rangle_g
 >\langle\tau_{\mathbf e}\lambda_g\kappa_{\mathbf a}\rangle_g.
\]
\end{proposition}

\begin{proof}
First consider $\lambda_g$ alone. If $g,n\geq1$ and $|\mathbf e|=2g-3+n$, the classical $\lambda_g$-formula \cite{FaberPandharipande2003} gives
\[
 \langle\tau_{\mathbf e}\lambda_g\rangle_g
 =\frac{(2g-3+n)!}{\mathbf e!}
       \langle\tau_{2g-2}\lambda_g\rangle_g,
 \qquad \langle\tau_{2g-2}\lambda_g\rangle_g>0.
\]
In genus zero, $\lambda_0=1$ and the descendant integral is $(n-3)!/\mathbf e!$~\cite[(2.3)]{KMZ1996}. With additional fixed $\kappa$-factors, the inversion formula of Kaufmann--Manin--Zagier~\cite[Theorem~2.2]{KMZ1996} gives a sum over partitions of the factor positions. For $m\geq1$, write a partition of $\{1,\ldots,m\}$ as $\{B_1,\ldots,B_k\}$, where $k$ is its number of blocks. Each block $B_b$ gives one new marking at which the exponent of the $\psi$-class is $1+\sum_{r\in B_b}a_r$. Counting each unordered partition once, we have
\[
 \langle\tau_{\mathbf e}\lambda_g\kappa_{\mathbf a}\rangle_g
 =\sum_{\{B_1,\ldots,B_k\}}(-1)^{m-k}
   \left\langle\tau_{\mathbf e}\lambda_g
     \prod_{b=1}^k\tau_{1+\sum_{r\in B_b}a_r}\right\rangle_g.
\]
For example, when $m=2$, the two singleton blocks give exponents $a_1+1$ and $a_2+1$ with a plus sign. Merging them into one block gives exponent $a_1+a_2+1$ with a minus sign.

For a partition with $k$ blocks, the Hodge bundle pulls back along the map $\Mbar_{g,n+k}\to\Mbar_{g,n}$ forgetting the $k$ new markings. Each boundary correction to the pullback of $\psi_i$ is supported on a divisor parametrizing curves with a rational tail carrying marking $i$ and at least one of the new markings~\cite[Lemma~3.1]{ArbarelloCornalba1998Cohomology}. If the tail carries $s$ new markings, it varies in $\Mbar_{0,s+2}$, of dimension $s-1$. The corresponding powers of $\psi$-classes have total codimension at least $s$, so their product vanishes on this factor. Thus we may replace the pullbacks of the original $\psi$-classes by the corresponding $\psi$-classes on $\Mbar_{g,n+k}$.

Since $|\mathbf e|+|\mathbf a|=2g-3+n$, the exponents of the $\psi$-classes in the term with $k$ new markings sum to $2g-3+n+k$. For $g\geq1$, applying the $\lambda_g$-formula to each term therefore gives
\[
 \langle\tau_{\mathbf e}\lambda_g\kappa_{\mathbf a}\rangle_g
 =\frac{\langle\tau_{2g-2}\lambda_g\rangle_g}{\mathbf e!}
   \sum_{\{B_1,\ldots,B_k\}}(-1)^{m-k}
   \frac{(2g-3+n+k)!}
        {\displaystyle\prod_{b=1}^k
          \left(1+\sum_{r\in B_b}a_r\right)!}.
\]
After multiplication by $\mathbf e!$, the remaining expression depends only on $g,n$, the fixed vector $\mathbf a$, and the partitions, so it is independent of $\mathbf e$. In genus zero, the descendant formula gives the same sum with numerator $(n+k-3)!$ and with the one-point Hodge integral replaced by $1$. Thus in every genus the intersection is a constant multiple of $1/\mathbf e!$.

To see that this constant is positive, suppose the $m\geq1$ fixed $\kappa$-factors have degrees $a_1,\ldots,a_m$, with $|\mathbf e|+|\mathbf a|=2g-3+n$. The concentrated vector $(|\mathbf a|,0,\ldots,0)$ gives the product $\kappa_{|\mathbf a|}\kappa_0^{m-1}$. By \eqref{eq:kappa-concentrated-bound} with $\Theta=\lambda_g$, we have
\[
 \langle\tau_{\mathbf e}\lambda_g\kappa_{\mathbf a}\rangle_g
 \geq(2g-2+n)^{m-1}
      \langle\tau_{\mathbf e}\lambda_g\kappa_{|\mathbf a|}\rangle_g.
\]
Stability gives $\kappa_0=2g-2+n>0$, so it remains to show that the bracket on the right is positive.

To evaluate the bracket, introduce the marking $n+1$ in the definition of $\kappa_{|\mathbf a|}$. Let $\pi:\Mbar_{g,n+1}\to\Mbar_{g,n}$ forget this marking and stabilize the curve. The Hodge bundle pulls back under the forgetful map. By the same argument with $s=1$, the factor $\psi_{n+1}^{|\mathbf a|+1}$ annihilates the boundary corrections to the $\psi$-classes at the original markings. The projection formula thus identifies the bracket with $\langle\tau_{\mathbf e}\tau_{|\mathbf a|+1}\lambda_g\rangle_g$. The exponents of the $\psi$-classes sum to $|\mathbf e|+|\mathbf a|+1=2g-2+n$, so the $\lambda_g$-formula in positive genus and the descendant formula in genus zero give
\[
 \begin{aligned}
 \langle\tau_{\mathbf e}\lambda_g\kappa_{|\mathbf a|}\rangle_g
 &=\langle\tau_{\mathbf e}\tau_{|\mathbf a|+1}\lambda_g\rangle_g\\
 &=\begin{cases}
 \displaystyle\frac{(2g-2+n)!}{\mathbf e!\,(|\mathbf a|+1)!}
       \langle\tau_{2g-2}\lambda_g\rangle_g,&g\geq1,\\[8pt]
 \displaystyle\frac{(n-2)!}{\mathbf e!\,(|\mathbf a|+1)!},&g=0.
 \end{cases}
 \end{aligned}
\]
{\emergencystretch=4em Both expressions are positive, since all factorials are positive and $\langle\tau_{2g-2}\lambda_g\rangle_g>0$ for $g\geq1$. The concentrated bound therefore gives $\langle\tau_{\mathbf e}\lambda_g\kappa_{\mathbf a}\rangle_g>0$. Multiplying by $\mathbf e!>0$ proves that the constant numerator is positive.\par}

For distinct coordinates $i,k$ with $e_i\geq e_k+2$, moving one unit towards balance replaces $\mathbf e$ by $\mathbf e-\delta_i+\delta_k$ and strictly decreases $\mathbf e!$. The numerator is positive and independent of those exponents. Cancelling this common numerator and the unchanged coordinate factorials gives
\[
\begin{aligned}
 \frac{\langle\tau_{\mathbf e-\delta_i+\delta_k}
                   \lambda_g\kappa_{\mathbf a}\rangle_g}
      {\langle\tau_{\mathbf e}\lambda_g\kappa_{\mathbf a}\rangle_g}
 &=\frac{\mathbf e!}{(\mathbf e-\delta_i+\delta_k)!}\\
 &=\frac{e_i!e_k!}{(e_i-1)!(e_k+1)!}
 =\frac{e_i}{e_k+1}>1.
\end{aligned}
\]
The last inequality follows from $e_i\geq e_k+2$, so the integral with $\lambda_g$ strictly increases.
\end{proof}

\begin{remark}
[The classes $\lambda_j$ with $j<g$]
\label{rem:lower-hodge-factorial-dependence}
Does the factorial factorization of Proposition~\ref{prop:strict-top-hodge} extend to lower Chern classes $\lambda_j$ with $j < g$? On $\Mbar_{g,2}$ with $g \ge 1$ and $0 \le j < g$, the string and dilaton equations evaluate the transfer from $(0, 3g-1-j)$ to $(1, 3g-2-j)$. Cancelling the common one-point integral $\langle\tau_{3g-2-j}\lambda_j\rangle_g > 0$ ((Theorem~\ref{thm:mixed-intersection-positivity})) gives us \[ \frac{\langle\tau_1\tau_{3g-2-j}\lambda_j\rangle_g} {\langle\tau_0\tau_{3g-1-j}\lambda_j\rangle_g} = 2g - 1 < 3g - 1 - j = \frac{(3g - 1 - j)!}{(3g - 2 - j)!}. \] 
If $\mathbf{e}!\langle\tau_{\mathbf{e}}\lambda_j\rangle_g$ were independent of $\mathbf{e}$, these two ratios would agree. The factor $2g-1$ gives equality of the two intersection numbers for $g = 1$ and a strict increase for $g \ge 2$, confirming that factorial factorization fails for all $j < g$ and deciding strictness only for this specific transfer. 
\end{remark}

\subsection*{Bounds for mixed intersection numbers}
Applying the extremality results of Corollary~\ref{thm:hodge-kappa-visible-extrema} yields two-sided bounds on products of $\kappa$-classes in the presence of an arbitrary background $\Theta$ of $\kappa$- and $\lambda$-classes. The lower bound is realized by concentrating all varying codimension into a single class $\kappa_s$. For the upper bound, we first pad the degree vector with zeros to length $\max\{m,s\}$, where $s$ is the total degree of the $m$ varying $\kappa$-classes. The balanced vector of this length has $s$ entries equal to one and all remaining entries equal to zero. When $m<s$, the resulting upper bound need not be attained at the original length $m$.

\begin{corollary}[Bounds with a fixed background]\label{cor:fixed-background-bounds}
Fix a stable pair $(g,n)$ and let $d=3g-3+n$. Choose a background $\Theta$ consisting of $\kappa$- and $\lambda$-classes and a vector $\mathbf e\in\Z_{\geq0}^n$ with $|\mathbf e|+\operatorname{codim}\Theta\leq d$. Put $s=d-|\mathbf e|-\operatorname{codim}\Theta$. For every $m\geq1$ and every degree vector $\mathbf a\in\Z_{\geq0}^m$ with $|\mathbf a|=s$, we have
\begin{equation}\label{eq:fixed-background-kappa-bounds}
 \begin{aligned}
 \kappa_0^{m-1}\langle\tau_{\mathbf e}\Theta\kappa_s\rangle_g
 &\leq\langle\tau_{\mathbf e}\Theta\kappa_{\mathbf a}\rangle_g
 &\leq\kappa_0^{m-s}\langle\tau_{\mathbf e}\Theta\kappa_1^s\rangle_g.
 \end{aligned}
\end{equation}
\end{corollary}

\begin{proof}
The lower bound is \eqref{eq:kappa-concentrated-bound} with $|\mathbf a|=s$. For the upper bound, keep $\Theta$ and $\mathbf e$ fixed. Pad the vector $\mathbf a$ to length $\max(m,s)$ with zeros. Each appended zero adds a factor $\kappa_0=2g-2+n$ on the same moduli space, so padding multiplies the original integral by $\kappa_0^{\max(m,s)-m}$ without changing the total degree. The padded vector still has sum $s$, and its length is at least $s$. Balanced coordinates differ by at most one. If one coordinate were at least two, all the others would be at least one, so their sum would exceed $\max(m,s)$ and hence $s$. Thus every coordinate of the balanced vector is zero or one. Its balanced form has $s$ ones and $\max(m,s)-s$ zeros, so Corollary~\ref{cor:hidden-index-extrema} gives
\[
 \kappa_0^{\max(m,s)-m}\langle\tau_{\mathbf e}\Theta\kappa_{\mathbf a}\rangle_g
 \leq\kappa_0^{\max(m,s)-s}\langle\tau_{\mathbf e}\Theta\kappa_1^s\rangle_g.
\]
Since $\kappa_0>0$, cancelling the factor $\kappa_0^{\max(m,s)-m}$ gives the upper bound in \eqref{eq:fixed-background-kappa-bounds}. The exponent left on the right is $(\max(m,s)-s)-(\max(m,s)-m)=m-s$. When $m<s$, the negative power in the bound is a reciprocal power of the positive scalar $\kappa_0$.
\end{proof}

Liu and Xu originally deduced the following bounds in positive genus conditionally from their balancing conjecture \cite[Corollary~5.3]{LiuXu2007}. By specializing Corollary~\ref{cor:fixed-background-bounds} to the trivial background $\Theta = 1$ and $\mathbf{e} = \mathbf{0}$, we establish them unconditionally across all stable pairs.

\begin{corollary}[Unconditional Liu--Xu bounds] 
\label{cor:liu-xu-bounds} 
\label{cor:wp-lower-bound} 
Let $(g,n)$ be the stable pair and set $d = 3g - 3 + n$, then for every $m \ge 1$ and every degree vector $\mathbf{a} \in \Z_{\ge 0}^m$ with $|\mathbf{a}| = d$, \begin{equation}
\label{eq:liu-xu-kappa-bounds} 
\frac{\kappa_0^{m-1}}{24^g g!} \;\le\; \langle\tau_0^n \kappa_{\mathbf{a}}\rangle_g \;\le\; \kappa_0^{m-d} \langle\tau_0^n \kappa_1^d\rangle_g. 
\end{equation} 
The lower bound is attained uniquely (up to permutation) by the concentrated vector $(d, 0, \dots, 0)$. 
\end{corollary}

\begin{proof}
Apply Corollary~\ref{cor:fixed-background-bounds} with $\Theta=1$ and $\mathbf e=\mathbf0$. The definition of $\kappa_d$ gives $\langle\tau_0^n\kappa_d\rangle_g=\langle\tau_0^n\tau_{d+1}\rangle_g$. For $g\geq1$, the string equation reduces the latter to $\langle\tau_{3g-2}\rangle_g=1/(24^g g!)$. For $g=0$, the genus-zero descendant formula gives one.

For uniqueness, we may assume $m,d\geq2$, since otherwise every degree vector is concentrated. Starting from a nonconcentrated vector, choose a largest coordinate and transfer the degree of the other coordinates to it, one unit at a time. By Corollary~\ref{thm:mixed-liu-xu}, the integral cannot increase. It therefore suffices to show that the last step, from $(d-1,1,0,\ldots,0)$ to $(d,0,\ldots,0)$ up to permutation, strictly decreases the integral. For $g\ne1$, this follows from the strict $\kappa$-inequality in Corollary~\ref{thm:mixed-liu-xu} applied in the reverse direction.

Suppose now that $g=1$, so that $d=n\geq2$. By the inversion formula of Kaufmann--Manin--Zagier~\cite[Theorem~2.2]{KMZ1996} and the string equation,
\[
\begin{aligned}
\langle\tau_0^n\kappa_{n-1}\kappa_1\rangle_1
&=\langle\tau_0^n\tau_n\tau_2\rangle_1-\langle\tau_0^n\tau_{n+1}\rangle_1\\
&=\frac{1+n+\binom{n}{2}}{24}-\frac{1}{24}
>\frac{n}{24}
=\langle\tau_0^n\kappa_n\kappa_0\rangle_1.
\end{aligned}
\]
Indeed, when we remove the $n$ copies of $\tau_0$ from $\langle\tau_0^n\tau_n\tau_2\rangle_1$, there are $\binom{n}{r}$ ways to lower the index of $\tau_2$ exactly $r$ times, for $0\leq r\leq2$. Each resulting two-point integral equals $1/24$ by the string and dilaton equations. The remaining $m-2$ factors of $\kappa_0=n$ multiply both sides of the strict inequality by $n^{m-2}$, which proves uniqueness.
\end{proof}

For pure descendants with $n \ge 1$ markings and total degree $|\mathbf{e}| = d$, Liu and Xu deduced from their balancing conjecture the universal lower bound $\langle\tau_{\mathbf{e}}\rangle_g \ge 1/(24^g g!)$ \cite[Corollary~5.4]{LiuXu2007}. Corollary~\ref{thm:hodge-kappa-visible-extrema} immediately reduces this inequality to the concentrated vector $(d, 0, \dots, 0)$ \cite{Schmitt2025}, where the string equation in positive genus and the descendant formula in genus zero evaluate the bracket to $1/(24^g g!)$. Setting $m = d \ge 1$ and specializing all $\kappa$-factors to degree one ($\mathbf{a} = (1, \dots, 1)$) in \eqref{eq:liu-xu-kappa-bounds} yields an explicit geometric lower bound for the top power of the first Miller--Morita--Mumford class:
 \begin{equation}\label{eq:wp-lower-bound} \int_{\Mbar_{g,n}} \kappa_1^d \;\ge\; \frac{(2g - 2 + n)^{d-1}}{24^g g!}. 
 \end{equation} 
 
 \begin{remark}[Weil--Petersson volumes]\label{rem:wp-volume-bounds} The inequality \eqref{eq:wp-lower-bound} bounds the raw intersection number of $\kappa_1^d$. Under Wolpert's theorem $[\omega_{\mathrm{WP}}] = 2\pi^2 \kappa_1$, extended to pointed curves by Arbarello and Cornalba~\cite[p.~714]{ArbarelloCornalba1996}, the Riemannian Weil--Petersson volume of $\mathcal{M}_{g,n}$ is given by \[ \operatorname{Vol}_{\mathrm{WP}}(\mathcal{M}_{g,n}) = \frac{(2\pi^2)^d}{d!} \int_{\Mbar_{g,n}} \kappa_1^d. \] While \eqref{eq:wp-lower-bound} provides an unconditional, elementary lower bound valid for all stable pairs $(g,n)$, deep asymptotic analyses for fixed $n$ and large genus $g \to \infty$ yield sharper growth rates \cite{MirzakhaniZograf2015}. 
\end{remark}

\subsection*{The maximum for pure descendants}
For pure descendants, concentration gives the minimum explicitly and balancing maximizes the intersections. To evaluate the maximum when $g\geq2$ and $n\geq3g-3$, we can remove the $\tau_1$ factors by the dilaton equation iteritively, to reduce the maximum to the fixed base integral $\langle \tau_2^{3g-3}\rangle_g$.

\begin{corollary}\label{cor:balanced-descendant-maximum}
Let $g\geq2$, $n\geq3g-3$, and $d=3g-3+n$. Then
\begin{equation}\label{eq:balanced-descendant-maximum}
 \max_{\substack{\mathbf e\in\Z_{\geq0}^n\\|\mathbf e|=d}}\langle\tau_{\mathbf e}\rangle_g
 =\frac{(2g-3+n)!}{(5g-6)!}\langle\tau_2^{3g-3}\rangle_g.
\end{equation}
\end{corollary}

\begin{proof}
Corollary~\ref{thm:hodge-kappa-visible-extrema} with $\Theta=1$ shows that a balanced vector gives a maximum. Its average coordinate is $d/n=1+(3g-3)/n$, which lies in $(1,2]$. Since balanced coordinates differ by at most one, every coordinate is one or two. Their sum is $n+(3g-3)$, so exactly $3g-3$ coordinates are two and the remaining $n-3g+3$ coordinates are one. The maximum is therefore $\langle\tau_2^{3g-3}\tau_1^{n-3g+3}\rangle_g$. The dilaton equation removes one $\tau_1$-insertion and multiplies the remaining integral by $2g-2$ plus the number of remaining markings. Removing all $n-3g+3$ such insertions gives
\[
 \langle\tau_2^{3g-3}\tau_1^{n-3g+3}\rangle_g
 =\left(\prod_{k=3g-2}^{n}(2g-3+k)\right)
   \langle\tau_2^{3g-3}\rangle_g
 =\frac{(2g-3+n)!}{(5g-6)!}\langle\tau_2^{3g-3}\rangle_g.
\]
Here $k$ is the number of markings before a removal. When $n=3g-3$, there are no $\tau_1$-insertions, and the empty product equals one.
\end{proof}

\begin{remark}
The dilaton reduction in \eqref{eq:balanced-descendant-maximum} falls back to equation~(5) of Schmitt \cite{Schmitt2025}, leaving only the base sequence $\langle\tau_2^{3g-3}\rangle_g$ to be determined. Interestingly, this sequence is governed by the Painlev\'e~I recursion \cite{ItzyksonZuber1992,BorotEynardGiacchetto2025,GuoYangZagier2026} (see in particular \S4.4 of Borot, Eynard and Giacchetto). For the remaining regime $1 \le n < 3g - 3$, the general recursive algorithm developed in Appendix~\ref{app:balanced-recursion} gives us the balanced descendant maximum completely (Theorem~\ref{thm:balanced-descendant-recursion}).
\end{remark}

\section{Log-concavity and a central limit theorem for one-point Hodge integrals}
\label{sec:cosecant}
In Section~\ref{sec:balancing}, the discrete invariance under the involution of same-family slices forced their log-concave profiles to peak at the balanced center. We now turn to cross-family slices, where degree is exchanged between the $\psi$-class at a single marked point and varying $\lambda$-classes $\lambda_j$, which we call $\psi$--$\lambda$ slice on $\Mbar_{g,1}$. Here the reflection symmetry is broken, yet the Lorentzian machinery of Theorem~\ref{thm:joint-tautological-lorentzian} continues to govern the geometry, guaranteeing coefficient log-concavity. 
It is very interesting that these one-point intersection numbers are captured analytically by the beauiful identity of Faber and Pandharipande \cite{FaberPandharipande2000}, 
\begin{equation}\label{eq:one-point-hodge-series} 1 + \sum_{g\geq1} t^{2g} \sum_{k=0}^g u^k \langle\tau_{2g-2+k}\lambda_{g-k}\rangle_g = \left(\frac{t/2}{\sin(t/2)}\right)^{u+1}. 
\end{equation} 
For each genus $g \ge 1$, extracting the coefficient of $t^{2g}$ yields the polynomial \[ P_g(u) = [t^{2g}] \left(\frac{t/2}{\sin(t/2)}\right)^{u+1} = \sum_{k=0}^g c_{g,k} u^k \] 
from Theorem~\ref{thm:intro-one-point}, whose coefficients $c_{g,k} = \langle\tau_{2g-2+k}\lambda_{g-k}\rangle_g$ computes the one-point Hodge integrals. 

\begin{example}[The one-point seesaw in genus two]\label{ex:genus-two-hodge-exchange} In genus two, setting $g=2$ isolates the coefficient of $t^4$. Expanding $(t/2)/\sin(t/2) = 1 + t^2/24 + 7t^4/5760 + O(t^6)$ gives \[ P_2(u) = [t^4]\left(\frac{t/2}{\sin(t/2)}\right)^{u+1} = \frac{7(u+1)}{5760} + \frac{u(u+1)}{2\cdot 24^2} = \frac{5u^2 + 12u + 7}{5760}. \] 
With $k = 2 - j$, the coefficients of $u^2, u, 1$ in $5760 P_2(u)$ recover the numerators $5,12,7$ from the cross-family slice of Example~\ref{ex:genus-two-cross-family-seesaw}. 
Notice that $12^2 = 144 > 5 \times 7 = 35$, showing strict log-concavity. To reconcile the polynomial $P_2(u)$ with the Lorentzian form $F(x,z)$ of Theorem~\ref{thm:joint-tautological-lorentzian}, let $\varpi:\mathbb{P}(\mathbb{E})\to\Mbar_{2,1}$ be the projective bundle projection with $\zeta = c_1(\mathcal{O}(1))$. Pulling back $\psi_1$ and using the pushforward identity $\varpi_*(\zeta^{1+j}) = \lambda_j$, differentiating $F(x,z)$ twice in $x$ produces the quadratic form 
\[ \begin{aligned} \partial_x^2 F(x,z) &= \frac{1}{2!} \int_{\mathbb{P}(\mathbb{E})} \zeta\psi_1^2 (x\psi_1 + z\zeta)^2 \\ &= \frac{1}{5760} \left(\frac{5}{2!} x^2 + 12 xz + \frac{7}{2!} z^2\right). \end{aligned} \] 
While this quadratic is a divided-power polynomial whose Hessian entries recover the intersection numbers, $P_2(u)$ is an ordinary generating polynomial whose coefficients are the intersection numbers themselves. 
\end{example} 

In the special functions community, $4^g P_g(u)$ is known as the \emph{generalized cosecant number}, defined as the coefficient of $x^{2g}$ in $(x/\sin x)^{u+1}$ \cite{daFonsecaGlasserKowalenko2018}, where the factor $4^g$ reflects the variable change $x = t/2$. In N{\o}rlund's notation, $P_g(u)$ is equal to the generalized Bernoulli polynomial $B_{2g}^{(u+1)}((u+1)/2)$ multiplied by $(-1)^g/(2g)!$ \cite{LiuSrivastavaWang2014}. The log-concavity of the coefficients of $P_g$ also follows from Ross and Toma~\cite[Corollary~10.7, (10.7)]{RossToma2021}. Indeed, for $g\geq1$, take the smooth projective cover $f\colon Y\to\Mbar_{g,1}$ of Lemma~\ref{prop:projective-model} with $m=0$. Applying their inequality to the nef bundle $f^*\mathbb E$ and the nef divisor class $f^*\psi_1$ gives log-concavity in $j$ of $\int_Y c_j(f^*\mathbb E)(f^*\psi_1)^{3g-2-j}=(\deg f)c_{g,g-j}$ for $0\leq j\leq g$. Reversing the order and dividing by $\deg f$ gives the assertion. 
As we will see, Newton's inequalities do not explain this log-concavity directly, since $P_g(u)$ develops non-real complex roots for all $g \ge 3$. In genus three the binomially normalized coefficients are nevertheless log-concave.

\begin{corollary}
\label{cor:cosecant-coefficients} 
For each integer \(g\geq 0\), write \(P_g(u)=\sum_{k=0}^{g}c_{g,k}u^k\). Then the following hold.
\begin{enumerate}
\item The coefficients \(c_{g,0},\ldots,c_{g,g}\) are positive and log-concave.
\item The sequence \(\bigl(c_{g,k}/\binom{g}{k}\bigr)_{k=0}^{g}\) is log-concave if and only if \(g\leq 3\). 
\item The polynomial \(P_g(u)\) has only real zeros if and only if \(g\leq 2\). 
\end{enumerate} 
\end{corollary}

\begin{proof}
The case $g=0$ is $P_0(u)=1$. For $g\geq1$, Faber--Pandharipande's identity \eqref{eq:one-point-hodge-series} identifies each coefficient as
\begin{equation}\label{eq:cosecant-hodge-coefficient}
 c_{g,k}=\langle\tau_{2g-2+k}\lambda_{g-k}\rangle_g
        =\int_{\Mbar_{g,1}}\psi_1^{2g-2+k}\lambda_{g-k}.
\end{equation}
The corresponding coefficient in the Tautological seesaw polynomial is $c_{g,k}/((2g-2+k)!(g-k)!)$. In $P_g$ the ordinary coefficient of $u^k$ is the intersection number $c_{g,k}$ itself. To compare these numbers, apply Corollary~\ref{cor:hodge-index-exchanges} with $n=1$, $\Theta=1$, and $e_1=0$. The remaining degree is $s=3g-2\geq g$, so the index $j$ of $\lambda_j$ runs from $0$ to $g$. Setting $j=g-k$ reads this sequence in reverse order, so the coefficients of $P_g$ are log-concave and have no internal zeros. Each $c_{g,k}$ in \eqref{eq:cosecant-hodge-coefficient} is positive by Theorem~\ref{thm:mixed-intersection-positivity}, since there is just one Hodge class and its index lies between zero and $g$.

For the remaining assertions, set $v=u+1$. When $g\geq1$, the generating series in \eqref{eq:one-point-hodge-series} is $1$ at $u=-1$, so $P_g(-1)=0$. Thus the monic polynomial $Q_g(v)=P_g(v-1)/c_{g,g}$ is divisible by $v$. We shall use the three leading coefficients of $Q_g$ twice, first in degree $g$ and then, after dividing by $v$, in degree $g-1$. Suppose $g\geq2$, and write $A$ and $B$ for the coefficients of $v^{g-1}$ and $v^{g-2}$ in $Q_g(v)$. To compute them, expand
\[
 \log\left(\frac{t/2}{\sin(t/2)}\right)
 =\frac{t^2}{24}+\frac{t^4}{2880}+\frac{t^6}{181440}+O(t^8).
\]
In the exponential of $v$ times this series, the term of degree $g$ in $v$ contributing to $t^{2g}$ uses $g$ quadratic terms. Thus $c_{g,g}=1/(24^g g!)$. For the coefficient of $v^{g-1}$, two quadratic terms are replaced by one quartic term. For $v^{g-2}$, the only possibilities are one sextic term or two quartic terms, with all remaining terms quadratic. Dividing by $c_{g,g}$ gives
\[
 A=\frac{g(g-1)}5,\qquad
 B=g(g-1)(g-2)\left(\frac{8}{105}+\frac{g-3}{50}\right).
\]

We first test log-concavity of the binomially normalized coefficients at $k=g-1$. Substituting $v=u+1$ changes the two coefficients $A,B$ to $A+g$ and $B+(g-1)A+\binom{g}{2}$, respectively. The additional terms cancel in the difference, giving
\begin{equation}\label{eq:cosecant-newton-failure}
 \left(\frac{c_{g,g-1}}{g\,c_{g,g}}\right)^2
 -\frac{c_{g,g-2}}{\binom{g}{2}c_{g,g}}
 =\left(\frac{A}{g}\right)^2-\frac{B}{\binom{g}{2}}
 =\frac{55-17g}{525}.
\end{equation}
This is negative for every $g\geq4$ and for $g=2,3$ it is positive. In these two genera the constant term of $Q_g$ vanishes, and its positive coefficients occupy at most three consecutive degrees. Thus \eqref{eq:cosecant-newton-failure} gives all that is needed for the binomially normalized coefficients of $Q_g$ to be log-concave. By the bivariate criterion of Br\"and\'en and Huh \cite{BrandenHuh2020}, the homogenization $y^gQ_g(x/y)$ is Lorentzian. Substituting $x+y$ for $x$ preserves Lorentzianity by Remark~\ref{rem:lorentzian-properties} and gives $y^gP_g(x/y)/c_{g,g}$. The same criterion therefore gives binomially normalized log-concavity for $P_g$. In genera zero and one there is no interior inequality to check.

Finally, suppose $g\geq3$. The polynomial $Q_g(v)/v$ has degree $g-1$ and the same three leading coefficients $1,A,B$. If it had only real zeros, Newton's inequality in degree $g-1$ would give
\[
 0\leq\left(\frac{A}{g-1}\right)^2-\frac{B}{\binom{g-1}{2}}
   =-\frac{17g}{525}.
\]
It follows that $Q_g(v)/v$, and hence $P_g(u)$, has a nonreal zero for every $g\geq3$. For $g=1,2$, dividing out the root $u=-1$ leaves a real polynomial of degree at most one. Since $P_0=1$, this proves the last assertion in every genus.
\end{proof}

\subsection*{The central limit theorem and the location of the maximum}
Because the coefficients $c_{g,k}$ of $P_g(u)$ are strictly positive, normalizing them by their sum $P_g(1)$ transforms the one-point Tautological seesaw into a discrete probability distribution for each genus $g \ge 1$. Having established that this profile is log-concave and hence unimodal for every fixed $g$, we can now pose the question of large genus asymptotics. Applying singularity analysis \cite{FlajoletOdlyzko1990} and Hwang's quasi-powers theorem \cite{Hwang1998} to the Faber--Pandharipande identity~\eqref{eq:one-point-hodge-series} provides an answer to this question with a central limit theorem where the distribution becomes asymptotically normal, with its peak drifting logarithmically below the top Chern class $\lambda_g$.

\begin{proposition}[A central limit theorem for one-point Hodge integrals]
\label{prop:one-point-limit-law} 
For each $g \geq 1$, let $K_g$ be the random variable on $\{0,\ldots,g\}$ with distribution $\Pr(K_g=k) = c_{g,k}/P_g(1)$, and write $\mu_g = \operatorname{E}[K_g]$ and $\sigma_g^2 = \operatorname{Var}(K_g)$ (with $\sigma_g > 0$) for its mean and variance. Then, as $g \to \infty$: 
\begin{enumerate}
 \item \textbf{Mean and variance:} Hving \(\gamma\) denoteing the Euler's constant, 
 \begin{equation}\label{eq:one-point-limit-moments} 
 \begin{aligned} \mu_g &= \log(2g) + \gamma - 1 - \frac{3}{4g} + O(g^{-2}), \\ \sigma_g^2 &= \log(2g) + \gamma - \frac{\pi^2}{6} - \frac{5}{4g} + O(g^{-2}). 
 \end{aligned} 
 \end{equation} 
 \item \textbf{Normal limit:} The standardized variable $(K_g - \mu_g)/\sigma_g$ converges in distribution to the standard normal law $\mathcal{N}(0,1)$.
  \item \textbf{Fixed-index asymptotics:} For every fixed integer $k \geq 0$, \begin{equation}
  \label{eq:one-point-fixed-index} c_{g,k} \sim 2(2\pi)^{-2g}\frac{(\log(2g))^k}{k!}. \end{equation} 
  \end{enumerate} 
  \end{proposition}

\begin{proof}
By the definition of $K_g$, its moment generating function is $\operatorname{E}[e^{sK_g}]=P_g(e^s)/P_g(1)$. Thus, to compute the mean and variance of $K_g$ and prove the normal limit, we need to study $P_g(u)$ near $u=1$. For a fixed $k$, the intersection number $c_{g,k}$ is the coefficient of $u^k$ in the expansion of $P_g(u)$ at $u=0$. A single estimate for $P_g(u)$ will allow us to work in both neighborhoods.

The two poles of $(t/2)/\sin(t/2)$ closest to the origin are $t=\pm2\pi$. Since the series is even in $t$, we may set $z=(t/(2\pi))^2$, so that both poles correspond to $z=1$. Euler's product formula for the sine gives
\[
 \frac{\pi\sqrt z}{\sin(\pi\sqrt z)}
 =\frac{H(z)}{1-z},\qquad
 H(z)=\prod_{h\geq2}(1-z/h^2)^{-1}.
\]
By the Faber--Pandharipande identity~\eqref{eq:one-point-hodge-series}, the coefficient of $z^g$ in $(H(z)/(1-z))^{u+1}$ is $(2\pi)^{2g}P_g(u)$.

The function $H$ is analytic and nonzero for $|z|<4$. On this disk slit along $[1,4)$, we take the branches of $\log H(z)$ and $\log(1-z)$ that vanish at the origin. At $z=1$ the product defining $H$ telescopes, giving $H(1)=2$, and logarithmic differentiation gives $H'(1)/H(1)=\sum_{h\geq2}(h^2-1)^{-1}=3/4$. Hence, as $z$ tends to $1$ in the slit disk,
\[
 \left(\frac{H(z)}{1-z}\right)^{u+1}
 =2^{u+1}(1-z)^{-u-1}
   \left(1-\frac{3(u+1)}4(1-z)+O((1-z)^2)\right).
\]
Here and below, the estimates hold uniformly for $u$ in any fixed compact subset of the half-plane $\operatorname{Re}u>-1$.

After subtracting the first two terms, the remainder is $O(|1-z|^{1-\operatorname{Re}u})$. Its contribution to the coefficient of $z^g$ is $O(g^{\operatorname{Re}u-2})$ by singularity analysis \cite{FlajoletOdlyzko1990}. Indeed, in Cauchy's integral formula the arc of radius $1/g$ about $z=1$ and the two adjacent segments give this bound with a uniform constant, since $1-\operatorname{Re}u$ ranges over a bounded interval. The part of the contour away from $z=1$ contributes an exponentially small term.

The coefficient of $z^g$ in $(1-z)^{-u}$ is $u/(g+u)$ times the corresponding coefficient in $(1-z)^{-u-1}$. Combining the first two terms of the expansion therefore gives
\[
 (2\pi)^{2g}P_g(u)
 =\frac{2^{u+1}\Gamma(g+u+1)}{\Gamma(u+1)\Gamma(g+1)}
   \left(1-\frac{3u(u+1)}{4(g+u)}\right)
   +O(g^{\operatorname{Re}u-2}).
\]
By Stirling's formula,
\[
 \frac{\Gamma(g+u+1)}{\Gamma(g+1)}
 =g^u\left(1+\frac{u(u+1)}{2g}+O(g^{-2})\right).
\]
Substituting this expression and collecting the terms of order $1/g$, we obtain
\begin{equation}\label{eq:one-point-uniform-asymptotic}
 P_g(u)=\frac{2(2\pi)^{-2g}(2g)^u}{\Gamma(u+1)}
 \left(1-\frac{u(u+1)}{4g}+O(g^{-2})\right).
\end{equation}
The remainder inside the parentheses is analytic in $u$. By Cauchy's formula, each derivative of fixed order is also $O(g^{-2})$ near $u=0$ and $u=1$, since the estimate holds on a slightly larger disk about each point.

We first use \eqref{eq:one-point-uniform-asymptotic} near $u=1$. On a fixed closed disk about $1$ contained in $\operatorname{Re}u>-1$, the leading factor is nonzero and the expression in parentheses tends uniformly to $1$. Thus $P_g(u)$ has no zeros on this disk for all sufficiently large $g$. We may therefore choose the analytic logarithm of $P_g(e^s)/P_g(1)$ which vanishes at $s=0$. Applying \eqref{eq:one-point-uniform-asymptotic} at $u=e^s$ and $u=1$ gives, uniformly for complex $s$ in a fixed neighborhood of zero,
\begin{equation}\label{eq:one-point-log-mgf}
 \begin{aligned}
 \log\operatorname{E}[e^{sK_g}]
 &=(e^s-1)\log(2g)-\log\Gamma(1+e^s)\\
 &\quad-\frac{e^{2s}+e^s-2}{4g}+O(g^{-2}).
 \end{aligned}
\end{equation}
The first two derivatives at $s=0$ give $\mu_g$ and $\sigma_g^2$, respectively. By the chain rule, the second derivative of $\log\Gamma(1+e^s)$ at $s=0$ is $(\log\Gamma)''(2)+(\log\Gamma)'(2)$. Using $(\log\Gamma)'(2)=1-\gamma$ and $(\log\Gamma)''(2)=\pi^2/6-1$ gives \eqref{eq:one-point-limit-moments}.

In \eqref{eq:one-point-log-mgf}, the coefficient of $\log(2g)$ is $e^s-1$, whose second derivative at zero is $1$. Since the remaining terms are $-\log\Gamma(1+e^s)+O(g^{-1})$ uniformly near $s=0$, Hwang's quasi-powers theorem \cite{Hwang1998} gives the asserted normal limit.

It remains to determine $c_{g,k}$ for fixed $k$. We now expand \eqref{eq:one-point-uniform-asymptotic} at $u=0$. Writing $(2g)^u=e^{u\log(2g)}$, we see that the leading contribution to $c_{g,k}$ comes from the term of degree $k$ in the exponential. Indeed, after dividing $P_g(u)$ by $2(2\pi)^{-2g}e^{u\log(2g)}$, the remaining factor has constant term $1+O(g^{-2})$, and Cauchy's formula bounds each of its fixed-degree coefficients independently of $g$. Taking a positive power of $u$ from this factor leaves at most $k-1$ powers of $\log(2g)$ from the exponential. Thus for $k\geq1$,
\[
 \frac{c_{g,k}}{2(2\pi)^{-2g}}
 =\frac{(\log(2g))^k}{k!}\left(1+O(g^{-2})\right)
   +O_k((\log(2g))^{k-1}).
\]
This proves \eqref{eq:one-point-fixed-index} for $k\geq1$. For $k=0$, it follows by setting $u=0$ in \eqref{eq:one-point-uniform-asymptotic}.
\end{proof}

\begin{corollary}
\label{cor:one-point-mode}
For each $g\geq1$, choose any index $m_g\in\{0,\ldots,g\}$ at which $c_{g,k}$ is maximal. With the mean and standard deviation of Proposition~\ref{prop:one-point-limit-law},
\[
 \frac{m_g-\mu_g}{\sigma_g}\longrightarrow0,
 \qquad
 \frac{m_g}{\log(2g)}\longrightarrow1.
\]
In particular, every maximizing index satisfies $m_g=\log(2g)+o(\sqrt{\log g})$.
\end{corollary}

\begin{proof}
By Corollary~\ref{cor:cosecant-coefficients}, the sequence $(c_{g,k})_{k=0}^g$ is positive and log-concave. In particular, it is nondecreasing up to $m_g$ and nonincreasing thereafter. Suppose that $m_g\geq\mu_g+\varepsilon\sigma_g$ for some $\varepsilon>0$ along a subsequence. Starting at $\lceil\mu_g+\varepsilon\sigma_g/4\rceil$, take two consecutive blocks of $\lfloor\varepsilon\sigma_g/4\rfloor$ integers each. Since $\sigma_g\to\infty$, both blocks lie to the left of $m_g$ for all sufficiently large $g$ in the subsequence. Each term in the second block is therefore at least as large as the corresponding term in the first. Thus $K_g$ is at least as likely to lie in the second block as in the first.

After centering at $\mu_g$ and dividing by $\sigma_g$, the endpoints of the two blocks converge to those of $[\varepsilon/4,\varepsilon/2]$ and $[\varepsilon/2,3\varepsilon/4]$, respectively. By Proposition~\ref{prop:one-point-limit-law}, the probabilities of the two blocks converge to the integrals of the standard normal density over these intervals. Since the intervals have the same length and the density is strictly decreasing on the positive half-line, the first integral is strictly larger than the second, a contradiction. Applying the same argument to $-K_g$ rules out $m_g\leq\mu_g-\varepsilon\sigma_g$ along a subsequence. It follows that $(m_g-\mu_g)/\sigma_g\to0$. The remaining assertions follow from the moment estimates~\eqref{eq:one-point-limit-moments}.
\end{proof}

\begin{figure}[!htb]
\centering
\begingroup
\normalfont
\begin{tikzpicture}[
  x=\linewidth, y=\linewidth, inner sep=0pt, outer sep=0pt,
  every node/.style={font=\fontsize{9}{11}\selectfont},
  label text/.style={font=\scriptsize},
  tick/.style={font=\fontsize{7}{8}\selectfont, text=black!85},
  guide/.style={draw=black!23, line width=.38pt},
  ordinary/.style={fill=black!48},
  peak/.style={fill=black!92}
]
  \path[use as bounding box] (0,0) rectangle (1,.62255);
  \node[label text] at (.066,.59204) {Genus};
  \node[label text,anchor=west] at (.172,.59204) {Probability \(\Pr(K_g=k)\)};
  \node[label text] at (.920,.59204) {Peak at};

  \newcommand{\OnePointRow}[4]{%
    \begin{scope}[shift={(0,#1)}]
      \pgfmathtruncatemacro{\HodgeIndex}{#2-#3}
      \node at (.063,.04731) {\(g=#2\)};
      \node at (.920,.06039) {\(k=#3\)};
      \node at (.920,.02864) {\(\lambda_{\HodgeIndex}\)};
      \draw[guide] (.172,.09193) -- (.834,.09193);
      \draw[guide,dash pattern=on .9pt off 1.5pt] (.172,.04596) -- (.834,.04596);
      \draw[black!55,line width=.42pt] (.172,0) -- (.834,0);
      \node[tick,anchor=east] at (.164,.09193) {50\%};
      \node[tick,anchor=east] at (.164,.04596) {25\%};
      \node[tick,anchor=east] at (.164,0) {0};
      \begin{scope}[shift={(.194615,0)}]
        \begin{scope}[x=.034265\linewidth,y=.183856\linewidth]
          \foreach \barprob [count=\bark from 0] in {#4}{%
            \ifnum\bark=#3\relax
              \path[peak] ({\bark-.375},0) rectangle ({\bark+.375},\barprob);
              \path[peak] (\bark,{\barprob+.010})
                -- ({\bark-.135},{\barprob+.061})
                -- ({\bark+.135},{\barprob+.061}) -- cycle;
            \else
              \path[ordinary] ({\bark-.375},0) rectangle ({\bark+.375},\barprob);
            \fi
          }
        \end{scope}
      \end{scope}
    \end{scope}%
  }

  \OnePointRow{.46504}{2}{1}{%
    0.29166666666667,0.5,0.20833333333333}

  \OnePointRow{.34240}{16}{3}{%
    0.03225806450111,0.1298535778735,0.23431707453459,0.25481494183006,%
    0.18867079284378,0.10159019437989,0.04139455302512,0.01308549032769,%
    0.00325752905793,0.00064326883416,0.00010079194437,0.00001244114479,%
    0.0000011897283,0.00000008546815,0.00000000436257,0.00000000014176,%
    0.00000000000221}

  \OnePointRow{.21976}{128}{5}{%
    0.00392156862745,0.02400162083734,0.07021688465131,0.13163184987474,%
    0.17861822848308,0.18773497034296,0.15960671767602,0.11313031823741,%
    0.06836474180239,0.03583285650245,0.01651432375567,0.00676706047148,%
    0.00248833045673,0.00082749655459,0.00025053318509,0.00006945522678,%
    0.00001772017278,0.00000417903993,0.00000091461014}

  \OnePointRow{.09712}{1024}{7}{%
    0.00048851978505,0.00400663903166,0.01602849478875,0.04181791978612,%
    0.0802218168555,0.12091511499812,0.14937909735855,0.15577104423551,%
    0.14011310438968,0.11053378590219,0.07749429410586,0.04880511817396,%
    0.02785798415179,0.01452058636688,0.00695596006648,0.00307950027018,%
    0.00126607900834,0.00048546275315,0.00017426692293}

  \begin{scope}[shift={(.194615,.0795)}]
    \begin{scope}[x=.034265\linewidth]
      \foreach \bark in {0,...,18} \node[tick] at (\bark,0) {\(\bark\)};
    \end{scope}
  \end{scope}
  \node[label text] at (.5,.02552)
    {Index \(k\) in the one-point integral \(\langle\tau_{2g-2+k}\lambda_{g-k}\rangle_g\)};
\end{tikzpicture}%
\endgroup
\caption{The distribution of $K_g$ with the maximum marked in black. In each row, $\Pr(K_g>18)<0.01\%$.}
\label{fig:one-point-distribution}
\end{figure}
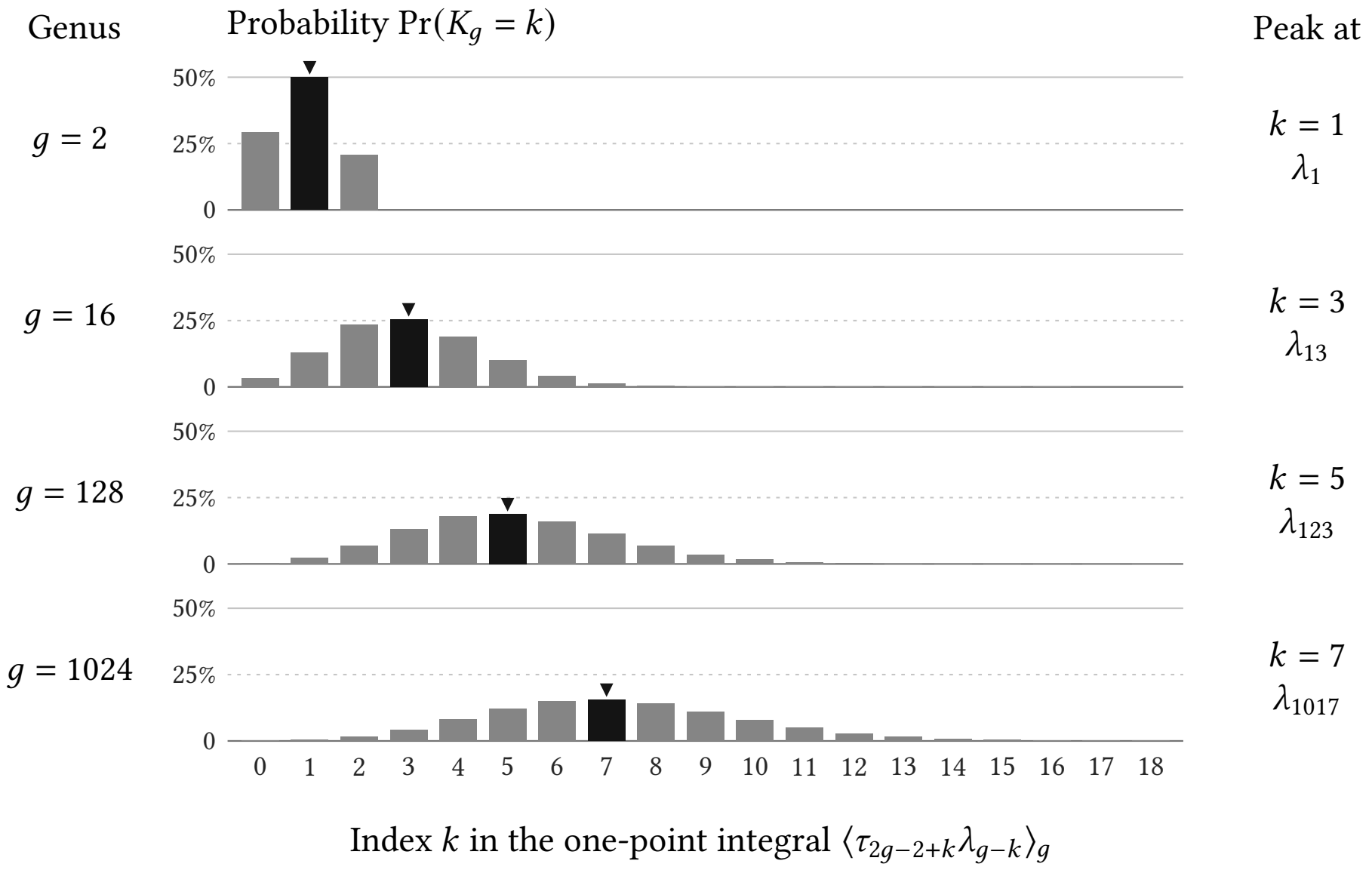

In Figure~\ref{fig:one-point-distribution}, each step to the right decreases the index of the $\lambda$-class by one and increases the exponent of $\psi_1$ by one. Reading the three intersection numbers of Example~\ref{ex:genus-two-hodge-exchange} in increasing order of $k$ and dividing by their sum gives the first row, $(7,12,5)/24$.

In genus two, the first two terms of the one-point seesaw account for $19/24$ of the total weight, as we see in Figure~\ref{fig:one-point-distribution}. A question one can ask is that what proportion do we contunue to have in genus $g$ if we stop after a fixed number of steps from $\lambda_g$? The moment estimates~\eqref{eq:one-point-limit-moments} and Chebyshev's inequality give $K_g/\log(2g)\to1$ in probability. By Proposition~\ref{prop:one-point-limit-law}, the fluctuations of $K_g$ about $\log(2g)$ are of order $\sqrt{\log g}$. Thus the proportion in question tends to zero.

To determine how fast it goes to zero, fix an integer $r\geq0$. By~\eqref{eq:one-point-fixed-index}, we have $c_{g,k-1}/c_{g,k}\sim k/\log(2g)$ for $1\leq k\leq r$. Hence the sum $c_{g,0}+\cdots+c_{g,r}$ is asymptotic to its last term. Dividing by $P_g(1)$ and using~\eqref{eq:one-point-uniform-asymptotic} at $u=1$, we obtain
\[
 \Pr(K_g\leq r)
 =\frac{c_{g,0}+\cdots+c_{g,r}}{P_g(1)}
 \sim\frac{(\log(2g))^r}{2g\,r!}\longrightarrow0.
\]
Thus the proportion of the total weight carried by $\lambda_g,\lambda_{g-1},\ldots,\lambda_{g-r}$ asymptotically goes to zero.

\begin{Observation}
By Corollary~\ref{cor:one-point-mode}, the largest term of the one-point seesaw eventually lies beyond any fixed number of steps from $\lambda_g$. In the last three rows of Figure~\ref{fig:one-point-distribution}, we reach it after $3$, $5$ and $7$ steps, respectively. Thus, in each of these genera, we recover the maximum even if we retain only the terms for which $k$ is prime. In genus two, the only such term is $c_{2,2}$, which by Example~\ref{ex:genus-two-hodge-exchange} is $5/12$ of the maximum.

Suppose now that $p<m_g<q\leq g$, where $p$ and $q$ are consecutive primes. By unimodality, the largest term with $k$ prime is $\max\{c_{g,p},c_{g,q}\}$.
\end{Observation}

\begin{samepage}
\begin{conjecture}[Prime steps]\label{q:prime-steps}
Starting from $\psi_1^{2g-2}\lambda_g$, we recover the largest one-point Hodge integral asymptotically by taking a prime number of steps along the Tautological seesaw. More precisely,
\[
 \lim_{g\to\infty}
 \frac{\displaystyle\max_{\substack{p\leq g\\ p\ \mathrm{prime}}}
       \langle\tau_{2g-2+p}\lambda_{g-p}\rangle_g}
      {\displaystyle\max_{0\leq k\leq g}
       \langle\tau_{2g-2+k}\lambda_{g-k}\rangle_g}
 =1.
\]
\end{conjecture}
\end{samepage}

Corollary~\ref{cor:one-point-mode} tells us how far the largest term lies from $\lambda_g$. We now ask how close a prime must lie to $\log(2g)$ for the corresponding term to be asymptotic to the maximum.

\begin{proposition}[Gaps between consecutive primes]\label{prop:prime-gaps}
Conjecture~\ref{q:prime-steps} holds if and only if consecutive primes $p<q$ satisfy $q-p=o(\sqrt p)$ as $p\to\infty$.
\end{proposition}

\begin{proof}
For a real number $x$, let $\delta(x)$ be the distance from $x$ to the nearest prime. We will show that
\begin{equation}\label{eq:prime-maximum}
 \frac{\displaystyle\max_{\substack{p\leq g\\p\ \mathrm{prime}}}c_{g,p}}
      {c_{g,m_g}}
 =\exp\left(-\frac{\delta(\log(2g))^2}{2\log(2g)}\right)+o(1).
\end{equation}

By Proposition~\ref{prop:one-point-limit-law}, $\mu_g=\log(2g)+O(1)$ and $\sigma_g\sim\sqrt{\log(2g)}$. Hence the normal limit still holds if we center $K_g$ at $\log(2g)$ and divide by $\sqrt{\log(2g)}$. Since the coefficients $c_{g,k}$ are log-concave in $k$ by Corollary~\ref{cor:cosecant-coefficients}, Bender's local limit theorem~\cite[Lemma~2]{Bender1973} gives, uniformly for $0\leq k\leq g$,
\[
 \sqrt{2\pi\log(2g)}\,\frac{c_{g,k}}{P_g(1)}
 =\exp\left(-\frac{(k-\log(2g))^2}{2\log(2g)}\right)+o(1).
\]

At $k=m_g$, the right-hand side tends to $1$ by Corollary~\ref{cor:one-point-mode}. The uniformity of the error allows us to take the maximum over the primes $p\leq g$. The exponential is largest at a prime nearest to $\log(2g)$, and any such prime is less than $g$ for all sufficiently large $g$. Dividing by the estimate at $m_g$ gives the asserted formula.

It follows that Conjecture~\ref{q:prime-steps} holds precisely when $\delta(\log(2g))=o(\sqrt{\log(2g)})$. The distance to the nearest prime changes by at most $|x-y|$ when we pass from $x$ to $y$. Since $\log(2g+2)-\log(2g)=\log(1+1/g)\to0$, this is equivalent to $\delta(x)=o(\sqrt{x})$ as $x\to\infty$.

Between consecutive primes $p<q$, the distance to the nearest prime is largest at their midpoint. Thus, if $q-p=o(\sqrt p)$, then
\[
 \delta(x)\leq\frac{q-p}{2}
 =o(\sqrt{x})
 \qquad (p\leq x\leq q).
\]
Conversely, taking $x=(p+q)/2$, we obtain $q-p=2\delta(x)=o(\sqrt{x})$. Since $p=x-\delta(x)\sim x$, the desired estimate follows.
\end{proof}

In particular, Conjecture~\ref{q:prime-steps} would imply Legendre's conjecture for all sufficiently large $n$. Indeed, taking $x=n^2+n$ gives a prime at distance $o(n)$ from $n^2+n$, hence strictly between $n^2$ and $(n+1)^2$~\cite{ChamberlandStraub2026}.

\section{Schur classes and balancing differences}
 \label{sec:schur-extension} 
 By~\eqref{eq:mixed-liu-xu-lambda}, replacing the indices $(p,q)$ of two $\lambda$-classes with $(p+1,q-1)$ for $0 \le p \le q-2$ cannot decrease the intersection number. Then a question one can ask is how does the resulting balancing difference, ie. the gap between the two integrals, vary with the remaining insertions? 
Because our earlier results apply to monomials in the Hodge classes $\lambda_j$, they cannot answer this question term by term. When we balance two remaining degrees within the same family, neither the $\lambda_{p+1}\lambda_{q-1}$-integral nor the $\lambda_p\lambda_q$-integral decreases, leaving open which increment is larger. To bypass this obstruction, we keep the difference $\lambda_{p+1}\lambda_{q-1} - \lambda_p\lambda_q$ intact as a single factor, which (as noted in Section~\ref{sec:balancing}) is a Schur class of the Hodge bundle $\mathbb{E}$. Combining the nef-divisor construction of Theorem~\ref{thm:joint-tautological-lorentzian} with the volume theorem of Lu and Zheng~\cite{LuZheng2025}, we prove that for fixed $(p,q)$ the exponential generating polynomial of these $\lambda$-balancing differences is itself Lorentzian and more generally, we allow an arbitrary fixed product of Schur classes of $\mathbb{E}$ in the background. 

For a partition $\nu=(\nu_1\geq\cdots\geq\nu_r)$, we write $|\nu|=\nu_1+\cdots+\nu_r$ for the sum of its parts. Following Ross--Toma and Lu--Zheng~\cite{RossToma2021,LuZheng2025}, for a vector bundle $V$ we set
\begin{equation}
\label{eq:schur-class-convention}
 s_\nu(V) = \det\bigl(c_{\nu_u+v-u}(V)\bigr)_{1\le u,v\le r}, \qquad c_0(V) = 1,\quad c_k(V) = 0\ (k < 0). 
 \end{equation}
 
This convention transposes the partition relative to the standard Chern-root convention; in particular, $s_{(k)}(V) = c_k(V)$ for a one-part partition, and $s_\nu(V) = 0$ whenever $\nu_1 > \operatorname{rk}(V)$. Since $p \le q-2$ ensures $q-1 \ge p+1$, taking $\nu = (q-1, p+1)$ for $V = \mathbb{E}$ gives \[ s_{(q-1,p+1)}(\mathbb{E}) = \det\begin{pmatrix} \lambda_{q-1} & \lambda_q \\ \lambda_p & \lambda_{p+1} \end{pmatrix} = \lambda_{p+1}\lambda_{q-1} - \lambda_p\lambda_q, \] recovering the balancing difference in~\eqref{eq:mixed-liu-xu-lambda}. The following specialization of Lu--Zheng's volume theorem allows us to hold products of such Schur classes fixed while the remaining degrees vary.

\begin{proposition}[Volume polynomials with Schur classes]
\label{thm:schur-weighted-lorentzian} 
Let $Y$ be a smooth projective variety. For each of finitely many nef vector bundles $V_v$ on $Y$, choose a partition $\nu^{(v)}$. Suppose that $k=\dim Y-\sum_v|\nu^{(v)}|\geq0$. For any finite family of nef real divisor classes $H_i$ on $Y$, the polynomial
\begin{equation}\label{eq:schur-weighted-volume}
 \frac{1}{k!}\int_Y\left(\prod_v s_{\nu^{(v)}}(V_v)\right)
                   \left(\sum_i x_i H_i\right)^k
\end{equation}
is Lorentzian or zero.
\end{proposition}

\begin{proof}
For the empty product this is the volume-polynomial theorem of Br\"and\'en and Huh~\cite[Theorem~4.6]{BrandenHuh2020}. If the largest part of some $\nu^{(v)}$ exceeds the rank of $V_v$, the corresponding Schur class vanishes. Otherwise the product of Schur polynomials satisfies the Hodge--Riemann hypothesis by~\cite[Corollary~5.23 and Example~6.6(a)]{LuZheng2025}, with all derivative orders zero. Taking the auxiliary dually Lorentzian polynomial to be the constant $1$ in~\cite[Corollary~6.17(a)]{LuZheng2025} gives~\eqref{eq:schur-weighted-volume}. Its support is $M$-convex by Lorentzianity~\cite{BrandenHuh2020}.
\end{proof}

\begin{corollary}[Lorentzianity of balancing differences]
\label{cor:schur-tautological} 
Fix $m,\ell\geq0$ and put $d=3g-3+n$. Let $\Theta$ be any fixed product of Schur classes of $\mathbb{E}$, $\kappa$-classes, and $\lambda$-classes with $\operatorname{codim}\Theta \leq d$. As $\mathbf e,\mathbf a,\mathbf j$ range over nonnegative integer vectors of lengths $n,m,\ell$, respectively, the exponential generating polynomial
\[
 \sum_{|\mathbf{e}|+|\mathbf{a}|+|\mathbf{j}|=d-\operatorname{codim}\Theta} \big\langle\tau_{\mathbf{e}}\kappa_{\mathbf{a}}\lambda_{\mathbf{j}}\Theta\big\rangle_g \frac{\mathbf{x}^{\mathbf{e}}\mathbf{y}^{\mathbf{a}}\mathbf{z}^{\mathbf{j}}} {\mathbf{e}!\mathbf{a}!\mathbf{j}!}
\]
is Lorentzian. In particular, for any integers $0\leq p\leq q-2$ with $p+q\leq d$, taking $\Theta = s_{(q-1,p+1)}(\mathbb{E}) = \lambda_{p+1}\lambda_{q-1}-\lambda_p\lambda_q$ shows that the generating polynomial of balancing differences is Lorentzian or zero. Consequently, in both settings: 
\begin{enumerate}
 \item Every slice, including every cross-family slice, is log-concave and has no internal zeros. 
 \item Balancing two remaining coordinates within the same family cannot decrease the integral. 
 \item For a nonempty family of exponents of $\psi$-classes or degrees of $\kappa$-classes at fixed total degree, the balanced vectors give us the maxima and the concentrated vectors attain minima, by Lemma~\ref{lem:balancing}. 
 \end{enumerate} 
 \end{corollary}

\begin{proof}
It suffices to consider a product $\Theta$ of Schur classes of $\mathbb E$. Indeed, $\lambda_j=s_{(j)}(\mathbb E)$ for $j\geq1$ and $\lambda_0=1$. To include a fixed $\kappa_b$ in $\Theta$, we first allow one more $\kappa$-class to vary and denote its variable by $y_{m+1}$. Differentiating $b$ times in $y_{m+1}$ and setting $y_{m+1}=0$ selects the terms containing $y_{m+1}^b/b!$ and cancels the factorial $b!$. Both operations preserve Lorentzianity by Remark~\ref{rem:lorentzian-properties}, so we may repeat this for each fixed $\kappa$-class.

For $\Theta=1$ the assertion follows from Theorem~\ref{thm:joint-tautological-lorentzian}. This also settles the case $g=0$, since every Schur class of positive codimension then vanishes. For $g\geq1$, take the alteration $f\colon Y\to\mathcal C^m$ and the fibre product $Y_\ell$ from the proof of Theorem~\ref{thm:joint-tautological-lorentzian}. We keep one copy of each $\widetilde\psi_r$ and $g-1$ copies of each $\zeta_w$ fixed. These account for the relative dimension $m+\ell(g-1)$ of $Y_\ell$ over $\Mbar_{g,n}$. Thus, when we insert the pullback of $\Theta$ in~\eqref{eq:joint-volume-upstairs}, we replace $d$ by $d-\operatorname{codim}\Theta$ in both the exponent and the factorial.

The pullback of $\mathbb E$ is nef, and each fixed divisor is the Schur class $s_{(1)}$ of a nef line bundle. By Proposition~\ref{thm:schur-weighted-lorentzian}, the resulting volume polynomial is Lorentzian. Since $\Theta$ comes from $\Mbar_{g,n}$, the projection formula leaves it in the integrand at each pushforward in~\eqref{eq:joint-coefficient-extraction}. Dividing by $\deg f>0$ gives the polynomial in the statement. Taking $\Theta=s_{(q-1,p+1)}(\mathbb E)$ gives the balancing differences by linearity of the integral.

In both cases, Lemma~\ref{lem:lorentzian-slices} gives \textup{(1)}, including the two exchanges of Corollary~\ref{cor:hodge-index-exchanges}. Within each family the intersection numbers are symmetric. Indeed, relabelling the markings preserves $\Theta$, and permuting the $\kappa$-classes or the $\lambda$-classes leaves their product unchanged. Lemma~\ref{lem:balancing} now gives \textup{(2)} and \textup{(3)}. For $m\geq1$, concentrating the degrees of the $\kappa$-classes gives the same factor $\kappa_0^{m-1}$ as in~\eqref{eq:kappa-concentrated-bound}.
\end{proof}

As in Section~\ref{sec:schur-volumes}, we may adjoin a variable recording powers of any nef divisor, such as $\lambda_1$. We may also keep the Schur classes fixed in the \hyperref[par:curve-divisor-volume]{ordinary volume polynomial} on $Y$ before inserting one $\widetilde\psi_r$ on each curve copy. With $\Theta$ as in Corollary~\ref{cor:schur-tautological}, each balancing difference in the proof of Corollary~\ref{cor:hodge-square} remains nonnegative. Summing gives $\langle\tau_{\mathbf e}\Theta\lambda_p^2\rangle_g\geq2\langle\tau_{\mathbf e}\Theta\lambda_{2p}\rangle_g$ whenever $p\geq1$ and $|\mathbf e|+\operatorname{codim}\Theta+2p=d$. The numerical constants in Corollary~\ref{cor:liu-xu-bounds} concern only the unweighted integrals. Balancing the indices of one pair of $\lambda$-classes cannot decrease the balancing difference for a second, disjoint pair. Indeed, the change in this difference is the integral obtained by inserting the product of the two corresponding Schur classes. More generally, taking one Schur class for each of several disjoint pairs shows that the exponential generating polynomial of the iterated differences is Lorentzian or zero.

\appendix
\section{A recursion for the balanced descendant maximum}\label{app:balanced-recursion}\label{sec:balanced-descendant-recursion}

By Corollary~\ref{thm:hodge-kappa-visible-extrema} with $\Theta=1$, a balanced vector maximizes $\langle\tau_{\mathbf e}\rangle_g$ on $\Mbar_{g,n}$. How can we compute this maximum for every stable pair $(g,n)$ with $n\geq1$? We answer Schmitt's question~\cite[Question~1.5]{Schmitt2025} by giving two recursions, one in the genus and the other in the number of markings. Write $3g-3+n=qn+b$ with $0\leq b<n$ and put $a=n-b$. The balanced vector has $a$ entries equal to $q$ and $b$ entries equal to $q+1$. Since $n=a+b$, the dimension constraint reads $(q-1)a+qb=3g-3$. For $q\geq2$ we collect these integrals in the polynomial
\begin{equation}\label{eq:balanced-chamber-polynomial}
 \mathcal B_g^{(q)}(s,t)
 =\sum_{\substack{a,b\geq0\\(q-1)a+qb=3g-3}}
   \frac{\langle\tau_q^a\tau_{q+1}^b\rangle_g}{a!b!}s^at^b.
\end{equation}
In this sum we also allow $a=0$, so that all entries of the balanced vector may equal $q+1$. For instance, when $g=q=2$, the condition $a+2b=3$ leaves only the monomials $st$ and $s^3$. The coefficient of $st$ is the maximum $\langle\tau_2\tau_3\rangle_2$ on $\Mbar_{2,2}$. The coefficient of $s^3$ determines $\langle\tau_2^3\rangle_2$ and hence, by Corollary~\ref{cor:balanced-descendant-maximum}, the maximum on $\Mbar_{2,n}$ for every $n\geq3$.

\subsection*{A recursion in the genus}

The idea is to insert two additional copies of $\tau_1$. For $g\geq2$, the dilaton equation gives
\begin{equation*}
 \langle\tau_1^2\tau_q^a\tau_{q+1}^b\rangle_g
 =(2g+n-1)(2g+n-2)
   \langle\tau_q^a\tau_{q+1}^b\rangle_g.
\end{equation*}
By the KdV hierarchy~\cite{Witten1991,Kontsevich1992}, we can express the generating series for the left-hand side in terms of puncture derivatives, corresponding to insertions of $\tau_0$. We show that the first three suffice for every $q\geq2$. Fix $q\geq2$. Let $\mathcal F=\sum_{g\geq0}h^g\mathcal F_g$ be the connected descendant potential, where $h$ records the genus. We write $x=t_0$. For every finitely supported sequence $(m_k)_{k\geq0}$ of nonnegative integers, the coefficient of $\prod_k t_k^{m_k}$ in $\mathcal F_g$ is $\langle\prod_k\tau_k^{m_k}\rangle_g/\prod_k m_k!$. Unstable brackets, including the empty genus-one bracket, and brackets of incorrect total degree vanish by convention.

Write $\mathcal F^{(q)}(x,s,t;h)$ for the restriction of $\mathcal F$ to $t_q=s$ and $t_{q+1}=t$, with all other times except $x$ set to zero. The puncture derivative of order $r\geq1$ records $r$ additional insertions of $\tau_0$. Thus
\begin{equation*}
 J_r=\left.\partial_x^r\mathcal F^{(q)}\right|_{x=0}
 =\sum_{g,a,b\geq0}\frac{\langle\tau_0^r\tau_q^a\tau_{q+1}^b\rangle_g}{a!b!}\,h^gs^at^b.
\end{equation*}
Setting $x=0$ without differentiating gives the generating series $\mathcal B=\mathcal F^{(q)}(0,s,t;h)=\sum_{g\geq0}h^g\mathcal B_g^{(q)}$. In the dilaton equation we use the Euler operator $T=s\partial_s+t\partial_t+2h\partial_h$. It acts on $h^gs^at^b$ by multiplication by $a+b+2g$. Here and below $T$ acts on the factor immediately to its right, so $J_2(T-1)J_1$ means $J_2\bigl((T-1)J_1\bigr)$.

We take all derivatives in $t_k$ before restricting to $x,s,t$. In what follows, setting $x=0$ in a derivative of the full potential means evaluating it at $t_q=s$ and $t_{q+1}=t$, with all other times zero. Put $u=\partial_x^2\mathcal F$ and denote total differentiation in $x$ by $D_x$. Following Eguchi--Yamada--Yang~\cite[Appendix~A]{EguchiYamadaYang1995}, with $h$ in place of their $\lambda^2$, we define the Gel'fand--Dikii polynomials by $R_0=1$ and
\begin{equation}\label{eq:balanced-lenard}
 (2k+1)D_xR_{k+1}
 =2uD_xR_k+u_xR_k+\frac h4D_x^3R_k,
 \qquad k\geq0,
\end{equation}
with zero integration constant for $R_{k+1}$. In particular, $R_1=u$ and $R_2=u^2/2+hu_{xx}/12$. For $k\geq1$, regard $R_k$ as a polynomial in $h,u,u_x,\ldots$. By induction in~\eqref{eq:balanced-lenard}, every monomial of $[h^m]R_k$ has $k-m$ factors of the form $D_x^j u$ with $j\geq0$, of total derivative order $2m$. In particular, $0\leq m\leq k-1$, so we can compute $R_k$ over $\mathbb Q$ by comparing coefficients of finitely many monomials. The canonical KdV tau identities~\cite{DubrovinYangZagier2021} give
\begin{equation}\label{eq:balanced-tau-identities}
 \partial_x\partial_{t_k}\mathcal F=R_{k+1}[u],
 \qquad
 \partial_{t_1}\partial_{t_k}\mathcal F=\Omega_{1,k}[u]
\end{equation}
for $k\geq0$. The density $\Omega_{1,1}$ accounts for the two insertions of $\tau_1$ above. We will also need $\Omega_{1,q-1}$, since the string equation lowers the index of a $\tau_q$-insertion by one. Both are given by the identity
\begin{equation}\label{eq:balanced-omega-density}
 \Omega_{1,q-1}
 =(2q+1)R_{q+1}-uR_q-\frac h6D_x^2R_q.
\end{equation}
Indeed, differentiating the right-hand side in $x$ and using~\eqref{eq:balanced-lenard} gives $uD_xR_q+(h/12)D_x^3R_q$. Since $\partial_{t_{q-1}}u=D_xR_q$, this is $\partial_{t_{q-1}}R_2=D_x\Omega_{1,q-1}$ by~\eqref{eq:balanced-tau-identities}. The difference between the two sides of~\eqref{eq:balanced-omega-density} is thus a differential polynomial in $u$ annihilated by $D_x$, hence belongs to $\mathbb Q[h]$. Both sides of~\eqref{eq:balanced-omega-density} vanish when $u$ and all its derivatives vanish. For $\Omega_{1,q-1}$ this is the canonical normalization of Dubrovin, Yang and Zagier~\cite[\S1]{DubrovinYangZagier2021}. 
Eguchi--Yamada--Yang~\cite[Lemma~3]{EguchiYamadaYang1995} reconstruct the descendant potential by induction on the genus and the number of primary insertions. In our case, setting $x=0$ replaces each $D_x^j u$ by $J_{j+2}$. As $q$ grows, the indices of the puncture derivatives occurring in $R_q$ grow as well. We use the dilaton equation to eliminate all $J_r$ with $r\geq4$.

\begin{lemma}[Reduction to three puncture derivatives]
\label{lem:balanced-boundary-reduction}
For $q\geq2$, the restrictions of $R_q$, $D_xR_q$ and $\Omega_{1,q-1}$ to $x=0$ are polynomials in $h$ and $T^kJ_r$ with $1\leq r\leq3$ and $0\leq k\leq q$. They are obtained by repeated application of
\begin{equation}\label{eq:balanced-boundary-substitution}
 hJ_{r+4}
 =12\left((T+r-1)J_{r+1}
 -\frac12\sum_{i=0}^r\binom ri J_{i+2}J_{r-i+2}\right),
 \qquad r\geq0.
\end{equation}
For every $q\geq2$, the two insertions of $\tau_1$ give
\begin{equation}\label{eq:balanced-reduced-omega11}
 \left.\Omega_{1,1}\right|_{x=0}
 =J_2(T-1)J_1-\frac{J_2^3}{6}
 +h\left(\frac{(T+1)J_3}{12}-\frac{J_3^2}{24}\right).
\end{equation}
\end{lemma}

\begin{proof}
We compute $\partial_x\partial_{t_1}\mathcal F$ in two ways. After restriction to $x,s,t$, the dilaton equation gives $(T-1+x\partial_x)\partial_x\mathcal F^{(q)}$, since $\partial_x$ accounts for one additional marking. By~\eqref{eq:balanced-tau-identities} the same derivative is $R_2$. Hence
\begin{equation*}
 \frac h{12}\partial_x^4\mathcal F^{(q)}
 =\left(T-1+x\partial_x\right)\partial_x\mathcal F^{(q)}
   -\frac12\bigl(\partial_x^2\mathcal F^{(q)}\bigr)^2.
\end{equation*}
Differentiating $r$ times in $x$ and setting $x=0$ gives~\eqref{eq:balanced-boundary-substitution}.

Why can we always use~\eqref{eq:balanced-boundary-substitution} without dividing by $h$? Assign order $\max\{r-2,0\}$ to $T^kJ_r$ and add the orders in a product. Before any substitution, the terms with explicit power $h^m$ have order $2m$ in $R_q$ and $\Omega_{1,q-1}$, and $2m+1$ in $D_xR_q$. Each substitution removes one factor of $h$ and lowers the order by at least two. Indeed, $J_{r+4}$ has order $r+2$, whereas $J_{r+1}$ has order $\max\{r-1,0\}$ and each product $J_{i+2}J_{r-i+2}$ has order $r$. For $T^kJ_{r+4}$ we use $hT^k=(T-2)^kh$, which follows from $[T,h]=2h$. Applying $T$ leaves the order unchanged. 
Consequently, a term with explicit power $h^m$ has order at most $2m+1$ at every step. If some $J_r$ with $r\geq4$ still occurs, the order is at least two and hence $m\geq1$. We can therefore eliminate a derivative of largest index until only $J_1,J_2,J_3$ and their Euler derivatives remain. The initial power of $h$ is at most $q$, and each substitution introduces at most one application of $T$. This proves the bound on $k$.
Setting $q=2$ in~\eqref{eq:balanced-omega-density} gives $\Omega_{1,1}=u^3/3+h(uu_{xx}/6+u_x^2/24)+h^2u_{xxxx}/144$. At $x=0$ we need only eliminate $J_4$ and $J_6$. Taking $r=0,2$ in~\eqref{eq:balanced-boundary-substitution} gives
\begin{align*}
 hJ_4&=12(T-1)J_1-6J_2^2,\\
 h^2J_6&=12h(T+1)J_3-144J_2(T-1)J_1
          +72J_2^3-12hJ_3^2.
\end{align*}
Substituting these expressions in $\Omega_{1,1}$ gives~\eqref{eq:balanced-reduced-omega11}.
\end{proof}

For $H=R_q,D_xR_q$ or $\Omega_{1,q-1}$, denote by $\operatorname{red}(H)$ the polynomial obtained in Lemma~\ref{lem:balanced-boundary-reduction}. For instance, the restriction of $R_2$ to $x=0$ is $J_2^2/2+hJ_4/12$. Substituting for $hJ_4$ cancels $J_2^2/2$ and gives $\operatorname{red}(R_2)=(T-1)J_1$. 
For fixed $q$ we perform these substitutions once. The dilaton equation for the two insertions of $\tau_1$ and the string equation for the puncture derivatives give the system
\begin{equation}\label{eq:balanced-boundary-recursion}
\begin{aligned}
 (T-2)(T-1)\mathcal B+\frac h{24}
 &=J_2(T-1)J_1-\frac{J_2^3}{6}
   +h\left(\frac{(T+1)J_3}{12}-\frac{J_3^2}{24}\right),\\
 J_1&=t\partial_s\mathcal B
       +s(T-1)^{-1}\operatorname{red}(\Omega_{1,q-1}),\\
 J_2&=t\partial_sJ_1+s\operatorname{red}(R_q),\\
 J_3&=1+t\partial_sJ_2+s\operatorname{red}(D_xR_q).
\end{aligned}
\end{equation}
In the second equation $(T-1)^{-1}$ acts only in positive genus. It divides the coefficient of $h^gs^at^b$ by $a+b+2g-1$ before we multiply by $s$.

\begin{theorem}[Evaluation of the balanced descendant maximum]
\label{thm:balanced-descendant-recursion}
For each $q\geq2$, equations~\eqref{eq:balanced-boundary-recursion} with initial values $\mathcal B_0^{(q)}=\mathcal B_1^{(q)}=0$, $[h^0]J_1=[h^0]J_2=0$ and $[h^0]J_3=1$ determine $\mathcal B,J_1,J_2,J_3$ uniquely by induction on the genus. Let $g\geq2$ and $n\geq1$. Write $3g-3+n=qn+b$ with $0\leq b<n$ and put $a=n-b$. If $q\geq2$, then
\begin{equation}\label{eq:balanced-maximum-coefficient}
 \max_{\substack{\mathbf e\in\Z_{\geq0}^n\\|\mathbf e|=3g-3+n}}
       \langle\tau_{\mathbf e}\rangle_g
 =a!b!\,[s^at^b]\mathcal B_g^{(q)}(s,t).
\end{equation}
If $q=1$, then
\begin{equation}\label{eq:balanced-maximum-dense-coefficient}
 \max_{\substack{\mathbf e\in\Z_{\geq0}^n\\|\mathbf e|=3g-3+n}}
       \langle\tau_{\mathbf e}\rangle_g
 =\frac{(2g-3+n)!}{(5g-6)!}(3g-3)!
   [s^{3g-3}]\mathcal B_g^{(2)}(s,0).
\end{equation}
In genus zero the maximum is $(n-3)!$ for $n\geq3$, and in genus one it is $(n-1)!/24$ for $n\geq1$.
\end{theorem}

\begin{proof}
We derive~\eqref{eq:balanced-boundary-recursion} and show that in each genus we can solve the four equations in the order given. Applying the dilaton equation twice and setting $x=0$ gives $\left.\partial_{t_1}^2\mathcal F\right|_{x=0}=(T-2)(T-1)\mathcal B+h/24$. The last term comes from $\langle\tau_1^2\rangle_1=\langle\tau_1\rangle_1=1/24$, since the empty genus-one bracket is zero. By~\eqref{eq:balanced-tau-identities} the left-hand side is $\left.\Omega_{1,1}\right|_{x=0}$, so~\eqref{eq:balanced-reduced-omega11} gives the first equation. The string equation restricted to $x,s,t$ reads
\begin{equation*}
 \partial_x\mathcal F^{(q)}
 =\frac{x^2}{2}
 +s\left.\partial_{t_{q-1}}\mathcal F\right|_{t_0=x,\,t_q=s,\,t_{q+1}=t}
 +t\partial_s\mathcal F^{(q)},
\end{equation*}
where all unspecified times are zero. At $x=0$, the left-hand side is $J_1$ and the last term is $t\partial_s\mathcal B$. The derivative in $t_{q-1}$ records one additional insertion of $\tau_{q-1}$. Inserting $\tau_1$ as well multiplies its coefficient of $h^gs^at^b$ by $2g-2+(a+b+1)=a+b+2g-1$. The resulting series is $\operatorname{red}(\Omega_{1,q-1})$ by~\eqref{eq:balanced-tau-identities}. In positive genus we recover the derivative by applying $(T-1)^{-1}$. In genus zero it vanishes by dimension. This gives the second equation. Differentiating once and twice in $x$ replaces $\partial_{t_{q-1}}\mathcal F$ by $R_q$ and $D_xR_q$, respectively. Setting $x=0$ gives the last two equations, with the constant $1$ in $J_3$ coming from $x^2/2$.

For the coefficient of $h^gs^at^b$ in $J_r$, the dimension constraint is $(q-1)a+qb=3g-3+r$. Since $q\geq2$, only finitely many pairs $(a,b)$ occur for each $g$ and $r$. In genus zero, $\mathcal B_0^{(q)}=0$ and the only contribution for $1\leq r\leq3$ is $[h^0]J_3=\langle\tau_0^3\rangle_0=1$. In genus one the only possible contribution to $\mathcal B$ is the empty bracket. This gives all the initial values. It remains to show that the right-hand side of each equation involves only coefficients already determined. Give $h$ weight $3$ and $T^kJ_r$ weight $3-r$. Each substitution in~\eqref{eq:balanced-boundary-substitution} preserves weight. Since $D_x^j u$ becomes $J_{j+2}$ of weight $1-j$, each term of $R_q$ with explicit power $h^m$ has weight $3m+(q-m)-2m=q$. It follows from~\eqref{eq:balanced-omega-density} that $\operatorname{red}(R_q)$, $\operatorname{red}(D_xR_q)$ and $\operatorname{red}(\Omega_{1,q-1})$ have weights $q$, $q-1$ and $q+1$, respectively.

In a reduced monomial of weight at least three, the coefficient of $h^g$ uses only lower genera. Indeed, either the monomial contains an explicit factor of $h$ or, since $J_1,J_2,J_3$ have weights $2,1,0$, it contains at least two factors of the form $T^kJ_1$ or $T^kJ_2$. Each of these vanishes in genus zero. The right-hand side of the first equation has weight three. For $g\geq2$ we therefore obtain $[s^at^b]\mathcal B_g^{(q)}$ from lower genera by dividing the coefficient of $h^gs^at^b$ on the right by $(a+b+2g-2)(a+b+2g-1)$. For $g=1$ the coefficient of $h$ on both sides is $1/24$, and we start with $\mathcal B_1^{(q)}=0$. Once $\mathcal B_g^{(q)}$ is known, the second equation gives $[h^g]J_1$, since $\operatorname{red}(\Omega_{1,q-1})$ has weight $q+1\geq3$. In the third equation the same argument applies to $\operatorname{red}(R_q)$ for $q\geq3$. For $q=2$ we have $\operatorname{red}(R_2)=(T-1)J_1$, which we have just determined in genus $g$. Thus we obtain $[h^g]J_2$.

Finally, $\operatorname{red}(D_xR_q)$ has weight $q-1$, so only $q=2,3$ remain to be considered. A monomial with just one factor of positive weight must then contain $T^kJ_2$ for $q=2$ or $T^kJ_1$ for $q=3$. Both are known in genus $g$. In either case a genus-$g$ term of $J_3$ would be multiplied by a factor vanishing in genus zero. This determines $[h^g]J_3$ and completes the induction. As the genus increases, the degrees in $s,t$ and the number of lower genera entering the products may grow. The order of the Euler derivatives remains bounded by $q$.

For $g\geq2$, Corollary~\ref{thm:hodge-kappa-visible-extrema} with $\Theta=1$ identifies the maximum with $\langle\tau_q^a\tau_{q+1}^b\rangle_g$. If $q\geq2$, restoring the factorials in~\eqref{eq:balanced-chamber-polynomial} gives~\eqref{eq:balanced-maximum-coefficient}. If $q=1$, then $n>3g-3$ and~\eqref{eq:balanced-descendant-maximum} gives~\eqref{eq:balanced-maximum-dense-coefficient} upon extracting $\langle\tau_2^{3g-3}\rangle_g$ from $\mathcal B_g^{(2)}$. The formulas agree at $n=3g-3$. In genus zero the balanced vector has three zeros and $n-3$ ones, giving $(n-3)!$ by the genus-zero formula. In genus one all entries are one, so the dilaton equation gives $(n-1)!\langle\tau_1\rangle_1=(n-1)!/24$.
\end{proof}

Let us compute $\mathcal B_2^{(2)}$. For $q=2$, $\operatorname{red}(R_2)=(T-1)J_1$ and $\operatorname{red}(D_xR_2)=TJ_2$ by~\eqref{eq:balanced-boundary-substitution}. Since $[h]\operatorname{red}(\Omega_{1,1})=1/24$ and $\mathcal B_1^{(2)}=0$, the last three equations of~\eqref{eq:balanced-boundary-recursion} give successively
\begin{equation*}
 [h]J_1=\frac{s}{24},\qquad
 [h]J_2=\frac{s^2}{12}+\frac{t}{24},\qquad
 [h]J_3=\frac{s^3}{3}+\frac{7st}{24}.
\end{equation*}
In the first equation, $[h](T-1)J_1=s/12$ and $J_2^3$ is divisible by $h^3$. Since $[h^0]J_3=1$, the two terms involving $J_3$ contribute $[h]TJ_3/12$ to the coefficient of $h^2$. The operator $T$ multiplies $hs^3$ by $5$ and $hst$ by $4$. Thus the coefficient of $h^2$ on the right is
\begin{equation*}
 \left(\frac{s^2}{12}+\frac{t}{24}\right)\frac{s}{12}
       +\frac{5s^3}{36}+\frac{7st}{72}
 =\frac{7s^3}{48}+\frac{29st}{288}.
\end{equation*}
Since $(T-2)(T-1)$ multiplies $h^2s^3$ by $30$ and $h^2st$ by $20$, we obtain $\mathcal B_2^{(2)}=7s^3/1440+29st/5760$.

The coefficient of $st$ gives the maximum $\langle\tau_2\tau_3\rangle_2=29/5760$ on $\Mbar_{2,2}$. The coefficient of $s^3$ gives $\langle\tau_2^3\rangle_2=3!\cdot7/1440=7/240$. Thus, by Corollary~\ref{cor:balanced-descendant-maximum}, for every $n\geq3$ we obtain
\begin{equation*}
 \max_{\substack{\mathbf e\in\Z_{\geq0}^n\\|\mathbf e|=n+3}}
       \langle\tau_{\mathbf e}\rangle_2
 =\frac{(n+1)!}{4!}\langle\tau_2^3\rangle_2
 =\frac{7(n+1)!}{5760}.
\end{equation*}

\subsection*{A recursion in the number of markings}

What happens if we keep $x$? The multiplicities of $\tau_0,\tau_q$ and $\tau_{q+1}$ determine the genus by dimension. We can therefore set $h=1$ and use the string equation to proceed by induction on the total degree in $s,t$.

\begin{proposition}[A scalar generating function for the maximum]
\label{prop:balanced-scalar-generating-function}
Fix integers $g\geq2$ and $n\geq1$. Write $3g-3+n=qn+b$ with $0\leq b<n$ and put $a=n-b$. Evaluate the differential polynomials $R_k$ at $h=1$. There is a unique series $w\in\mathbb Q[x][[s,t]]$ satisfying
\begin{equation}\label{eq:balanced-scalar-string}
 w=x+sR_q[w]+tR_{q+1}[w],\qquad w|_{s=t=0}=x.
\end{equation}
For this series we have
\begin{multline}\label{eq:balanced-scalar-maximum}
 \max_{\substack{\mathbf e\in\Z_{\geq0}^n\\|\mathbf e|=3g-3+n}}
       \langle\tau_{\mathbf e}\rangle_g
 =\frac{a!b!}{(2g+n-2)(2g+n-1)}\\
 {}\times[s^at^b]\left.
 \left(\frac{w^3}{3}+\frac{ww_{xx}}6
             +\frac{w_x^2}{24}+\frac{w_{xxxx}}{144}\right)
 \right|_{x=0}.
\end{multline}
The formula holds also for $q=1$. Only terms of total degree at most $n$ in $s,t$ are needed.
\end{proposition}

\begin{proof}
Let $w_N=[w]_N$ be the homogeneous part of $w$ of total degree $N$ in $s,t$. Since differentiation in $x$ preserves this degree, the factors $s$ and $t$ in~\eqref{eq:balanced-scalar-string} give $w_0=x$ and
\begin{equation*}
 w_N=\left[
 sR_q\!\left[\sum_{j=0}^{N-1}w_j\right]
 +tR_{q+1}\!\left[\sum_{j=0}^{N-1}w_j\right]
 \right]_N,\qquad N\geq1.
\end{equation*}
This determines each $w_N$ uniquely as a polynomial in $x$. Since $a+b=n$, terms of higher degree than $n$ cannot contribute to~\eqref{eq:balanced-scalar-maximum}. To see why we can set $h=1$, consider a term $h^jx^rs^ct^d$ in the restriction of $u=\partial_x^2\mathcal F$ to $x,s,t$. It records $r+2$ insertions of $\tau_0$, so $r=(q-1)c+qd+1-3j$. For fixed $c,d$, only finitely many $j$ give $r\geq0$. Thus the coefficient of $s^ct^d$ at $h=1$ is a polynomial in $x$. Differentiating the string equation once in $x$ and using~\eqref{eq:balanced-tau-identities} gives $u=x+\sum_{k\geq1}t_kR_k[u]$. Setting $t_q=s$, $t_{q+1}=t$ and all other positive-index times to zero gives~\eqref{eq:balanced-scalar-string} at $h=1$. By uniqueness, $w$ is this restriction of $u$ at $h=1$. At $h=1$ the expression in parentheses in~\eqref{eq:balanced-scalar-maximum} is $\Omega_{1,1}[w]$. By~\eqref{eq:balanced-tau-identities},
\begin{equation*}
 [s^at^b]\left.\Omega_{1,1}[w]\right|_{x=0}
 =\frac1{a!b!}\,
   \langle\tau_1^2\tau_q^a\tau_{q+1}^b\rangle_g.
\end{equation*}
Indeed, $qa+(q+1)b=3g-3+n$, and the two additional insertions of $\tau_1$ increase both the degree and the dimension by two. Thus only genus $g$ contributes. When $q=1$ we differentiate twice in $t_1$ before setting $t_1=s$, so $t_1^{a+2}/(a+2)!$ contributes $s^a/a!$ as required. By the dilaton equation, removing the two insertions of $\tau_1$ divides the bracket by $(2g+n-1)(2g+n-2)$. The remaining integral $\langle\tau_q^a\tau_{q+1}^b\rangle_g$ is the maximum by Corollary~\ref{thm:hodge-kappa-visible-extrema} with $\Theta=1$. This proves~\eqref{eq:balanced-scalar-maximum}.
\end{proof}

\begin{remark}[A different normalization of descendant extrema]\label{rem:gyz-normalized-extrema}
For fixed genus and varying $n$, Guo--Yang--Zagier~\cite{GuoYangZagier2026} compare the normalized intersection numbers
\begin{equation*}
 \frac{2^{2g}\prod_{i=1}^n(2e_i+1)!!}
      {3^{2g-2+n}(2g-3+n)!}\langle\tau_{\mathbf e}\rangle_g.
\end{equation*}
In both comparisons we assume $\sum_{i=1}^n e_i=3g-3+n$. For $g,n\geq1$ and all $e_i\geq1$, they prove that the normalized one-point value at $3g-2$ is a lower bound~\cite[Lemma~2]{GuoYangZagier2026}. For $g\geq2$ and positive exponents they conjecture that the normalized value of $\langle\tau_2^{3g-3}\rangle_g$ is an upper bound. Their genus-two examples show that either bound can fail if a zero exponent is allowed~\cite[Conjecture~1 and Remark~1]{GuoYangZagier2026}. The integral $\langle\tau_2^{3g-3}\rangle_g$ also appears in Corollary~\ref{cor:balanced-descendant-maximum}. However, $\prod_i(2e_i+1)!!$ can change the ordering even for fixed $n$, and the remaining factor varies with $n$. Thus Theorem~\ref{thm:balanced-descendant-recursion} does not imply the conjectural upper bound.
\end{remark}

\end{document}